\documentclass[11pt,oneside]{amsart}

\usepackage[
    letterpaper,
    left=1in,
    right=1in,
    top=1in,
    bottom=1in
]{geometry}

\usepackage{amsthm,amsfonts,amssymb,amsmath,amsxtra,mathtools}
\usepackage[dvipsnames]{xcolor}
\usepackage[all]{xy}
\SelectTips{cm}{}
\usepackage{tikz}
\usepackage{tikz-cd}
\usepackage{verbatim}
\usepackage{todonotes}
\usepackage{mathrsfs}
\usepackage{booktabs,makecell}
\usepackage{diagbox}
\RequirePackage{xspace}
\RequirePackage{etoolbox}
\RequirePackage{varwidth}
\RequirePackage{enumitem}
\RequirePackage{tensor}
\RequirePackage{mathtools}
\RequirePackage{longtable}
\RequirePackage{multirow}
\RequirePackage{makecell}
\RequirePackage{bigints}

\usepackage[backref=page]{hyperref}%

\newcommand{\disc}{{\mathrm{disc}}}

\DeclareMathOperator{\End}{End}

\DeclareMathOperator{\Int}{\ensuremath{\mathrm{Int}}\xspace}

\newcommand{\val}{{\mathrm{val}}}

\newcommand{\isoarrow}{%
	\ifbool{@display}{\overset{\sim}{\longrightarrow}}{\xrightarrow\sim}%
}

\newcommand{\M}{M}

\newcommand{\OFb}{{\mathcal{O}_{\breve F}}}

\newcommand{\univ}{\textup{univ}}

\newcommand{\Den}{\mathrm{Den}}

\newcommand{\pDen}{\partial\mathrm{Den}}

\newcommand{\pPden}{\partial \mathrm{Pden}}

\DeclareFontFamily{U}{matha}{\hyphenchar\font45}
\DeclareFontShape{U}{matha}{m}{n}{
	<5> <6> <7> <8> <9> <10> gen * matha
	<10.95> matha10 <12> <14.4> <17.28> <20.74> <24.88> matha12
}{}
\DeclareSymbolFont{matha}{U}{matha}{m}{n}
\DeclareFontFamily{U}{mathx}{\hyphenchar\font45}
\DeclareFontShape{U}{mathx}{m}{n}{
	<5> <6> <7> <8> <9> <10>
	<10.95> <12> <14.4> <17.28> <20.74> <24.88>
	mathx10
}{}
\DeclareSymbolFont{mathx}{U}{mathx}{m}{n}

\DeclareMathSymbol{\obot}         {2}{matha}{"6B}
\tikzset{
	subseteq/.style={
		draw=none,
		edge node={node [sloped, allow upside down, auto=false]{$\in$}}},
	Subseteq/.style={
		draw=none,
		every to/.append style={
			edge node={node [sloped, allow upside down, auto=false]{$\in$}}}
	}
}

\newcommand{\bX}{\mathbb{X}}

\newcommand{\bD}{\mathbb{D}}
\newcommand{\bV}{\mathbb{V}}

\newcommand{\bY}{\mathbb{Y}}

\newcommand{\bW}{\mathbb{W}}

\newcommand{\bL}{\mathbb{L}}

\newcommand{\Q}{\mathbb{Q}}
\newcommand{\Z}{\mathbb{Z}}

\newcommand{\C}{\mathbb{C}}

\newcommand{\F}{\mathbb{F}}

\newcommand{\bbC}{\ensuremath{\mathbb{C}}}
\newcommand{\bbD}{\ensuremath{\mathbb{D}}}

\newcommand{\bbF}{\ensuremath{\mathbb{F}}}
\newcommand{\bbG}{\ensuremath{\mathbb{G}}}

\newcommand{\bbL}{\ensuremath{\mathbb{L}}}

\newcommand{\bbP}{\ensuremath{\mathbb{P}}}
\newcommand{\bbQ}{\ensuremath{\mathbb{Q}}}

\newcommand{\bbV}{\ensuremath{\mathbb{V}}}
\newcommand{\bbW}{\ensuremath{\mathbb{W}}}
\newcommand{\bbX}{\ensuremath{\mathbb{X}}}

\newcommand{\bbZ}{\ensuremath{\mathbb{Z}}}

\newcommand{\brF}{\ensuremath{\breve{F}}}

\newcommand{\rmF}{\ensuremath{\mathrm{F}}}
\newcommand{\rmG}{\ensuremath{\mathrm{G}}}

\newcommand{\rmK}{\ensuremath{\mathrm{K}}}

\newcommand{\scrD}{\ensuremath{\mathscr{D}}}

\newcommand{\scrG}{\ensuremath{\mathscr{G}}}
\newcommand{\scrH}{\ensuremath{\mathscr{H}}}

\newcommand{\scrS}{\ensuremath{\mathscr{S}}}

\newcommand{\scrV}{\ensuremath{\mathscr{V}}}

\newcommand{\calG}{\ensuremath{\mathcal{G}}}

\newcommand{\calI}{\ensuremath{\mathcal{I}}}

\newcommand{\calL}{\ensuremath{\mathcal{L}}}
\newcommand{\calM}{\ensuremath{\mathcal{M}}}
\newcommand{\calN}{\ensuremath{\mathcal{N}}}
\newcommand{\calO}{\ensuremath{\mathcal{O}}}

\newcommand{\calV}{\ensuremath{\mathcal{V}}}

\newcommand{\calY}{\ensuremath{\mathcal{Y}}}
\newcommand{\calZ}{\ensuremath{\mathcal{Z}}}

\newcommand{\an}{\ensuremath{\mathrm{an}}}

\newcommand{\Oo}{\mathcal{O}}
\newcommand{\cV}{\mathcal{V}}
\newcommand{\cZ}{\mathcal{Z}}

\newcommand{\cX}{\mathcal{X}}
\newcommand{\cY}{\mathcal{Y}}
\newcommand{\cH}{H}

\newcommand{\cN}{\mathcal{N}}

\newcommand{\cM}{\mathcal{M}}
\newcommand{\cT}{\mathcal{T}}

\newcommand{\Exc}{\mathrm{Exc}}

\newcommand{\Nilp}{\mathrm{Nilp}\, }
\newcommand{\GSpin}{\mathrm{GSpin}}
\newcommand{\nss}{\mathcal{N}^{\textup{ss}}}

\newcommand{\Spec}{\mathrm{Spec}\, }
\newcommand{\Spf}{\mathrm{Spf}\, }

\newcommand{\q}{q}
\newcommand{\pden}{\partial \mathrm{Den}}
\newcommand{\red}{\mathrm{red}}

\newcommand{\tc}{\textcolor{Cyan}}

\newcommand{\diag}{\mathrm{Diag}}

\newcommand{\Pden}{\mathrm{Pden}}
\newcommand{\ppden}{\partial \mathrm{Pden}}

\newcommand{\brQ}{\breve{\mathbb{Q}}}
\newcommand{\brZ}{\breve{\mathbb{Z}}}
\newcommand{\bl}{\textup{bl}}

\newcommand{\p}{q}

\newcommand{\Mcc}{\mathcal{M}_{\Lambda}^{\circ\circ}}
\newcommand{\Mcb}{\mathcal{M}_{\Lambda}^{\circ\bullet}}
\newcommand{\Mbc}{\mathcal{M}_{\Lambda}^{\bullet\circ}}
\newcommand{\Mbb}{\mathcal{M}_{\Lambda}^{\bullet\bullet}}

\newcommand{\kzxz}[4]{\left(\begin{smallmatrix} #1 & #2 \\ #3 & #4\end{smallmatrix}\right) }

\newtheorem{theorem}{Theorem}[subsection]
\newtheorem{corollary}[theorem]{Corollary}
\newtheorem{proposition}[theorem]{Proposition}
\newtheorem{lemma}[theorem]{Lemma}
\newtheorem{remark}[theorem]{Remark}

\theoremstyle{definition}
\newtheorem{definition}[theorem]{Definition}

\numberwithin{equation}{subsection}

\title{Kudla--Rapoport conjecture for the product of Drinfeld spaces}

\author{Qiao He}
\address{Zhizhen School of Interdisciplinary Mathematical Sciences,
  The Chinese University of Hong Kong,
  Shatin, New Territories, Hong Kong SAR, China \newline 
  \& \newline
  Hetao Institute of Mathematics and Interdisciplinary Sciences, Shenzhen-Hong Kong International Science Park 3 Binlang Road, Futian District, Shenzhen, Guangdong Province, China}
  \email{qiaohe@cuhk.edu.hk}
  
\author{Baiqing Zhu}
\address{Department of Mathematics, Princeton University,
  Fine Hall, Washington Road, Princeton, NJ 08540, USA}
\email{bz6439@princeton.edu}

\date{\today}

\begin{document}
	
    \begin{abstract}
    We prove a local arithmetic Siegel-Weil formula for product of Shimura curves at a local place that divides the discriminant of the corresponding quaternion algebra. More precisely, we relate intersection of special cycles on product of integral models of Drinfeld upper half planes with derived local density.
\end{abstract}
\maketitle{}	
	\tableofcontents{}
    
	\section{Introduction}

\subsection{Background}
Although modular curves are among the simplest Shimura varieties, their arithmetic geometry is remarkably rich. The $m$-th Hecke correspondence $T(m)$ defines a divisor on $X_0(1)^2$, and intersections of two such divisors are related to Fourier coefficients of Siegel Eisenstein series. This geometric identity implies the Hurwitz class number formula. Gross and Keating \cite{GK93} proved an arithmetic analogue, relating intersections of three integral Hecke correspondences ${\cT(m_i)}_{i=1}^3$ on $\cX_0(1)^2$ to Fourier coefficients of the central derivative of a genus-three Siegel Eisenstein series; see also \cite{ARGOS}.

When such an intersection is supported on the basic locus in characteristic $p$, $p$-adic uniformization reduces it to an intersection problem on a Rapoport--Zink space. For $\cX_0(1)^2$, this space is the product of two Lubin--Tate spaces, each parametrizing deformations of a one-dimensional formal $p$-divisible group of height $2$. The corresponding Fourier coefficient factors into local representation densities, reducing the Gross--Keating formula to a local identity between intersections and derivatives of local densities.

Our question is a natural counterpart of this identity. Lubin--Tate spaces and formal Drinfeld upper half-planes are the two prototypical one-dimensional Rapoport--Zink spaces. Since Gross and Keating treat the product of two Lubin--Tate spaces, it is natural to ask for the analogous identity on the product of two Drinfeld spaces.

The present paper formulates and proves this identity. Its geometry is substantially more complicated: the product of Lubin--Tate spaces is formally smooth, whereas the product of Drinfeld spaces has parahoric level and is not formally smooth. Moreover, the associated local density polynomials are considerably harder to calculate than their hyperspecial counterparts. The same difficulties arose in our previous work \cite{HZmodular}, where, for odd square-free $N$, we computed intersections of integral Hecke correspondences on $\cX_0(N)^2$ and proved the corresponding local identity.

Such identities are generally called local arithmetic Siegel--Weil formulas; for special cycles on Rapoport--Zink spaces, the predicted identity is also known as the Kudla--Rapoport conjecture \cite{KR1,KR2}. They are key inputs into global arithmetic Siegel--Weil and arithmetic inner product formulas \cite{KRYbook,LL1,LL2}, as well as arithmetic Gan--Gross--Prasad formulas such as \cite{YZZtriple}. These formulas generalize the Gross--Zagier formula and are expected to have analogous applications to the Beilinson--Bloch--Kato conjecture.

The Kudla--Rapoport conjecture has been proved in many other settings. Li and Zhang proved the hyperspecial unitary case in general and subsequently its GSpin analogue \cite{LiZhang-orthogonalKR}, while earlier low-dimensional cases were studied by Kudla--Rapoport \cite{KR1,KR2} and Terstiege \cite{Ter08}. Non-hyperspecial variants were established for exotic smooth and Krämer models \cite{LL2,HLSY}. More recently, Luo treated unramified unitary spaces with maximal parahoric level \cite{LuoKRParahoric}, and He, Zhang, and Zhu proved local formulas for weighted special cycles on GSpin spaces with almost self-dual level \cite{HZZ}.

	\subsection{Main results}
	
	In the current article, we study such a variant for Shimura curves. To explain the details, we first introduce some notations. Fix an odd prime $p$. Denote by $F$ the field $\bbQ_p$, with ring of integers $\mathcal{O}_{F}$,  uniformizer $\varpi$ and residue field $\F_\q$. Let $\nu_\varpi:F\rightarrow\mathbb{Z}\cup\{\infty\}$ be the valuation map on $F$ which maps $\varpi$ to 1. Denote by $\OFb$ the completion of the maximal unramified extension of $\calO_F$.

	Let $\Omega_p$ denote the $p$-adic upper half plane, which is the analytic subspace of $\mathbb{P}_{\C_p}^1$ with rational points removed.  Let $\hat{\Omega}_p$ be the formal model of $\Omega_p$ over $\mathrm{Spf}\, \calO_F$ constructed by Deligne (see \cite[Chapter 1]{BC}). Then a famous Theorem of Drinfeld states that $\cN\coloneqq  \hat{\Omega}_p \times_{\mathrm{Spf} \calO_F} \mathrm{Spf} \OFb$ represents the following moduli functor. Let $B$ be a division quaternion algebra over $F$ and $O_B$ be the ring of integer of $B$. Let $\bX$ be a fixed special formal $O_B$-module (s.f. $O_B$-module) over $\F$ (see \S \ref{drinfeld-upper-half} for the definition of s.f. $O_B$-module). 
	Then $\mathcal{N}$ is the moduli functor      on  $\mathrm{Nilp}_{O_{\brF}}$ whose $S$-points $\cN(S)$ are the pairs $(X, \varrho )$ where $X$ is a s.f. $O_B$-module   over $S$ and 
	$$
	\varrho: \mathbb{X}  \times_{\text {Spec} k} \bar{S} \rightarrow X \times_S \bar{S} 
	$$
	is a quasi-isogeny of height zero. 
	In particular, the formal completion of a Shimura curve along the basic locus at a ramified prime $p$ is related with $\cN$ via the $p$-adic uniformization. In other words, $\cN$ is exactly the Rapoport--Zink space of the Shimura curve at $p$, and consequently, $\cN^2\coloneqq \cN\times_{\mathrm{Spf} \OFb} \cN$ is the Rapoport--Zink space of the fibered product of Shimura curves.

	The local analogue of the Hecke correspondence on $\cN^2$ is the following so-called special cycles on $\cN^2$. Let $\bV\coloneqq \End_{O_B}(\bX)\otimes_{\mathcal{O}_F}F \cong \mathrm{M}_2(F)$, which is the space of special quasi-endomorphisms with natural quadratic form given by $q(x)=-\mathrm{det}x$. For an element $x\in \bbV$, define the special cycle $\mathcal{Z}_{\cN^{2}}(x)\subset\cN^{2}$ (resp. $\mathcal{Y}_{\cN^{2}}(x)$) to be the closed formal subscheme cut out by the condition $\rho_2^{\textup{univ}}\circ x \circ (\rho_1^{\textup{univ}})^{-1}\in \textup{Hom}(X_1^{\textup{univ}}, X_2^{\textup{univ}})$ (resp. $\rho_2^{\textup{univ}}\circ \iota(\Pi)\circ x \circ (\rho_1^{\textup{univ}})^{-1}\in \textup{Hom}(X_1^{\textup{univ}}, X_2^{\textup{univ}}))$. Similarly, let $\bV^0\coloneqq \{x\in \bV \mid \mathrm{tr}(x)=0\}$, where $\textup{tr}(x)$ denotes the reduced trace, then define the special cycle $\mathcal{Z}_{\cN}(x)\subset\cN$ (resp. $\mathcal{Y}_{\cN}(x)$) to be the closed formal subscheme cut out by the condition $\rho^{\textup{univ}}\circ x \circ (\rho^{\textup{univ}})^{-1}\in \textup{End}(X^{\textup{univ}})$ (resp. $\rho^{\textup{univ}}\circ \iota(\Pi)\circ x \circ (\rho^{\textup{univ}})^{-1}\in \textup{End}(X^{\textup{univ}}))$.

	Note that $\cN$ is regular but $\cN^2$ is not. In order  to study the intersection numbers, we need to study the regular model. Let $\pi:\cM\to \cN^2$ (resp. $\pi_\cN:\cN^\bl\to \cN$) denote  the blow-up of $\cN^2$ (resp. $\cN$) at the singular points of the special fiber. In fact, although $\cN$ is already regular, we still have good reasons to consider its blow-up. For example, $\cZ_{\cN^2}(x)$ (resp. $\calZ_{\cN}(x)$) is not a divisor but $\cZ(x)=\pi^{*}(\cZ_{\cN^2}(x))$ (resp. $\cZ_\cN^\bl(x)=\pi_\cN^{*}(\cZ_\cN(x))$) is a divisor. 
    %Moreover, it is the blow-up version that better fits the general conjecture as we will see later.
	
	Now for a non-degenerate lattice $L\subset \bV$ of rank $3$ (resp. $L\subset \bV^0$ of rank $2$), we choose an $\mathcal{O}_F$-basis $\{x_1,x_2,x_3\}$ of $L$ (resp. $\{x_1,x_2\}$) and define 
    \begin{align*}
        &\Int^\calZ(L)\coloneqq\chi(\cM,\Oo_{\cZ(x_1)}\otimes_{\Oo_\cM}^{\bL}\Oo_{\cZ(x_2)}\otimes_{\Oo_\cM}^{\bL}\Oo_{\cZ(x_3)}),\,\,\text{ if $L\subset \bV$ of rank 3}\\
        &\Int^{\calZ}_{\cN^\bl}(L)\coloneqq\chi(\cN^\bl,\Oo_{\cZ_\cN^\bl(x_1)}\otimes_{\Oo_{\cN^\bl}}^{\bL}\Oo_{\cZ_\cN^\bl(x_2)}),\,\, \text{ if $L\subset \bV^0$ of rank 2}.
    \end{align*}
	Here $\mathcal{O}_{\mathcal{Z}(x_i)}$ denotes the structure sheaf of the special divisor $\mathcal{Z}(x_i)$, $\otimes^{\mathbb{L}}_{\mathcal{O}_{\cM}}$ denotes the derived tensor product of coherent sheaves on $\cM$ , and $\chi$ denotes the Euler--Poincar{\'e} characteristic. Both intersection numbers are finite and independent of the choice of the basis by Lemmas \ref{linear-invariance}, \ref{finiteness} and \ref{linear-invariance-N}. Notice that the intersections of $\calY$-cycles $\Int^{\calY}$ can be similarly defined, but we only study the intersection numbers between $\calZ$-cycles because $\calY$-cycles are isomorphic to $\calZ$-cycles by an explicit isomorphism (Corollary \ref{cor: y-z-translate}), so there is a clear relation between $\Int^\calY$ and $\Int^\calZ$ (equation (\ref{equ: inty-z})).

	Now we introduce the derived local density, which is the local analogue of Fourier coefficients of derivative of Siegel Eisenstein series. 
	
	Given two quadratic $\mathcal{O}_F$-lattice   $M$ and $L$, define $\textup{Rep}_{M,L}$ to be the scheme of integral representations, an $\mathcal{O}_F$-scheme such that for any $\mathcal{O}_F$-algebra $R$, $\textup{Rep}_{M,L}(R) = \textup{QHom}(L\otimes_{\mathcal{O}_F}
	R, M\otimes_{\mathcal{O}_F}R)$. Here $\textup{QHom}$ denotes the set of homomorphisms of quadratic modules. The local density associated to $M$ and $L$ is defined to be
	\begin{equation*}
		\textup{Den}(M,L)=\lim\limits_{d\rightarrow\infty}\frac{\#\textup{Rep}_{M,L}(\mathcal{O}_F/(\varpi)^{d})}{q^{d\cdot \textup{dim}(\textup{Rep}(M,L))_{F}}}.
	\end{equation*}
	Let $H_n^\varepsilon$ denote the self-dual lattice of rank $n$ with $\chi(H_n^\varepsilon)\coloneqq \chi(\disc(H_n^\varepsilon))=\varepsilon$. Here $\chi: \mathcal{O}_F^\times \to \{\pm\}$ is the quadratic character such that $\chi(x)=1$ if and only if $x$ is a square in $\Oo_F^\times$. We also use $H_n^\varepsilon[\varpi]$ denote the $\varpi$-modular lattice obtained by multiplying the quadratic form of $H_n^\varepsilon$ by $\varpi$. There exists a polynomial $\Den(M,L,X)$ such that
	\begin{align*}
		\Den(M,L,X)\big\vert_{X=\q^{-k}}=\Den(M\obot H_{2k}^+,L)
	\end{align*}
	for all integers $k\geq0$. We define
	\begin{align*}
		\Den'(M,L)\coloneqq -  \frac {\mathrm{d} }{\mathrm{d} X} \bigg\vert_{X=1}\Den(M,L,X).
	\end{align*}

	Let $H_{m_0,m_1}^{\varepsilon_0,\varepsilon_1}\coloneqq H_{m_0}^{\varepsilon_0}\obot H_{m_1}^{\varepsilon_1}[\varpi]$ where $\obot$ denotes orthogonal direct sum. Define 
	\begin{align*}
		\pDen_{1,2}^{-,-}(L)= \frac{2}{\Den(H_{1,2}^{-,-},H_{1,1}^{-,-})} \left(\Den'(H_{1,2}^{-,-},L)-\frac{2q^2}{q^2-1} \Den(H_3^+,L)\right),
	\end{align*}
	and 
	\begin{align*}
		\pDen_{2,2}^{-,-}(L)= \frac{2}{\Den(H_{2,2}^{-,-},H_{2,1}^{-,-})} \left(\Den'(H_{2,2}^{-,-},L)-\frac{2q^3}{(q-1)^2(q+1)} \Den(H_4^+,L)\right).
	\end{align*}
	
	\begin{theorem}\label{thm: main intro}
		\hfill
		\begin{enumerate}
			\item [(i).] For a non-degenerate lattice $L\subset \bV^0$ of rank $2$, we have
			\begin{align*}
				\Int^{\calZ}_{\cN^\bl}(L)=\pDen_{1,2}^{-,-}(L).
			\end{align*}
			\item [(ii).]For a non-degenerate lattice $L\subset \bV$ of rank $3$, we have
			\begin{align*}
				\Int^\calZ(L)=\pDen_{2,2}^{-,-}(L).
			\end{align*}
		\end{enumerate}
	\end{theorem}
%	\begin{remark}
%		Theorem \ref{thm: main intro} is compatible with Conjecture \ref{conj: KR conjecture main} for the general GSpin RZ space with vertex level.
%	\end{remark}
	\begin{remark}
		Kudla and Rapoport have studied another version of Theorem \ref{thm: main intro} (i)  (see \cite[Theorem B]{KRshimuracurve}). Instead of considering $\cN^\bl$, they still work with $\cN$ (since $\cN$ is already regular) but replace $\cZ_\cN(x)$ by $\cZ_\cN^{\mathrm{pure}}(x)$,  the purification of $\cZ_\cN(x)$. 
		Consequently, the analytic side of \cite[Theorem B]{KRshimuracurve} has one more error term. 
	\end{remark}
	\begin{remark}
		Although one can prove Theorem \ref{thm: main intro} (i) based on \cite[Theorem B]{KRshimuracurve} by comparing $\pi_\cN^*(\cZ_\cN^{\mathrm{pure}}(x))$ and $\cZ^\bl_\cN(x)$, we give a different proof to make our paper self-contained. Moreover, our proofs for  Theorem \ref{thm: main intro} (i) and (ii) are uniform in some sense. 
	\end{remark}
	\begin{remark}
		Another reason to work with $\cN^\bl$ (although $\cN$ is already regular) is that $\cZ^\bl(x)$ is naturally a Cartier divisor without any modification (see Corollary \ref{divisor-on-blow-up-N}). Consequently, it is much easier to prove the linear invariance of intersection numbers compared to \cite{KRshimuracurve} (see Lemmas \ref{linear-invariance} and \ref{linear-invariance-N}).
	\end{remark}

\subsection{Strategy and novelty of the proof}

We now sketch the strategy of the proof and its main new ingredients. Although the geometry of GSpin Rapoport--Zink spaces with vertex level is complicated and their construction relies crucially on \cite{KP,KPZ} in general, the local rings of $\cN$, and hence of $\cN^2$, admit simple descriptions. Using these coordinates, we explicitly describe the Hodge filtration of the universal s.f. $O_B$-module. Grothendieck--Messing theory then gives explicit equations for the special cycles and their total transforms. These equations also yield
\begin{equation}\label{eq: reduced-locus-intro}
		\cM^{\textup{red}}=\bigcup\limits_{\Lambda\in\textup{Vert}(\bbV)}\calV^{\bl}(\Lambda),\,\,\,\,\,(\cN^{\bl})^{\mathrm{red}}=\bigcup\limits_{\Lambda\in\textup{Vert}(\bbV^{0})}\calV^{\bl}_{\cN}(\Lambda).
	\end{equation}
Here a vertex lattice satisfies
$(\Lambda\subset\Lambda^\vee\subset\varpi^{-1}\Lambda)$, and its type is
$t(\Lambda)=\dim_{\bbF}(\Lambda^\vee/\Lambda)$. Each
$\cV^\bl(\Lambda)$ is either
$\bbP^1_\bbF\times\bbP^1_\bbF$, when $t(\Lambda)=2$, or its blow-up at $(q+1)^2$ points, when $t(\Lambda)=0$ or $4$; each $\cV_{\cN}^\bl(\Lambda)$ is isomorphic to $\bbP^1_\bbF$.

Our proof is inspired by the partial Fourier transform method developed by Chao Li and Wei Zhang \cite{LiZhang-orthogonalKR}. Here, we outline this method and explain the difficulty in applying it to the product case $\calN^2$. For a lattice $L^\flat\subset\bbV$ of rank $2$, set
$\bbW=(L_F^\flat)^\perp$ and consider the following functions on $L^\flat_F\times\bbW^{\mathrm{an}}$ where $\bbW^{\mathrm{an}}\subset\bbW$ is the open subset of anisotropic vectors:
\begin{equation*}
    \Int_{L^\flat}^\calZ(x)\coloneqq\Int^\calZ(L^\flat+\langle x\rangle),\,\,\,\,\pDen_{L^\flat}(x)\coloneqq\pDen_{2,2}^{-,-}(L^\flat+\langle x\rangle),
\end{equation*}
We decompose both sides into horizontal and vertical parts:
\begin{equation*}
    \Int_{L^\flat}^\calZ=\Int_{L^\flat,\scrH}^\calZ+\Int_{L^\flat,\scrV}^\calZ,\,\,\,\,\pDen_{L^\flat}=\pDen_{L^\flat,\scrH}+\pDen_{L^\flat,\scrV},
\end{equation*}
and prove the corresponding identities separately.

A direct extension of the hyperspecial argument is not possible. For example, in the setting of Li and Zhang, the special divisor $\cZ(x)$ with $\nu_\varpi(q(x))=0$ is isomorphic to a lower-dimensional hyperspecial Rapoport--Zink space, providing the geometric cancellation needed for induction. Our spaces and their blow-ups are not formally smooth, and the analogous cancellation is not apparent. Moreover,   The explicit equations provide a substitute. For $\nu_\varpi(q_\bbV(x))=0$ or $1$, Lemma \ref{lem: decomposition-Z(x)} gives
\begin{equation}\label{eq: decom intro-}
			\calZ(x)=\begin{cases}
			    \calZ(x)_{\mathscr{H}}+\sum\limits_{\substack{\Lambda\in\textup{Vert}^{2}(\bbV)\\x\in\Lambda}}\calV^{\bl}(\Lambda), &\textup{$\nu_\varpi(q_\bbV(x))=0$;}\\
                \calZ(x)_{\mathscr{H}}+\sum\limits_{\substack{\Lambda\in\textup{Vert}^{4}(\bbV)\\x\in\Lambda}}\calV^{\bl}(\Lambda)+\sum\limits_{\substack{\Lambda\in\textup{Vert}^{2}(\bbV)\\x\in\Lambda}}2\cdot\calV^{\bl}(\Lambda), &\textup{$\nu_\varpi(q_\bbV(x))=1$.}
			\end{cases}
		\end{equation}
The horizontal part $\calZ(x)_\scrH$ is isomorphic to $\cN^\bl$ by Lemma \ref{hor-divisor}; thus, the failure of a direct lower-dimensional reduction is measured by explicit contributions from Deligne--Lusztig varieties and their blow-ups.

This decomposition reduces the horizontal calculation to intersections on $\cN^\bl$ and on the components $\cV^\bl(\Lambda)$. We determine the derived restrictions of special cycles to these components by computing the transition functions of the associated line bundles; see Proposition \ref{prop: spe-vertex}. Their elementary intersection theory then yields the geometric cancellation formula of Lemma \ref{base-case} and proves the horizontal identity.

The vertical identity is the principal new difficulty. In the hyperspecial setting,
$
\widehat{\Int_{L^\flat,\mathscr V}^{\calZ}}=-\Int_{L^\flat,\mathscr V}^{\calZ}
$,
so $\mathrm{supp}(\widehat{\Int_{L^\flat,\mathscr V}^{\calZ,\perp}})$ remains on the integral locus $\bbW^{\geq0}$. This Fourier self-duality fails in our setting. In our case, we can prove $\mathrm{supp}(\widehat{\Int_{L^\flat,\mathscr V}^{\calZ,\perp}})\subset\bbW^{\geq-1}$ (Lemma \ref{lem: int dwk1}).
An analysis of the corresponding invariant distributions gives an induction formula for the vertical intersection function (Proposition \ref{prop: partial FT of Int}), reducing it to the geometric base cases above; see Theorem \ref{lem: int curve base case} and Theorem \ref{thm: hor-rank2}.

Finally, the derived local densities
$\pDen_{2,2}^{-,-}$ and $\pDen_{1,2}^{-,-}$ are substantially more complicated than their hyperspecial analogues, due to the fact that $H_{2,2}^{-,-}$ and $H_{1,2}^{-,-}$ are not self-dual. The decomposition formula of Theorem \ref{thm: decom of Pden}, together with the partial Fourier transform identity of Proposition \ref{prop: partial FT of Den}, expresses them inductively in terms of derived primitive local densities (compare \cite[Theorem 6.1]{HLSY}). This yields the same induction formula (Proposition \ref{prop: partial FT of Den}) as on the geometric side. The matching induction formulas and the explicit base cases complete the proof of Theorem \ref{thm: main intro}.

	\subsection{Notations}\label{sec: notation}
	%Throughout this article, we fix an odd prime $p$. Let $F/\mathbb{Q}_{p}$ be a finite extension, with ring of integers $\mathcal{O}_{F}$, and uniformizer $\varpi$. Let $\nu_\varpi:F\rightarrow\mathbb{Z}\cup\{\infty\}$ be the valuation map on $F$ which maps $\varpi$ to 1. Let $k$ be the algebraic closure of $\mathbb{F}_p$. Let $\Fb$ be the completion of the maximal unramified extension of $F$. Let $\OFb$ be the integer ring of the field $\Fb$. 
\subsubsection{On quadratic lattices}
For a quadratic $\calO_F$-lattice $L$ of rank $n$, denote by $L^\vee\coloneq\{x\in L_F:(x,L)\in\calO_F\}$ its dual lattice. We say that $L$ is integral if $L\subset L^\vee$. If $L$ is integral, define its fundamental invariants to be the unique sequence of integers $(a_1,\cdots,a_n)$ such that $0\leq a_1\leq\cdots\leq a_n$ and $L^\vee/L\simeq\bigoplus_{i=1}^n\calO_F/(\varpi^{a_i})$. Define its valuation to be $\mathrm{val}(L)\coloneqq\sum_{i=1}^{n}a_i$.

An integral quadratic lattice $L$ can be written as $L=L_0\obot L_1\obot L_2$ where the fundamental invariants of $L_i$ are all $i$ for $i\in\{0,1\}$ and the fundamental invariants of   $L_2$ are all greater than or equal to $2$. We let $t_\bullet(L)=(r(L_0),r(L_1),r(L_2))$ where $r(L_i)$ is the rank of $L_i$. Define its type $t(L)$ by $r(L_1)+r(L_2)$.

\subsubsection{On functions}
\label{ssec: notations for functions}
Let $W$ be a (non-degenerate) quadratic space over $F$.
Fix an unramified additive character
$\psi \colon F \to \mathbb{C}^{\times}$.
For an integrable function $f$ on $W$, we define its Fourier
transform $\widehat{f}$ to be
\[
    \widehat{f}(x) := \int_W f(y)\psi((x,y))\,dy,
    \qquad x \in W.
\]
We normalize the Haar measure on $W$ to be self-dual, so
$\hat{\hat{f}}(x)=f(-x)$.
For an $O_F$-lattice $L \subseteq W$ of full rank, we have
\begin{equation}\label{eq: fourier trans}
    \widehat{\mathbf{1}}_{L}
    = \operatorname{vol}(L)\mathbf{1}_{L^{\vee}},
    \quad \text{and} \quad
    \operatorname{vol}(L)
    = [L^{\vee}:L]^{-1/2}
    = q^{-\operatorname{val}(L)/2}.
\end{equation}
Note that $\operatorname{val}(L)$ can be defined for any
lattice $L$ (not necessarily integral) so that the above
equality for $\operatorname{vol}(L)$ holds.

Denote by $\mathscr{S}(W)$ the space of Schwartz functions
(i.e., compactly supported locally constant functions) on $W$.
Denote by
$\mathscr{D}(W):=\operatorname{Hom}(\mathscr{S}(W),\mathbb{C})$
the space of distributions on $W$ (the linear dual of
$\mathscr{S}(W)$).
Any Schwartz function is integrable.
The Fourier transform preserves $\mathscr{S}(W)$ and induces
a Fourier transform on $\mathscr{D}(W)$ such that
$\widehat{T}(f)=T(\widehat{f})$ for any
$T \in \mathscr{D}(W)$, $f \in \mathscr{S}(W)$.
Denote by $\operatorname{supp}(T)$ the support of the
distribution $T$ (the complement of the largest open subset
on which $T=0$).

For any open dense subset $\Omega \subseteq W$, denote by
$\mathrm{L}^1_{\mathrm{loc}}(\Omega)$ the space of locally integrable
functions on $\Omega$ (i.e., integrable on any compact open
subset of $\Omega$).
A function $\phi \in \mathrm{L}^1_{\mathrm{loc}}(\Omega)$ gives a
distribution $T_{\phi} \in \mathscr{D}(W)$ represented by
$\phi$, i.e.,
\[
    T_{\phi}(f)=\int_{\Omega}\phi(x)f(x)\,dx
    \qquad \text{for any } f \in \mathscr{S}(W).
\]
By abuse of notation, we often view
$\phi \in L^1_{\mathrm{loc}}(\Omega)$ as a distribution on $W$
and write $\phi$ (resp.\ $\widehat{\phi}$) instead of
$T_{\phi}$ (resp.\ $\widehat{T}_{\phi}$).
    
	\subsubsection{On Grothendieck $K$-groups}\label{not-G-group}
For a noetherian formal scheme $X$ together with a closed formal subscheme $Y$, denote by $K_0^{Y}(X)$ the Grothendieck group of finite complexes of coherent locally free $\calO_{X}$-modules acyclic outside Y . We use $K_0(X)$ to denote $K_0^{X}(X)$. Let $K_0^{\prime}(Y)$ be the Grothendieck group of coherent sheaves of $\calO_{Y}$-modules on $Y$.
\par
Throughout this article, we adopt the notational convention of writing $\mathcal{L}$, for a line bundle on a (formal) scheme $X$, to also represent the class $[\mathcal{L}]-[\mathcal{O}_X]$ in the Grothendieck group $K_0(X)$.
\par
Let $(X,\mathcal O_X)$ be a regular noetherian formal scheme
over $\operatorname{Spf}\mathcal O_{\breve F}$, and assume
that $X_{\mathrm{red}}$ is locally of finite type over the
algebraically closed residue field $\mathbb F$.
We define the dimension of $X$ by
\[
    \dim X
    \coloneqq
    \sup_{x\in X(\mathbb F)}\dim\mathcal O_{X,x}.
\]
For a nonempty closed formal subscheme $Y\hookrightarrow X$,
we define its codimension in $X$ by
\[
    \operatorname{codim}_X Y
    \coloneqq
    \inf_{x\in Y(\mathbb F)}
    \bigl\{
        \dim\mathcal O_{X,x}-\dim\mathcal O_{Y,x}
    \bigr\}.
\]
When $X$ is a scheme, these definitions agree with the
usual notions of dimension and codimension.
%Let $(X,\mathcal{O}_X)$ be a noetherian formal scheme over $\textup{Spf}\,\calO_{\breve{F}}$, define its dimension to be $\sup\limits_{x\in X(\mathbb{F})}\textup{dim}\,\mathcal{O}_{X,x}$. For a closed formal subscheme $Y\hookrightarrow X$, define the codimension of $Y$ in $X$ to be $\textup{codim}_X Y=\inf\limits_{x\in Y(\mathbb{F})}\{\dim\mathcal{O}_{X,x}-\dim\mathcal{O}_{Y,x}\}$. Notice that both the notions of dimension and codimension agree with that for schemes. 

Denote by $\textup{F}^{i}K_0^{Y}(X)$ the codimension $i$ descending filtration on $K_0^{Y}(X)$
\begin{equation}\label{co-fil}
    \textup{F}^iK^{Y}(X)=\bigcup\limits_{\substack{Z\subset Y\\\textup{codim}_X Z\geq i}}\textup{Im}\left(K_0^{Z}(X)\rightarrow K_0^{Y}(X)\right).
\end{equation}
Denote by $\textup{Gr}^{i}K_0^{Y}(X)$ its $i$-th graded piece. For an object $A\in\textup{F}^{i}K_0^{Y}(X)$, denote by $[A]$ its image in $\textup{Gr}^{i}K_0^{Y}(X)$. There is also an ascending filtration $\textup{F}_iK^{\prime}_0(X)$ on $K^{\prime}_0(X)$
\begin{equation}\label{dim-fil}
    \textup{F}_iK^{\prime}_0(X)=\bigcup\limits_{\substack{Z\subset X\\\textup{dim}Z\leq i}}\textup{Im}\left(K_0^{\prime}(Z)\rightarrow K_0^{\prime}(X)\right).
\end{equation}
%We also have a cup product $\cdot$ on $K_0^{Y}(X)_{\Q}\coloneqq K_0^{Y}(X)\otimes_{\Z}\Q$ defined by tensor product of complexes. 
%Under the identification $K_0^{Y}(X)\stackrel{\sim}\rightarrow K^{\prime}_0(Y)$, the cup product is derived tensor product.

Derived tensor product over $\mathcal O_X$ defines a cup
product on $K_0^Y(X)$, and hence on
$K_0^Y(X)_{\mathbb Q}\coloneqq K_0^Y(X)\otimes_{\mathbb Z}\mathbb Q$.
Since $X$ is regular, there is a canonical identification
\[
    K_0^Y(X)\xrightarrow{\sim}K_0'(Y),
\]
under which the cup product corresponds to derived tensor
product over $\mathcal O_X$.

\subsection{Acknowledgement}
We thank Chao Li, Wei Zhang, and Shou-Wu Zhang for helpful discussion. We used ChatGPT 6.1 to proofread the manuscript.
	
	\part{Analytic side}
	\section{Decomposition formula of primitive local density}
	
	\subsection{The decomposition formula}
	Let $M$ and $L$ be non-degenerate quadratic lattice over $\mathcal{O}_F$ of ranks $m$ and $n$. The primitive local density is defined to be
    \begin{equation*}
		\textup{Pden}(M,L)=\lim\limits_{d\rightarrow\infty}\frac{\#\textup{PRep}_{M,L}(\mathcal{O}_F/(\varpi)^{d})}{q^{d\cdot \textup{dim}(\textup{Rep}(M,L))_{F}}},
	\end{equation*}
    where the set $\mathrm{PRep}_{L,M}(\mathcal{O}_F/(\varpi^d))\subset \mathrm{Rep}_{L,M}(\mathcal{O}_F/(\varpi^d))$ consists of all elements $\phi$ such that the induced mod $\varpi$ homomorphism $\overline{\phi}: L/\varpi L\rightarrow M/\varpi M$ is injective.
    
	The primitive local density polynomial $\Pden(M, L, X)$ is defined  to be the polynomial in $\Q[X]$ such that for $k\geq0$,
	\begin{equation}\label{eq:prim local density M,L}
		\Pden(M, L, X)\vert_{X=q^{-k}}=\Pden(M\obot H_{2k}^{+},L),
	\end{equation}
	Then we can similarly define $\partial \Pden^{-,-}_{2,2}(L)$ (resp. $\partial \Pden^{-,-}_{1,2}(L)$)  as how we define $\pden^{-,-}_{2,2}(L)$ in the introduction.

	In the following, we use $T_L$ denote a moment matrix of $L$. Although the moment matrix depends a choice of basis, we always consider the symmetric matrices up to equivalence so there is no ambiguity.
	
	\begin{theorem}($c.f.$ \cite[Theorem 6.1]{HLSY})\label{thm: decom of Pden}
		Let $M=H_{m_0,m_1}^{\varepsilon_0,\varepsilon_1}$. Let $L=I_{n_0}\obot J_{n_1}\obot L_2$ be rank $n$ lattice, where $I_{n_0}$ is a self-dual lattice of rank $n_0$ and $J_{n_1}$ is a $\varpi$-modular lattice of rank $n_1$. Let $L^\prime=J_{n_1}\obot L_2$. Then
		\begin{align*}
			\Pden(M,L,X)=\Pden(M,I_{n_0},X)\cdot\sum_{i=0}^{n-n_0}\Pden^{n-n_0-i}(I_{n_0}^\perp,L',X),
		\end{align*} where the polynomial $\Pden^{i}(I_{n_0}^\perp,L',X)$ is characterized by the fact that for all integers $k\geq0$, $\Pden^{i}(I_{n_0}^\perp,L',q^{-k})$ equals to
        \begin{align*} 
			q^{-2k(n-n_0-i)}\cdot \Pden(I_{n_0}^\perp,0_{i})\sum_{V_1\in \mathrm{Gr}(n-n_0-i,\overline{L'})(\mathbb{F}_{\q})}\q^{(i-(m_0-n_0))(n-n_0-i)}   \Pden(H_{m_1}^{\varepsilon_1}[\varpi],L_{V_1}),
		\end{align*}
		here $I_{n_0}^\perp$ is the perpendicular lattice of $I_{n_0}$ in $H_{m_0+2k}^{\varepsilon_0}$,  $0_{i}$ is a totally isotropic lattice of dimension $i$ and $L_{V_1}\subset L'$ is a sublattice of rank $n-n_0-i$ such that $\overline{L}_{V_1}=V_1$.
	\end{theorem}

	\begin{proof}[Proof of Theorem \ref{thm: decom of Pden}]
		In this proof, we use $H^k$ to denote $H_{2k}^+$ for simplicity and compatibility with \cite[Theorem 6.1]{HLSY}. Moreover, we will simply assume $n_0=0$ since the general case follows from this special case easily.
		Recall that by \eqref{eq:prim local density M,L},
		\begin{equation*}
			\Pden(M, L, \q^{-k})=\lim_{d\to \infty} q^{-dn(m+2k-(n+1)/2)}|\mathrm{PRep}_{L,M\obot H^k}(\mathcal{O}_F/(\varpi^d))|.
		\end{equation*}
		
        Let $M_0=H_{m_0}^{\varepsilon_0}$. We first define a partition
		$$\mathrm{PRep}_{L,M\obot H^k}(\mathcal{O}_F/(\varpi^d))=\bigsqcup_{0\le i\le n}\mathrm{PRep}_{L,M\obot H^k}^i(\mathcal{O}_F/(\varpi^d)),$$
		where
		\begin{align*}
			\mathrm{PRep}_{L,M\obot H^k}^i(\mathcal{O}_F/(\varpi^d))&\coloneqq \{\phi\in \mathrm{PRep}_{L,M\obot H^k}(\mathcal{O}_F/(\varpi^d))\mid  \mathrm{dim}_{\mathbb{F}_\q}\overline{\mathrm{Pr}_{\M_0\obot H^k}(\phi(L))}=i\}.
		\end{align*}
		Here $\mathrm{Pr}_{M_0\obot H^k}$ denote the projection map to $M_0\obot H^k$, and $\overline{\mathrm{Pr}_{M_0\obot\cH^k}(\phi(L))}$ denote the image of $ \mathrm{Pr}_{M_0\obot\cH^k}(\phi(L))$ in $\overline{M_0\obot H^k}$.
		As a result, we have $$\Pden(M,L,X)=\sum_{i=0}^{n}	\Pden^i(M,L,X),$$
		where $\Pden^i(M,L,X)$ is the function such that
		\begin{align*}
			\Pden^i(M,L,\q^{-k})&\coloneqq\lim_{d\to \infty}q^{-dn(m+2k-(n+1)/2)}|	\mathrm{PRep}_{L,M\obot H^k}^i(\mathcal{O}_F/(\varpi^d))|.
		\end{align*}
		We need to count $|	\mathrm{PRep}_{L,M\obot H^k}^i(\mathcal{O}_F/(\varpi^d))|$. For $\phi \in \mathrm{PRep}_{L,M\obot H^k}^i(\mathcal{O}_F/(\varpi^d)),$ it induces $$\overline{\phi}: V= \overline{L} \longrightarrow M\obot \cH^k/\varpi(M\obot \cH^k),\text{ and } \overline{\phi}_{M_0\obot\cH^k}\coloneqq \mathrm{Pr}_{\overline{M_0\obot\cH}^k}\circ \overline{\phi}.$$
		By the definition of  $\mathrm{PRep}_{L,M\obot H^k}^i(\mathcal{O}_F/(\varpi^d))$,
		for a $(n-i)$-dimensional subspace $V_1\subset \overline{L}$, let
		\begin{align*}
			\mathrm{PRep}_{L,M\obot H^k}^{V_1}(\mathcal{O}_F/(\varpi^d))=\{ \phi \in \mathrm{PRep}_{L,M\obot H^k}^i(\mathcal{O}_F/(\varpi^d))\mid \mathrm{Ker}(\overline{\phi}_{M_0\obot\cH^k})=V_1 \subset \overline{L} \}.
		\end{align*}
		Since $\mathrm{Ker}(\overline{\phi}_{M_0\obot\cH^k})\subset \overline{L}$ has dimension $n-i$ for any $\phi\in \mathrm{PRep}_{L,M\obot H^k}^i(\mathcal{O}_F/(\varpi^d))$, we have
		\begin{align}\label{eq: partition of Prep^i}
			\mathrm{PRep}_{L,M\obot H^k}^i(\mathcal{O}_F/(\varpi^d))=\bigsqcup_{V_1\in \mathrm{Gr}(n-i,V)(\mathbb{F}_\q)}\mathrm{PRep}_{L,M\obot H^k}^{V_1}(\mathcal{O}_F/(\varpi^d)).
		\end{align}

	To prove the theorem, it suffices to show that for $d$ sufficiently large,
		\begin{align}\label{eq: Prep V_1}
			&|\mathrm{PRep}_{L,M\obot H^k}^{V_1}(\mathcal{O}_F/(\varpi^d))|\\&=q^{dn(m+2k-(n+1)/2)-(m_0+2k-i)(n-i)}\Pden(M_0\obot\cH^k,L_{V_2})\cdot \Pden(M_1,L_{V_1}).\notag
		\end{align}
		Let $V_2$ be a subspace of $V$ such that $V=V_1\oplus V_2$.  Let $L_{V_1}\subset L$ be a sublattice of rank $n-i$ such that the image of $L_{V_1}$ in $V$ is $V_1$. Similarly, let $L_{V_2}\subset L$ be a sublattice of rank $i$ such that the image of $L_{V_2}$ in $V$ is $V_2$. Let  $\phi_i=\phi|_{L_{V_i}}$ for $i\in \{1,2\}$. 
		Now for a fixed $\phi_2\in 	\mathrm{PRep}_{L_{V_2},M\obot H^k}^i(\mathcal{O}_F/(\varpi^d))$, let
		\begin{align*}
			&\mathrm{PRep}_{L_{V_1},M\obot H^k}^{\phi_2}(\mathcal{O}_F/(\varpi^d))\\
			&\coloneqq\{\phi_1\in \mathrm{PRep}_{L_{V_1},M\obot H^k}(\mathcal{O}_F/(\varpi^d))\mid (\phi_1,\phi_2)\in \mathrm{PRep}_{L,M\obot H^k}^{V_1}(\mathcal{O}_F/(\varpi^d))\}.
		\end{align*}
		Then we have
		\begin{align*}
			|\mathrm{PRep}_{L,M\obot H^k}^{V_1}(\mathcal{O}_F/(\varpi^d))|=\sum\limits_{\phi_2\in\mathrm{PRep}_{L_{V_2},M\obot H^k}^i(\mathcal{O}_F/(\varpi^d))}	|\mathrm{PRep}_{L_{V_1},M\obot H^k}^{\phi_2}(\mathcal{O}_F/(\varpi^d))|.
		\end{align*}
		Now it suffices to compute $|	\mathrm{PRep}_{L_{V_2},M\obot H^k}^i(\mathcal{O}_F/(\varpi^d))|$ and $|\mathrm{PRep}_{L_{V_1},M\obot H^k}^{\phi_2}(\mathcal{O}_F/(\varpi^d))|$.

		By a similar argument as the proof of \cite[Lemma 6,4]{HLSY} (with \cite[Lemma 2.16]{LL2} replaced by \cite[Theorem 3.4.5]{LiZhang-orthogonalKR}), the number of different choices of $\phi_2$ is given by the following formula for sufficiently large $d$:
		\begin{align}\label{eq: L_{V_2}}
			|\mathrm{PRep}_{L_{V_2},M\obot H^k}^i(\mathcal{O}_F/(\varpi^d))|=\q^{di(m+2k-(i+1)/2)} \Pden(M_0\obot \cH^k,L_{V_2}).
		\end{align}
		
		By a similar argument as the proof of  \cite[(6.7)]{HLSY}, for any $\phi_2\in 	\mathrm{PRep}_{L_{V_2},M\obot H^k}^i(\mathcal{O}_F/(\varpi^d))$, we have the following identity for sufficiently large $d$:
		\begin{align}\label{eq: L_{V_1}}
			&|\mathrm{PRep}_{L_{V_1},M\obot H^k}^{\phi_2}(\mathcal{O}_F/(\varpi^d))|\\&=\q^{(d-1)(m_0+2k-i)(n-i)}	|\mathrm{PRep}_{L_{V_1},M_1}(\mathcal{O}_F/(\varpi^d))|\notag\\ \notag
			&=\q^{(d-1)(m_0+2k-i)(n-i)+d(n-i)(m_1-(n-i+1)/2)}\Pden(M_1,L_{V_1}).
		\end{align}
		Then  \eqref{eq: Prep V_1} follows from \eqref{eq: L_{V_2}} and \eqref{eq: L_{V_1}}.
	\end{proof}	
	%\begin{remark}\label{rem: natrual-quadratic-form}
	 %   The quadratic form $q$ on $L'$ induces a quadratic form $\overline{q}$ on $\overline{L'}$ by $\overline{q}(\overline{x})\coloneqq \varpi^{-1}q(x) \mod \varpi$ for any lifting $x$ of $\overline{x}$. In particular, we have a natural induced quadratic form on $V_1\in \mathrm{Gr}(i,\overline{L'})(\mathbb{F}_{\q})$.
	%\end{remark}

	\subsection{Explicit formulas of primitive local density}
	Theorem \ref{thm: decom of Pden} is particularly useful since we have explicit formula of the primitive local density via the work of Cho-Yamauchi \cite{CY}. Before stating the formula, we fix some notations:
		For a possibly degenerate quadratic space $U$ over $\mathbb{F}_q$, we take an orthogonal decomposition
		$$
		U=U_0 \obot  U_1
		$$
		where $U_0$ is non-degenerate and $U_1$ is the radical of $U$, and define
		\begin{align*}
			\operatorname{sgn}(U)&\coloneqq \begin{cases}\chi\left(U_0\right), & \operatorname{dim} U_0 \text { is even, } \\ 0, & \operatorname{dim} U_0 \text { is odd, }\end{cases}\\
			\operatorname{sgn}^{\prime}(U)&\coloneqq\begin{cases}0, & \operatorname{dim} U_0 \text { is even, } \\ \chi\left(U_0\right), & \operatorname{dim} U_0 \text { is odd .}\end{cases}
		\end{align*}
	\begin{lemma}\cite[Lemma 3.2.1, Lemma 3.3.2]{LiZhang-orthogonalKR}\label{Lem: Cho Yamauchi}
		Let $L$ be an integral lattice of rank $n$. We have
		\begin{align*}
			\Pden(H_{m}^\varepsilon,L)=\q^{-\frac{n(2 m-n-1)}{2}}  |\mathrm{O}(\overline{L}, \overline{H_{m}^\varepsilon})|.
		\end{align*}
		Here, 
		for a quadratic space $U$  over $\F_\q$  of dimension $n$ whose radical has dimension $t$, and a non-degenerate quadratic space  $V$ over $\F_\q$   of dimension $m \geq n$. Let $\mathrm{O}(U, V)$ be the set of
		isometries from $U$ into $V$. Then  
		$$
		\begin{aligned}
			& |\mathrm{O}(U, V)|=q^{\frac{n(2 m-n-1)}{2}}\left(1-\operatorname{sgn}(V) \cdot q^{-m / 2}\right) \\
			& \cdot \begin{cases}\left(1+\chi(V) \operatorname{sgn}(U) \cdot q^{-(m-n-t) / 2}\right) \cdot \prod_{1 \leq i<(n+t) / 2}\left(1-q^{2 i-m}\right), & m \text { is even }, \\
				\left(1+\chi(V) \operatorname{sgn}^{\prime}(U) \cdot q^{-(m-n-t) / 2}\right) \cdot \prod_{1 \leq i<(n+t+1) / 2}\left(1-q^{2 i-(m+1)}\right), & m \text { is odd. }\end{cases}
		\end{aligned}
        $$
	\end{lemma}

	Moreover,  there is also a formula of  $\mathrm{Gr}(i,\overline{L'})$ in terms of $|\mathrm{O}(U,V)|$. For integers $k\geq0$ and $\varepsilon\in\{\pm1\}$, denote by $U_k^\varepsilon$ the nondegenerate quadratic space with $\chi(\disc\,U_k^\varepsilon)=\varepsilon$, with the convention that for $k=0$, the sign $\varepsilon$ must be $+1$.
	\begin{lemma}\label{lem: counting subspace}
		Given quadratic spaces $U$ and $V$ over $\mathbb{F}_q$, let $M(U,V)$ be the set of subspaces $V_1\subset V$ such that $V_1\cong U$, and  let $m(U,V)=|M(U,V)|$. Let $0_j$ denote a totally isotropic space of rank $j$. Then 
		\begin{align*}
			m(0_j\obot U_{k}^{\varepsilon},U_{n}^{\varepsilon^\prime})&= \frac{|\mathrm{O}(0_j\obot U_{k} ^{\varepsilon},U_{n}^{\varepsilon^\prime})|}{\q^{jk}|\mathrm{O}( U_{k} ^{\varepsilon},U_{k} ^{\varepsilon})|\cdot |\mathrm{GL}_j(\mathbb{F}_{\q})|}.
		\end{align*}
		In particular,
		\begin{equation}\label{eq:m equal m times m}
			m(0_j\obot U_{k}^{\varepsilon},U_{n}^{\varepsilon^\prime})=q^{-jk}   m(0_j,U_{n-k}^{\delta(n,k,\varepsilon^\prime,\varepsilon)})m(U_{k}^{\varepsilon},U_{n}^{\varepsilon^\prime}),
		\end{equation}
		where
		\begin{equation}\label{eq:delta}
			\delta(n,k,\varepsilon^\prime,\varepsilon)=
			\begin{cases}
				\varepsilon^\prime & \text{ if $k=0$},\\
				\chi(-1)\varepsilon^\prime\varepsilon & \text{ if both $k$ and $n-k$ are odd},\\
				\varepsilon^\prime\varepsilon & \text{ otherwise}.
			\end{cases}
		\end{equation}
	\end{lemma}
	Given the above formulas, we can compute the formula given in Theorem \ref{thm: decom of Pden}  explicitly. 
    %For example, we can use it to justify our definition of the normalizing factor as in Proposition \ref{prop: normalizing factor}.

%	\subsection{An induction formula for local density}

    %For a quadratic lattice $M$, we set $M^{[k]}\coloneqq M\obot H_{2k}^+$. The following is an analogue of \cite[Corollary 9.11]{KR1} and \cite[Proposition 5.7]{HSY3}.  The proof is almost identical and we leave it to the reader.
%	\begin{proposition}\label{prop: induction formula}
%		Let $L=L_1 \oplus L_2$, where $L_j$ is of rank $n_j$. Let $C(M^{[k]}, L_1)$ be the $\mathrm{O}(M^{[k]})$-orbits of sublattices $M(i) \subset M^{[k]}$ such that $M(i)$ is isometric to $L_1$, and write $C(M^{[k]}, L_1)=\sqcup_{i \in J}\{M(i)\}$. Then 
%		\begin{align*}
%		    &\Pden(M, L, X)^{(n_1)}\\&=\sum_{i \in J}|M: M(i) \oplus M(i)^{\perp}|^{-n_2}|M(i)^{\vee}: M(i)|^{n_2} \Pden_i(M, L_1, X) \Den(M(i)^{\perp}, L_2),
%		\end{align*}
%		where
 %       \begin{align*}
  %          &\Pden_i(M, L_1, X)\\&=\lim _{d \rightarrow \infty} q^{-d n_1(2 m+4 k-n_1)} \#\left\{\phi \in \mathrm{Rep}_{M^{[k]}, L_1}(\calO_F/\varpi^{d})^{(n_1)} \mid \exists\,  \Phi \in \mathrm{O}(M) \text { with } \phi(L_1)=\Phi(M(i))\right\},
   %     \end{align*}
	%	and
	%	$$
	%	\mathrm{Rep}_{M^{[k]}, L_1}(\calO_F/\varpi^{d})^{(n_1)}:=\left\{\phi \in \mathrm{Rep}_{M^{[k]}, L_1}(\calO_F/\varpi^d) \mid \operatorname{rank}_{\mathbb{F}_q} \phi(L_1) \otimes_{\mathcal{O}_F} \mathbb{F}_q=n_1\right\}.
	%	$$
%	\end{proposition}
\subsection{Analytic cancellation}
Recall that $H_{m_0,m_1}^{\varepsilon_0,\varepsilon_1}\coloneqq H_{m_0}^{\varepsilon_0}\obot H_{m_1}^{\varepsilon_1}[\varpi]$.
	Define 
	\begin{align*}
		\pDen_{1,2}^{-,-}(L)= \frac{2}{\Den(H_{1,2}^{-,-},H_{1,1}^{-,-})} \left(\Den'(H_{1,2}^{-,-},L)-\frac{2q^2}{q^2-1} \Den(H_3^+,L)\right),
	\end{align*}
	and 
	\begin{align*}
		\pDen_{2,2}^{-,-}(L)= \frac{2}{\Den(H_{2,2}^{-,-},H_{2,1}^{-,-})} \left(\Den'(H_{2,2}^{-,-},L)-\frac{2q^3}{(q-1)^2(q+1)} \Den(H_4^+,L)\right).
	\end{align*}
	More explicitly, we have 
	\begin{align*}
		\Den(H_{1,2}^{-,-},H_{1,1}^{-,-})=2(\p+1),\,\,\,\,
		\Den(H_{2,2}^{-,-},H_{2,1}^{-,-})=2\p^{-1}(\p+1)^2.
	\end{align*}
	\begin{lemma}\label{lem: ana cancell}
        Let $L^\flat\subset \bbV$ be a rank 2 lattice. Let $x\in \bbV$ be an element such that $\nu_\varpi(q_\bbV(x))=0$ and $x\perp L^\flat$. Then 
		\begin{align}\label{equ: ana cancell}
			\pDen_{2,2}^{-,-}(L^\flat\obot\langle x\rangle)=\pDen_{1,2}^{-,-}(L^\flat).
		\end{align}
	\end{lemma}
    \begin{proof}
        By \cite[Theorem 5.1.1]{HeLiShiYangZhu}, we have $\Den(H_{2,2}^{-,-},L^\flat\obot\langle x\rangle,X)=(1+q^{-1}X)\Den(H_{1,2}^{-,-},L^\flat,X)$ and $\Den(H_{4}^{+},L^\flat\obot\langle x\rangle,X)=(1-q^{-1}X)\Den(H_{3}^{+},L^\flat,X)$. The relation then follows from the definition of $\pDen$.
    \end{proof}

    \subsection{Explicit calculations of derived local density}
	\begin{lemma}\label{prop: pDen curve case}
		Assume $L$ is represented by $(\varepsilon_1 \varpi^a,\varepsilon_2 \varpi^b)$ where $a\le b$.
		\begin{align*}
			\pDen_{1,2}^{-,-}(L) 
			= a+b+2-2\begin{cases}
				\p^{a / 2}+2 \frac{\p^{a / 2}-1}{q-1} &    \text { if  $a$ is even,  $\chi\left(\varepsilon_1\right)=-1$},  \\ 
				(b-a+1) \p^{a / 2}+2 \frac{\p^{a / 2}-1}{q-1}  & \text { if  $a$ is even,  $\chi\left(\varepsilon_1\right)=1$}, \\ 
				2 \frac{  \p^{(a+1) / 2}-1}{q-1} &  \text{ if  $a$ is odd.} \end{cases}
		\end{align*}
	\end{lemma}
	\begin{proof}
		According to \cite[Proposition 7.1]{KRshimuracurve}, we have
		\begin{align*}
			\Den^{\prime}\left(H_{1,2}^{-,-}, L\right)=&(q+1)(a+b+2)\\
			&-2 q 
			\cdot \begin{cases}\p^{a / 2}+2 \frac{\p^{a / 2}-1}{q-1} &   \text { if  $a$ is even,  $\chi\left(\varepsilon_1\right)=-1$},   \\ 
				(b-a+1) \p^{a / 2}+2 \frac{\p^{a / 2}-1}{\p-1}  &   \text{ if $a$ is even,  $\chi\left(\varepsilon_1\right)=1$}, \\ 
				2 \frac{  \p^{(a+1) / 2}-1}{\p-1} &  \text{ if  $a$ is odd.} \end{cases}
		\end{align*}
		(our $\Den^{\prime}(H_{1,2}^{-,-})$ differs with the one in \cite{KRshimuracurve} by $-1$ due to different conventions) and 
		\begin{align*}
			\Den\left(H_{3}^+, L\right)=&(1-\p^{-2})
			\cdot \begin{cases}
				\p^{a / 2}+2 \frac{\p^{a / 2}-1}{\p-1} &    \text { if  $a$ is even,  $\chi\left(\varepsilon_1\right)=-1$},  \\ 
				(b-a+1) \p^{a / 2}+2 \frac{\p^{a / 2}-1}{\p-1}  & \text { if  $a$ is even,  $\chi\left(\varepsilon_1\right)=1$}, \\ 
				2 \frac{  \p^{(a+1) / 2}-1}{\p-1} &  \text{ if  $a$ is odd.} \end{cases}
		\end{align*} 
		Then the lemma follows from combining the above explicit formulas.	
	\end{proof}
    
	\begin{lemma}\label{prop: partial pden}
		Let $L=L^\flat\obot\langle \varepsilon\varpi^b\rangle\subset\bbV$ be a rank $3$ $\calO_F$-lattice such that the fundamental invariants of $L^\flat$ are $(1,1)$, $\varepsilon\in\calO_F^\times$ and $b\geq1$ is an integer. Then
		\begin{align}
			\pden_{2,2}^{-,-}(L)=\begin{cases}
			    \p^2-4\q+b, &\textup{$L^\flat\simeq H_{2}^-[\varpi]$;}\\
                b(q^{2}-4q+1), &\textup{$L^\flat\simeq H_2^{+}[\varpi]$.}
			\end{cases}
		\end{align}
	\end{lemma}
	\begin{proof}
		We only give the proof for the case $L^\flat\simeq H_2^-[\varpi]$, the other case is similar. By \cite[Theorem 5.1.1]{HeLiShiYangZhu}, when $b=1$, we have
		\begin{align}\label{equ: compute-base-local-den}
			&\Den(H_{2,2}^{-,-},L,X)-X^{2}\Den(H_{2,2}^{-,-},L^\flat\obot\langle\varepsilon\varpi^{b-2}\rangle,X)\\&=\Pden(H_2^-,\langle \varepsilon\varpi^b\rangle,X)\Den(H_{2,3}^{-,-},L^\flat,\p X)\notag\\&+ X^2\Pden(H_2^-[\varpi],\langle \varepsilon\varpi^b \rangle)\Den(H_2^-\obot \langle -\eta\varepsilon\varpi^b\rangle,L^\flat,X),\notag
		\end{align}
        where $\eta\in\mathcal{O}_F^\times$ is a non-square.
        The fact that $L^\flat\simeq H_{2}^{-}[\varpi]$ implies that $\Den(H_{2,3}^{-,-},L^\flat,\p X)=\Pden(H_{2,3}^{-,-},L^\flat,\p X)$ and $\Den(H_2^-\obot \langle -\eta\varepsilon\varpi^b\rangle,L^\flat,X)=\Pden(H_2^-\obot \langle -\eta\varepsilon\varpi^b\rangle,L^\flat,X)$.

		Now explicit computations using Theorem \ref{thm: decom of Pden} and Lemma \ref{Lem: Cho Yamauchi} imply that
		\begin{align*}
			&\Pden(H_2^-,\langle \varepsilon\varpi^b\rangle,X)=(1+\p^{-1} X) (1-X),\\
			&\Pden(H_{2,3}^{-,-},L^\flat,\p X)=
				-\p X^4+\p^2(\p-1)X^2+(1-\p^2)X+1,
			\\
			&\Pden(H_2^-\obot \langle -\eta\varepsilon\varpi^b\rangle,L^\flat,X)=
				(1-X)(1+\p^{-1}X)(X^2+(1-\p)X+1), \\
                &\Pden(H_2^-[\varpi],\langle \varepsilon\varpi^b \rangle)= \begin{cases}
			    1+\p , &\textup{if $b=1$,}\\
                0, &\textup{otherwise.}
			\end{cases}
		\end{align*}
		Hence $\Den'(H_{2,2}^{-,-},L)=\p^{-1}(1+\p)^2(\p^2-4\p+b+4)$ by the inductive formula (\ref{equ: compute-base-local-den}).

When $b>1$, we have
\begin{align}\label{equ: compute-base-local-den 2}
			&\Den(H_{2,2}^{-,-},L,X)-X^{2}\Den(H_{2,2}^{-,-},L^\flat\obot\langle\varepsilon\varpi^{b-2}\rangle,X)\\&=\Pden(H_2^-,\langle \varepsilon\varpi^b\rangle,X)\Den(H_{2,2}^{-,-},L^\flat,\p X)\notag,
		\end{align}
which we can compute   using Theorem \ref{thm: decom of Pden} and Lemma \ref{Lem: Cho Yamauchi} again. The local density $\Den(H_4^{+},L,X)$ has a similar inductive formula as (\ref{equ: compute-base-local-den}), and we can compute it as before. Combining all the explicit computation here, a direct computation gives the lemma. We omit the tedious computation here.
	\end{proof}

	\section{Partial Fourier transform of the analytic side}
    \subsection{Horizontal lattices}
    \begin{definition}
        Let $L^\flat\subset\mathbb{V}$ (resp. $\bbV^0$) be an $\calO_F$-lattice of rank $2$ (resp. $1$).
        \begin{itemize}
            \item [(1)] Say $L^\flat$ is co-isotropic if the 2-dimensional quadratic space $(L_F^\flat)^{\perp}$ is isotropic; and co-anisotropic otherwise.
            \item[(2)] Say $L^\flat$ is horizontal if $L^\flat$ is a vertex lattice.
        \end{itemize}
    \end{definition}
    \begin{remark}\label{rem: horizontal lattice}
    We will see later that horizontal lattices play the role of base cases for our proof.
    
    In the rank $2$ case, a lattice $L^\flat$ is horizontal if $L^\flat$ is isometric to $H_2^{+}$, $H_2^{-}$, $H_2^{+}[\varpi]$, $H_2^{-}[\varpi]$ or with fundamental invariant $(0,1)$.

    In the rank $1$ case, a lattice $L^\flat$ is horizontal if $\val(L^\flat)$ equals either $0$ or $1$.

    In the following, denote by $\mathrm{Hor}(L^\flat)$ the set of horizontal lattices $M^\flat\subset L^\flat_F$ such that $L^\flat\subset M^\flat$.
    \end{remark}
    \subsection{The partial Fourier transform of the analytic side}
	\begin{definition}
		Let $L^\flat \subseteq \mathbb{V}$ (resp. $\bbV^0$) be an $\mathcal{O}_F$-lattice of rank $2$ (resp. rank $1$). Denote by $\mathbb{W}:=\left(L_F^b\right)^{\perp} \subseteq \mathbb{V}$, a 2-dimensional non-degenerate quadratic space over $F$. Define
		$$
		\Omega(L^\flat):=L_F^b \times \mathbb{W}^{\mathrm{an}}
		$$
		an open dense subset of $\mathbb{V}$, where $\mathbb{W}^{\mathrm{an}}=\{x\in \bW\mid q(x)\neq 0\}$. Then we have
		$$
		\Omega(L^\flat)=\left\{x \in \mathbb{V}\,\textup{(resp. $\bbV^0$)}: L^\flat+\langle x\rangle \text { is a non-degenerate } \mathcal{O}_F \text {-lattice of rank 3 (resp. $2$)} \right\} .
		$$
	\end{definition}
	
	\begin{definition}
		For $x\in\Omega(L^{\flat})\subset\bbV$ (resp. $\bbV^0$), define the derived local density
		\begin{align}\label{eq: dden function}
			\pDen_{L^{\flat}}(x)\coloneqq\pDen_{2,2}^{-,-}(L^{\flat}+\langle x\rangle)\,\,(\textup{resp. } \pDen_{1,2}^{-,-}(L^{\flat}+\langle x\rangle)).
		\end{align}
        
		Define its horizontal part to be
		\begin{equation}\label{eq: def of hor dden}
			\pDen_{L^{\flat},\mathscr{H}}(x)\coloneqq\sum\limits_{M^\flat\in\mathrm{Hor}(L^\flat)}\pDen_{M^{\flat}}(x).
		\end{equation}
		and its vertical part to be
		\begin{equation}\label{eq: def of ver dden}
			\pDen_{L^{\flat},\mathscr{V}}(x)\coloneqq\pDen_{L^{\flat}}(x)-\pDen_{L^{\flat},\mathscr{H}}(x).
		\end{equation}
		Then there is a decomposition
		\begin{equation}\label{eq: decom of dden}
			\pDen_{L^{\flat}}(x)=\pDen_{L^{\flat},\mathscr{H}}(x)+\pDen_{L^{\flat},\mathscr{V}}(x).
		\end{equation}
	\end{definition}
    
    In the following paragraphs, for a subset $S\subset\bbV$ and an integer $r$, denote by $S^{\geq r}$ (resp. $S^{=r}$) the subset of $S$ consisting of elements $x\in S$ such that $\nu_\varpi(q_\bbV(x))\geq r$ (resp. $\nu_\varpi(q_\bbV(x))= r$).
	\begin{definition}
		For $x \in \mathbb{W}^{\mathrm{an}} \text {, define the partial Fourier transform of } \partial \mathrm{Den}_{L^\flat, \mathscr{V}} \text { by }$
		\begin{align*}
			\partial\mathrm{Den}_{L^\flat, \mathscr{V}}^{\perp}(x):=\int_{L_F^\flat} \partial\mathrm{Den}_{L^\flat, \mathscr{V}}(y+x) \mathrm{d} y .
		\end{align*}
	\end{definition}
	
	\begin{proposition}\label{prop: partial FT of Den}\hfill 
		\begin{enumerate}
			\item [(i).]
			If $L^\flat$ is co-anisotropic, then $$\partial \mathrm{Den}_{L^\flat, \mathscr{V}}^{\perp}(x)-\partial \mathrm{Den}_{L^\flat, \mathscr{V}}^{\perp}(\varpi^{-1}x)=0$$ for all $x \in \mathbb{W}^{\ge 2} \cap \mathbb{W}^{\mathrm{an}}$.
			\item [(ii).] If $L^\flat$ is co-isotropic, then
			$$
			\partial \mathrm{Den}_{L^\flat, \mathscr{V}}^{\perp}(x)-\partial \mathrm{Den}_{L^\flat, \mathscr{V}}^{\perp}(\varpi^{-1} x)
			$$
			is a constant for all $x \in \mathbb{W}^{\ge 2} \cap \mathbb{W}^{\mathrm{an}}$.
		\end{enumerate}
	\end{proposition}
	\begin{proof}
        We only give the proof for the case that the rank of $L^\flat$ is $2$. The proof for the case $\mathrm{rank}(L^\flat)=1$ is similar and easier, so we omit it.
        
		The same proof of \cite[Theorem 8.2]{HLSY} gives that
		\begin{align*}
			\partial \mathrm{Den}_{L^\flat, \mathscr{V}}^{\perp}(x)-\partial \mathrm{Den}_{L^\flat, \mathscr{V}}^{\perp}(\varpi^{-1} x)=\sum_{\substack{L^\flat \subset L^{\prime\flat} \\ L^{\prime\flat} \notin \mathrm{Hor}(L^\flat)}} \mathrm{vol}(L^{\prime \flat}) \sum_{\substack{u^\flat \in(L^{\prime \flat})^{\vee} / L^{\prime \flat} \\ \mathrm{val}(u^\flat) \geq 0}}   \pPden(L^{\prime \flat}+\langle u^\flat+x\rangle).
		\end{align*}
        Here we write $\pPden(L')$ for $\pPden_{2,2}^{-,-}(L')$ for brevity. Note that $\pPden(L^{\prime \flat}+\langle u^\flat+x\rangle)=0$ if $L^{\prime \flat}+\langle u^\flat+x\rangle$ is not integral. Therefore the above sum is a finite sum.

		We will show that  
		\begin{align}\label{eq: PF as sum}
			\sum_{\substack{u^\flat \in(L^{\prime \flat})^{\vee} / L^{\prime \flat} \\ \mathrm{val}(u^\flat) \geq 0}}   \pPden(L^{\prime \flat}+\langle u^\flat+x\rangle)
		\end{align}
		equals to $0$ when $L^\flat$ is co-anisotropic and is a constant when $L^\flat$ is co-isotropic. 
		
		According to Theorem \ref{thm: decom of Pden}, $\ppden(L')$ only depends on $t_\bullet(L')$. Since $t_\bullet(L^{\prime })$ is constant for lattices of the form $L^{\prime \flat}+\left\langle u^\flat+x\right\rangle$ where $x \in \mathbb{W}^{\ge 2} \cap \mathbb{W}^{\mathrm{an}}$, (ii) is proved.

		To prove (i), let $x_1,x_2$ be an orthogonal basis of $L^{\prime\flat}$ with $a_1\coloneq\nu_\varpi(q(x_1))\leq a_2\coloneq\nu_\varpi(q(x_2))$. We first assume that $a_1  \equiv a_2\equiv 0\mod 2$ and $a_1\ge 2$.
        Since $L^\flat$ is co-anisotropic and $\bV$ is isotropic, the lattice $L^{\prime\flat}$ is anisotropic. Then
		\begin{align}\label{eq: PF decom 1}
			(L^{\prime \flat})^{\vee,\ge 0}=(L^{\prime \flat})^{\vee,\ge 2}\cup (L^{\prime \flat})^{\vee,\ge 0}\setminus (L^{\prime \flat})^{\vee,\ge 2}.
		\end{align}
		If  $u^\flat \in (L^{\prime \flat})^{\vee,\ge 0}\setminus (L^{\prime \flat})^{\vee,\ge 2}$, then   $t_\bullet(L')=(1,0,2)$ and $\ppden(L')=2(1-\p)$. If $u^\flat \in (L^{\prime \flat})^{\vee,\ge 2}$, then   $t_\bullet(L')=(0,0,3)$ and $\ppden(L')=2(\p-1)(\p^2-1)$. Notice that
        \begin{align*}
            (L^{\prime \flat})^{\vee,\ge 0}=\langle \varpi^{-a_1/2}x_1, \varpi^{-a_2/2}x_2\rangle,\,\,
            (L^{\prime \flat})^{\vee,\ge 2}=\langle \varpi^{1-a_1/2}x_1, \varpi^{1-a_2/2}x_2\rangle,
        \end{align*}
		Hence 
		\begin{align}\label{eq: PF cardinality 1}
			\begin{split}
				\mid ((L^{\prime \flat})^{\vee,\ge 0}\setminus (L^{\prime \flat})^{\vee,\ge 2})/L^{\prime,\flat} \mid = \p^{(a_1+a_2)/2}(1-q^{-2}),\,\,
				\mid(L^{\prime \flat})^{\vee,\ge 2}/L^{\prime,\flat} \mid = \p^{(a_1+a_2)/2-2}.
			\end{split}  
		\end{align}
		Therefore, by \eqref{eq: PF decom 1} and \eqref{eq: PF cardinality 1}, we have 
		\begin{align*}
			&\sum_{\substack{u^\flat \in(L^{\prime \flat})^{\vee} / L^{\prime \flat} \\ \mathrm{val}(u^\flat) \geq 0}}   \pPden(L^{\prime \flat}+\langle u^\flat+x\rangle) 
			=\p^{(a_1+a_2)/2-2}((\p^2-1)\cdot 2(1-\p) +  2(\p-1)(\p^2-1))=0.
		\end{align*}
        We also have to consider the case that $a_1=0$. The quotient $(L^{\prime\flat})^{\vee,\ge0}/L^{\prime\flat}\simeq\calO_F/\varpi^{a_2/2}$ by sending $\varpi^{-a_2/2}x_2$ to $1$. If  $u^\flat \in ((L^{\prime \flat})^{\vee,\ge 0}\setminus (L^{\prime \flat})^{\vee,\ge 2})/L^{\prime\flat}$, then $t_\bullet(L')=(2,0,1)$ and $\ppden(L')=2$. If $u^\flat \in (L^{\prime \flat})^{\vee,\ge 2}/L^{\prime\flat}$, then $t_\bullet(L')=(1,0,2)$ and $\ppden(L')=2(1-q)$.
        Then
		\begin{align*}
			\sum_{\substack{u^\flat \in(L^{\prime \flat})^{\vee} / L^{\prime \flat} \\ \mathrm{val}(u^\flat) \geq 0}}   \pPden(L^{\prime \flat}+\langle u^\flat+x\rangle)=\p^{a_2/2-1}\left((q-1)\cdot2+2(1-q)\right)=0.
		\end{align*}
		
		Now we assume $L^{\prime \flat}=\langle x_1,x_2\rangle$ is anisotropic with $a_1  \equiv  0\mod 2$  and  $a_2  \equiv  1\mod 2$. If $a_1\geq2$, we have
		\begin{align*}\label{eq: PF decom 2}
			(L^{\prime \flat})^{\vee,\ge 0}=(L^{\prime \flat})^{\vee,\ge 2}\cup (L^{\prime \flat})^{\vee,\ge 1}\setminus (L^{\prime \flat})^{\vee,\ge 2}\cup (L^{\prime \flat})^{\vee,\ge 0}\setminus (L^{\prime \flat})^{\vee,\ge 1}.
		\end{align*}
		If  $u^\flat \in (L^{\prime \flat})^{\vee,\ge 0}\setminus (L^{\prime \flat})^{\vee,\ge 1}$, then   $t_\bullet(L')=(1,0,2)$ and $\ppden(L')=2(1-\p)$.
		If $u^\flat \in (L^{\prime \flat})^{\vee,\ge 1}\setminus (L^{\prime \flat})^{\vee,\ge 2}$,  then   $t_\bullet(L')=(0,1,2)$ and $\ppden(L')=2(1-\p)$.
		If $u^\flat \in (L^{\prime \flat})^{\vee,\ge 2}$,  
		then   $t_\bullet(L')=(0,0,3)$ and $\ppden(L')=2(\p-1)(\p^2-1)$. Notice that
        \begin{align*}
            &(L^{\prime \flat})^{\vee,\ge 0}=\langle \varpi^{-a_1/2}x_1, \varpi^{-(a_2-1)/2}x_2\rangle,\,\,
            (L^{\prime \flat})^{\vee,\ge 1}=\langle \varpi^{1-a_1/2}x_1, \varpi^{-(a_2-1)/2}x_2\rangle,\\&(L^{\prime \flat})^{\vee,\ge 2}=\langle \varpi^{1-a_1/2}x_1, \varpi^{1-(a_2-1)/2}x_2\rangle.
        \end{align*}
		Therefore,
        \begin{align*}
			& \mid   ((L^{\prime \flat})^{\vee,\ge 0}\setminus (L^{\prime \flat})^{\vee,\ge 1})/L^{\prime,\flat} \mid=q^{(a_1+a_2-1)/2}(1-q^{-1}),\,\,\,\,\mid   (L^{\prime \flat})^{\vee,\ge 2}/L^{\prime,\flat}\mid=q^{(a_1+a_2-1)/2-2}\\
			& \mid   ((L^{\prime \flat})^{\vee,\ge 1}\setminus (L^{\prime \flat})^{\vee,\ge 2})/L^{\prime,\flat} \mid=q^{(a_1+a_2-1)/2-1}(1-q^{-1}).
		\end{align*}
		Then we have 
		\begin{align*}
			&\sum_{\substack{u^\flat \in(L^{\prime \flat})^{\vee} / L^{\prime \flat} \\ \mathrm{val}(u^\flat) \geq 0}}   \pPden(L^{\prime \flat}+\langle u^\flat+x\rangle)\\
			&=\p^{(a_1+a_2-1)/2-2}((q^2-q)\cdot2(1-q)+(q-1)\cdot2(1-q)+2(q-1)(q^2-1))=0.
		\end{align*}
        
        If $a_1=0$, then $a_2\geq3$ since $L^{\prime\flat}$ is not horizontal. We have the isomorphism $(L^{\prime\flat})^{\vee,\ge0}/L^{\prime\flat}\simeq\calO_F/\varpi^{(a_2-1)/2}$ by sending $\varpi^{-(a_2-1)/2}x_2$ to $1$. If  $u^\flat \in (L^{\prime\flat})^{\vee,\ge0}/L^{\prime\flat}$ corresponds to an element with valuation $0$, then   $t_\bullet(L')=(1,1,1)$ and $\ppden(L')=2$.
		If $u^\flat$ corresponds to an element with valuation greater than $0$,  then  $t_\bullet(L')=(1,0,2)$. Then we have 
		\begin{align*}
			\sum_{\substack{u^\flat \in(L^{\prime \flat})^{\vee} / L^{\prime \flat} \\ \mathrm{val}(u^\flat) \geq 0}}   \pPden(L^{\prime \flat}+\langle u^\flat+x\rangle)=\p^{(a_2-1)/2-1}(q-1)\cdot2+\p^{(a_2-1)/2-1}\cdot2(1-\p)=0.
		\end{align*}
		
		The other cases $a_1  \equiv  1\mod 2$, $a_2  \equiv  0\mod 2$ and $a_1\equiv a_2\equiv1\mod 2$ can be proved in a similar way, we leave the details to the reader.
	\end{proof}

	\part{Geometric side}
	\section{Special cycles on the Drinfeld space}\label{sec: cycles on Drinfeld space}
	\subsection{Drinfeld upper half plane}\label{drinfeld-upper-half}
	Let $B$ be a division quaternion algebra over $F$ and $O_B$ be the ring of integer of $B$. Fix the following isomorphism of $B$:
	\begin{equation*}
		B\simeq F\langle\delta,\Pi\rangle/\left(\delta^{2}=\eta,\Pi^{2}=\varpi,\delta\Pi=-\Pi\delta\right)
	\end{equation*}
	where $\eta\in\calO_F^{\times}$ is not a square. Denote by $b\mapsto\overline{b}$ the main involution of $B$. Denote by $b\mapsto b^{\ast}\coloneqq\Pi b\Pi^{-1}$ an automorphism of $B$. 
	\par
	Let $E=F(\delta)\subset B$ be an unramified extension of $F$. A special formal $O_B$-module over an $O_{\brF}$-scheme $S$ is a pair $(X,\iota)$, where 
	\begin{enumerate}
		\item $X$ is a formal $\varpi$-divisible  group $X$ of dimension 2 and of height 4;
		\item $\iota: O_B \rightarrow \operatorname{End}_S(X)$ is an $O_B$-action such that   the induced $O_E\otimes \mathcal{O}_S$-module Lie $X$ is, locally on $S$, free of rank 1. 
	\end{enumerate}
	We often drop $\iota$ and just call $X$ a s.f. $O_B$-module. From now on, we will fix a special formal $O_B$-module $\mathbb{X}$ over Spec $\F$ as follows.
	
	Let $\bY$ be the unique 1-dimensional formal $\mathcal{O}_F$-module of relative height 2 over $\F$ as in the introduction. Then its Dieudonn\'e module $\bbD(\bY)$ is a free $\Oo_{\breve{F}}$-module of rank 2. We can choose a basis $\{e,f\}$ of $\bbD(\bY)$ such that
	\begin{equation}
		Fe=f,\ Ff=\varpi e,\ Ve=f,\ V f=\varpi e. \label{polarization on bY}
	\end{equation}
	With respect to this basis, we have
	\begin{equation}\label{action of F,V on Y}\End (\bbD(\bY))\cong \left\{\left(\begin{array}{cc} a &  \varpi b \\
			b^\sigma & a^\sigma
		\end{array}\right)\mid a,b \in \Oo_E \right\}=O_B.\end{equation}
	In particular
	\begin{equation}\label{action of pi on Y}\iota_{\bY}(\Pi)=\begin{pmatrix}0&\varpi\\1&0\end{pmatrix}.\end{equation}

	The framing object $(\bX, \iota_{\bX}, \lambda_\bX)$ in the introduction can be explicitly realized as follows.
	Let $\bX=\bY\times \bY$ and identify $\End(\bX)$ with $\textup{M}_2(O_B)$. Then
	we can define an action of $O_B$ on $\bX$ via
	\begin{equation}\label{eq: action of B on bX}
		\iota_\bX(b)=\left(\begin{array}{cc}
			b & 0 \\
			0 & \Pi b \Pi^{-1}
		\end{array}\right).
	\end{equation}
	Finally, we identify $\bX^\vee =\bX$ and define the principal polarization
	\begin{equation*} 
		\lambda_\bX= \kzxz {0} {1} {1} {0}.
	\end{equation*}
	Then  the Rosati involution associated to $\lambda_\bX$ induces the involution $b \mapsto \overline{b^\ast}=\Pi \overline{b} \Pi^{-1}$ on $B$. This  triple $(\bX, \iota_\bX, \lambda_\bX)$ is the basic Drinfeld triple defined in \cite[Proposition 1.1]{KR3}. This is also the framing object used in \cite{San3,HSY}.
	
	We choose a basis $\{e_0,f_0,e_1,f_1\}$  of $\bbD(\bX)$, the Dieudonn\'e module of $\bX$, such that $\{e_i,f_i\}$ ($i=0,1$) is the basis of $\bbD(\bY)$ for the $i$-th copy of $\bY$. Then we have
	\begin{equation}
		Fe_i=f_i, \ F f_i=\varpi e_i, \ Ve_i=f_i, \ V f_i=\varpi e_i.
	\end{equation}
	\begin{equation}
		\iota_{\mathbb{X}}(\Pi) e_i=f_i,\  \iota_{\mathbb{X}}(\Pi) f_i =\varpi e_i, \ \iota_{\mathbb{X}}(\delta) e_i= (-1)^i \delta e_i,\  \iota_{\mathbb{X}}(\delta) f_i= (-1)^{i+1} \delta f_i.
	\end{equation}
	Denote by $\varphi_0,\varphi_1:E\rightarrow\breve{F}$ the two embeddings. The $\Oo_E$-action on $\bbD(\bX)$ obtained by restricting $\iota_{\bX}$ on $\Oo_E$ induces a natural
	grading on $\bbD(\bX)$:
	\begin{equation}
		\bbD^0=\mathrm{span}_{\OFb} \{e_0, f_1\}, \ \bbD^1=\mathrm{span}_{\OFb} \{e_1, f_0\}.
	\end{equation}
	Here for $\alpha\in \calO_E$ and $m_i\in \bbD_i$, we have  $\iota(\alpha)m_0=\varphi_0(\alpha)\cdot m_0$ and $\iota(\alpha)m_1=\varphi_1(\alpha)\cdot m_1$.

	Let $\operatorname{End}^{\circ}(\mathbb{X})\coloneqq \End(\bX)\otimes_{\Z}\Q$ and 
	\begin{align}
		\operatorname{End}_{O_B}^\circ(\mathbb{X})\coloneqq\left\{x\in\operatorname{End}^{\circ}(\mathbb{X}):x\circ\iota(b)=\iota(b)\circ x\,\,\textup{for all}\,\,b\in B.\right\}.
	\end{align}
	In the following paragraphs, we use $\bV$ to denote the space $\operatorname{End}_{O_B}^\circ(\mathbb{X})$. Notice that we have $\bV=\operatorname{End}_{O_B}^\circ(\mathbb{X}) \simeq \textup{M}_2(F)$. Moreover,
	with the action of $O_B$ on $\bX$ given as in \eqref{eq: action of B on bX}, one can identify $\operatorname{End}_{O_B}^\circ(\mathbb{X})$ with
	\begin{align}\label{eq: bV in M2}
		\{\kzxz{a}{b\Pi}{c\Pi}{d}\in \textup{M}_2(B)\mid a,b,c,d\in F \}.
	\end{align}

	In particular, if $x= \kzxz{a}{b\Pi}{c\Pi}{d}$, then 
	\begin{align}\label{eq: action of x on basis}
		\begin{split}
			xe_0&=ae_0+c\Pi e_1=ae_0+cf_1,\quad     xe_1=b\Pi e_0+d e_1=bf_0+de_1,\\
			xf_0&=af_0+c\Pi f_1=af_0+\varpi ce_1, \quad     xf_1=b\Pi f_0+d f_1=\varpi be_0+df_1.
		\end{split}
	\end{align}
	Therefore, with the basis $\{e_0,f_1,e_1, f_0\}$, we can write 
	\begin{align}\label{eq: x as large matrix}
		x=\begin{pmatrix}
			a & \varpi b & 0 & 0\\
			c & d & 0 & 0\\
			0 & 0 & d & \varpi c\\
			0 & 0 & b & a
		\end{pmatrix}.
	\end{align}

	\begin{definition}
		Let $\mathcal{N}$ be the moduli functor      on  $\mathrm{Nilp}_{\OFb}$ whose $S$-points $\cN(S)$ are the pairs $(X, \varrho )$ where $X$ is a s.f. $O_B$-module   over $S$ and 
		$$
		\varrho: \mathbb{X}  \times_{\text {Spec} \,k} \bar{S} \rightarrow X \times_S \bar{S} 
		$$
		is a quasi-isogeny of height zero.
	\end{definition}
	By a famous result of Drinfeld, the moduli functor $\cN$ is in fact represented by the formal scheme $\hat{\Omega}\times _{\Spf \calO_F}\Spf \OFb$ where $\hat{\Omega}$ is the formal model of the Drinfeld upper half plane.
	
	\subsection{Critical index}
	Denote by $X^{\textup{univ}}$ the universal dimension 2 height 4 $\varpi$-divisible group over $\cN$. Let $z\in\cN(k)$ be a point. Denote by $X_z$ the base change of $X^{\textup{univ}}$ to $k$ via the point $z$. Under the action of $\calO_E$, the Dieudonne module $\bbD(X_z)$ decomposes into the following direct sum
	\begin{equation*}
		\bbD(X_z)=\bbD^{0}(X_z)\oplus\bbD^{1}(X_z),
	\end{equation*}
	where $\calO_E$ acts on $\bbD^{0}(X_z)$ (resp. $\bbD^{1}(X_z)$) by $\varphi_0$ (resp. $\varphi_1$). Let $\textbf{F}_z$ and $\mathbf{V}_z$ be the Frobenius and Verschiebung morphisms on $\bbD(X_z)$. We use the notations of Kudla and Rapoport \cite{KRshimuracurve} and say an index $i\in\{0,1\}$ is critical if 
	$$
	\mathbf{V}_z\left(\bbD^{i}(X_z)\right)=\iota(\Pi)\left(\bbD^{i}(X_z)\right).
	$$
	It is shown in $\textit{loc. cit.}$ that there always exists a critical index.
	\par
	We say a point $z$ is a superspecial point of $\cN$ if both $0$ and $1$ are critical indexes. It is prove by Kudla and Rapoport \cite[Proposition 1.2]{KRshimuracurve} that superspecial points are exactly the non-smooth points of the structural morphism $\cN\rightarrow\Spf\OFb$. We denote the set of superspecial points by $\nss$ in the following paragraphs.
	
	\subsection{The reduced locus of $\cN$}\label{reduced-locus-N-naive}
	It is well-known that the reduced locus of $\hat{\Omega}$ is a union of projective lines parametrized by the vertices in the Bruhat--Tits building $\mathcal{B}$ of $\textup{PGL}_2(F)$. Two projective lines intersect if and only if the corresponding vertices are connected by an edge in the building, i.e.,   
	\begin{equation*}
		\cN^{\textup{red}}=\cN\times_{\OFb}\bbF=\bigcup\limits_{\mathcal{V}\in\mathcal{B}}\bbP(\mathcal{V})_{\bbF},
	\end{equation*}
	where $\bbP(\calV)$ is the projective line of the 2-dimensional $\bbF_q$-vector space $\calV/\varpi\calV$. The group $\textup{PGL}_2(F)$ acts on the reduced locus $\cN^{\textup{red}}$ naturally: for an element $g\in\textup{PGL}_2(F)$, the projective line $\bbP(\calV)$ is mapped isomorphically to $\bbP(g\calV)$. 
	\par
	Kudla and Rapoport give an explicit identification \cite[$\S$1]{KRshimuracurve} in the following way: Let $z\in\cN(\bbF)$ be a point with critical index $i\in\{0,1\}$. The morphism $\mathbf{V}_z^{-1}\iota(\Pi)$ is a Frobenius linear morphism of $\bbD^{i}(X_z)$. Set $\calV_{z,i}=\bbD^{i}(X_z)^{\mathbf{V}_z^{-1}\iota(\Pi)}$, then $\calV_{z,i}$ is an $\calO_F$-module of rank 2 with $\calV_{z,i}\otimes_{\calO_F}\OFb=\bbD^{i}(X_z)$. Our fixed framing object $\bbX$ is superspecial, denote by $\calV_i^{0}$ the corresponding $\calO_F$-module for $\bbX$. Fix an isomorphism $\eta^{0}:U\coloneqq\calV_0^{0}\otimes_{\calO_F}F\xrightarrow{\sim} F^{2}$. The point $z\in\cN(\bbF)$ also gives rise to a height 0 quasi-isogeny $\rho_z:\bbX\rightarrow X_z$. If $0$ is critical, the quasi-isogeny $\rho_z$ defines an isomorphism $\calV_{z,0}\otimes_{\calO_F}F\rightarrow U\xrightarrow{\eta^{0}}F^{2}$. Let $\calV_z$ be the image of $\calV_{z,0}$ under this isomorphism. The point $z$ is mapped to the point of $\bbP(\calV_z)_{\bbF}$ corresponding to the line
	\begin{equation*}
		l=\mathbf{V}_z\bbD^{1}(X_z)/\varpi\bbD^{0}(X_z)\subset\bbD^{0}(X_z)/\varpi\bbD^{0}(X_z)=\calV_z\otimes_{\calO_F}\bbF.
	\end{equation*}
	If $1$ is critical, the quasi-isogeny $\rho_z$ defines an isomorphism $\calV_{z,1}\otimes_{\calO_F}F\rightarrow\calV_{1}^{0}\otimes_{\calO_F}F$. The action of $\Pi$ identifies $\calV_{1}^{0}\otimes_{\calO_F}F$ and $U=\calV_{0}^{0}\otimes_{\calO_F}F$, let $\calV_z$ be the image of $\calV_{z,1}$ in $U$. The point $z$ is mapped to the point of $\bbP(\calV_z)_{\bbF}$ corresponding to the line
	\begin{equation*}
		l=\mathbf{V}_z\bbD^{0}(X_z)/\varpi\bbD^{1}(X_z)\subset\bbD^{1}(X_z)/\varpi\bbD^{1}(X_z)=\calV_z\otimes_{\calO_F}\bbF.
	\end{equation*}
	\par
	We say a lattice $\calV$ is even if it has the same volume (up to $\varpi^{2\bbZ}$) as the lattice $\calV_0^{0}$ in $U$, otherwise we say it is odd. From the identification above, all the $\bbF$-points on the projective line associated to an even lattice have critical index $0$, while the $\bbF$-points on the projective line associated to an odd lattice have critical index $1$. We also have
	\begin{equation*}
		\cN^{\textup{ss}}=\bigcup\limits_{\mathcal{V}\in\mathcal{B}}\bbP(\mathcal{V})(\bbF_q).
	\end{equation*}
	
	\subsection{The action of $\textup{PGL}_2$}\label{action-of-pgl2}
	In this subsection we give an explicit action of the group $\textup{PGL}_2$ on the Drinfeld space $\cN$. We will first describe an action of $\textup{GL}_2$ and finally show that the action factors through $\textup{PGL}_2$. For an element $g\in\textup{GL}_2(F)$, we say $g$ is even (resp. odd) if $n\coloneqq\nu_p(\textup{det}(g))\in\bbZ$ is even (resp. odd). Define $g^{\prime}=\varpi^{-[n/2]}g$, it is another element of $\textup{GL}_2$ whose determinant always has $p$-adic valuation $0$ (even case) or $1$ (odd case). Recall that there is an isomorphism $\textup{End}^{0}_{O_B}(\bbX)\simeq\textup{M}_2(F)$, we can therefore view the element $g$, $g^{\prime}$ as endomorphisms of the framing object $\bbX$.
	\begin{itemize}
		\item If $g$ is even, for an object $(X,\iota,\rho)\in\cN(S)$, define
		\begin{equation*}
			g\curvearrowright(X,\iota,\rho)\longmapsto(X,\iota,\rho\circ g^{\prime-1}).
		\end{equation*}
		\item If $g$ is odd, we first define another action of $O_B$ on $X$ by:
		\begin{equation*}
			\iota^{\prime}:O_B\rightarrow\textup{End}(X),\,\,\,\,a\longmapsto\iota(\Pi a\Pi^{-1}).
		\end{equation*}
		For an object $(X,\iota,\rho)\in\cN(S)$, define
		\begin{equation*}
			g\curvearrowright(X,\iota,\rho)\longmapsto(X,\iota^{\prime},\rho\circ\iota_{\bbX}(\Pi)\circ g^{\prime-1}).
		\end{equation*}
	\end{itemize}
	It's easy to verify that the above formulas give an action of $\textup{GL}_2$ on $\cN$ and the action factors through the quotient group $\textup{PGL}_2$. The induced action of $\textup{PGL}_2$ on the reduced locus $\cN^{\red}$ also comply with the action defined in $\S$\ref{reduced-locus-N-naive}, i.e., it maps $\bbP(\calV)$ to $\bbP(g\calV)$.

	\subsection{Hodge filtrations and coordinates on $\cN$}\label{coordinate-on-N}
	Let $z\in\nss$ be a superspecial point. It is proved in \cite[Proposition 4.3]{HSY} that there is an open formal subscheme $U_z$ of the formal scheme $\cN$ at the point $z$ such that
	\begin{itemize}
		\item [(a).] The formal scheme $U_z\simeq\textup{Spf}\,\OFb[T_0,T_1,(1-T_0^{p-1})^{-1},(1-T_1^{p-1})^{-1}]/\left(\varpi-T_0T_1\right)$.
		\item[(b).] There exists an $\OFb$-basis $e_0,f_1$ of $\bbD^{0}(X_z)$ and $e_1,f_0$ of $\bbD^{1}(X_z)$ such that \begin{itemize}
			\item[(i)] The Frobenius morphism $\mathbf{F}_z$ is given by:
			\begin{equation*}
				\mathbf{F}_z(e_0)=f_0,\,\,\mathbf{F}_z(f_1)=\varpi e_1,\,\,\mathbf{F}_z(e_1)=f_1,\,\,\mathbf{F}_z(f_0)=\varpi e_0.
			\end{equation*}
			\item [(ii)] The Hodge filtration of the $\varpi$-divisible group $X_{U_z}\coloneqq X^{\textup{univ}}\times_\cN U_z$ is given by
			\begin{equation*}
				0\subset\left(f_1\otimes1-e_0\otimes T_0,f_0\otimes1-e_1\otimes T_1\right)\subset\bbD(X_{U_z})(U_z).
			\end{equation*}
			\item[(iii)] The isogeny $\iota(\Pi)\in\textup{End}(X_z)$ induces an endomorphism $\bbD\left(\iota(\Pi)\right)$ of $\bbD(X_z)$ which is given by the following matrix
			\begin{equation*}
				\bbD\left(\iota(\Pi)\right)[e_0,f_1,e_1,f_0]=[e_0,f_1,e_1,f_0]\begin{pmatrix}
					0 & 0 & 0 & \varpi\\
					0 & 0 & 1 & 0\\
					0 & \varpi & 0 & 0\\
					1 & 0 & 0 & 0
				\end{pmatrix}
			\end{equation*}
		\end{itemize}
	\end{itemize}
	We call a basis satisfying the above conditions a $\textit{standard basis}$ at $z$. Notice that there is a natural action of $\Gamma_0(\varpi)$ on the set of standard basis of $z$:
	\begin{align}\label{action-gamma0p}
		\Gamma_0(\varpi)\ni\begin{pmatrix}
			a & b\\
			\varpi c & d
		\end{pmatrix}\curvearrowright[e_0,f_1,&e_1,f_0]\\&\longmapsto[bf_1+de_0,af_1+\varpi ce_0, ae_1+cf_0,\varpi be_1+df_0].\notag
	\end{align}
	\par
	The formal scheme $\cN$ is covered by open formal subschemes described in (a), i.e., 
	\begin{equation*}
		\cN=\bigcup\limits_{z\in\nss}U_z.
	\end{equation*}

	\subsection{The space of special homomorphisms}
	\begin{definition}\label{special-hom-on-N}
		The space of special $\calY$-homomorphisms of $\bbX$ is defined to be
		\begin{equation*}
			\bbV^{1}\coloneqq\{x\in\textup{End}^{\circ}(\bbX):x\circ\iota(a)=\iota(a^{\ast})\circ x,\,\,\textup{tr}\left(\iota(\Pi)\circ x\right)=0.\}.
		\end{equation*}
		Here the trace map is taken on the Dieudonne module of $\bbX$ and the isomorphism $b\mapsto b^{\ast}$ is defined in $\S$\ref{drinfeld-upper-half}. The space of special $\calZ$-homomorphisms of $\bbX$ is defined to be
		\begin{equation*}
			\bbV^{0}\coloneqq\textup{M}_2(F)^{\textup{tr}=0}\subset\bbV=\textup{End}_{O_B}^{0}(\bbX).
		\end{equation*}
	\end{definition}
	\begin{remark}\label{quadratic-form}
		The 3-dimensional $F$-vector space $\bbV^{0}$ admits a natural quadratic form $q^{0}$ given by the negative determinant, it can also be checked that we have
		\begin{equation*}
			q^{0}(x)=-\det(x)=x\circ x\,\,\textup{for all}\,\,x\in\bbV^{0}.
		\end{equation*}
		\par
		It is proved by Terstiege \cite{Ter08} that the space $\bbV^{1}$ is also a 3-dimensional $F$-vector space because there is a bijection between $\bbV^{0}$ and $\bbV^{1}$ given by the following way: $x\in\bbV^{0}\mapsto\iota(\Pi)\circ x\in\bbV^{1}$. Let $H\subset\bbV^{0}$ (resp. $H\subset\bbV^{1}$) be a subset, we use $H[1]\subset\bbV^{1}$ (resp. $H[-1]\subset\bbV^{0}$) to denote the image of $H$ under (resp. the inverse of) this isomorphism. We can equip the space $\bbV^{1}$ with a natural quadratic form $q^{1}$ given in the following way: for an element $x\in\bbV^{1}$, define
		\begin{equation*}
			q^{1}(x)=\varpi\cdot q^{0}\left(x[-1]\right).
		\end{equation*}
        Terstiege also defined an quadratic form $q^{\textup{Ter}}$ on $\bbV^1$ in loc. cit. (here the element $b_\ast$ in loc. cit. is $\Pi$), the relation between the above two quadratic forms is $q^{\textup{Ter}}(x)=\varpi q^1(x)$.
	\end{remark}
	
	\subsection{Special cycles on $\cN$}
	Denote by $\left(X^{\univ},\rho^{\univ}\right)$ the universal $\varpi$-divisible group over the formal scheme $\cN$. Following \cite{KRshimuracurve} and \cite{Ter08}, we give the following definition of special cycles on $\cN$:
	\begin{definition}\label{special-cycle-on-N} 
		(a). For a subset $H\subset\bbV^{0}$, define the special $\calZ$-cycle $\mathcal{Z}_{\cN}(H)\subset\cN$ to be the closed formal subscheme cut out by the conditions,
		\begin{equation*}
			\rho^{\textup{univ}}\circ x \circ (\rho^{\textup{univ}})^{-1}\in \textup{End}(X^{\textup{univ}});
		\end{equation*}
		for all $x\in H$.
		\par
		(b). For a subset $H\subset\bbV^{1}$, define the special $\calY$-cycle $\calY_{\cN}(H)\subset\cN$ to be the closed formal subscheme cut out by the conditions,
		\begin{equation*}
			\rho^{\textup{univ}}\circ x \circ (\rho^{\textup{univ}})^{-1}\in \textup{End}(X^{\textup{univ}});
		\end{equation*}
		for all $x\in H$.    
	\end{definition}
    \begin{remark}\label{rem:yz on N}
        The special $\calZ$-cycle is the special cycle studied by Kudla and Rapoport in \cite[Definition 2.1]{KRshimuracurve}. The special $\calY$-cycle is the special cycle studied by Terstiege in \cite[Definition 2.1]{Ter08}.
    \end{remark}
    \begin{remark}\label{rem: with HZZ}
        By a theorem of Drinfeld \cite{D} (see also \cite[Proposition 1.1]{KR3} and \cite{BC}), for every point $(X,\rho)\in\cN(S)$, there exists a principal polarization $\lambda$ on $X$ whose Rosati involution restricts to $b\mapsto\overline{b^{\ast}}$ on $B$. The morphism
\[
    (X,\rho)\longmapsto
    \bigl(X,\iota:\calO_F[\delta]\longrightarrow\textup{End}(X),\lambda,\rho\bigr)
\]
defines a closed immersion of $\cN$ into the formal scheme $\calM^{\textup{HB}}$ of \cite{Ter11}, identifying $\cN$ with the special divisor on $\calM^{\textup{HB}}$ associated with the element $\Pi$; see also \cite[Example 4.5.3(iii)]{LiZhang-orthogonalKR}.

It follows from \cite[Theorem 4.4.1]{HZZ} that $\cN$ is a GSpin Rapoport--Zink space with almost self-dual level structure. In loc. cit., the authors provide a systematic construction of $\calZ$-cycles and $\calY$-cycles on such spaces. Note, however, that our conventions for these cycles are interchanged relative to theirs: the $\calZ$-cycles and $\calY$-cycles on $\cN$ correspond, respectively, to the $\calY$-cycles and $\calZ$-cycles defined in \cite[Definitions 4.5.1 and 5.1.1]{HZZ}.
    \end{remark}

	\subsection{Blow up of $\cN$}
	The set $\cN^\mathrm{ss}$ is a disjoint union of $\Spec\bbF$-points on $\calN$, therefore we can view it as a closed subscheme of $\cN$. Let $\pi_{\cN}: \cN^{\bl}\to \cN$ be the blow up of $\cN$ along $\cN^\mathrm{ss}$. 
	\begin{definition}
		Let $H\subset\bbV^{0}$ (resp. $\bbV^{1}$) be a subset. Define
		\begin{equation*}
			\calZ_{\cN^{\bl}}(H)=\calZ_{\cN}(H)\times_{\cN}\cN^{\bl}\,\,(\textup{resp. }\calY_{\cN^{\bl}}(H)=\calY_{\cN}(H)\times_{\cN}\cN^{\bl}).
		\end{equation*}
		If $H=\{x\}$ consists of a single element, we simply use $\calZ_{\cN^{\bl}}(x)$ (resp. $\calY_{\cN^{\bl}}(x)$) to denote it.
	\end{definition}
	\begin{remark}
		Although $\cN$ is already regular, according to \cite{PZ22} and \cite{HZZ}, the  $\cN^\bl$ is the more canonical space to consider. Indeed, we will show that although $\cZ_{\cN}(x)$ is not a Cartier divisor in general, but $\cZ_{\cN^\bl}(x)$ is indeed a Cartier divisor (Corollary \ref{divisor-on-blow-up-N}).

        The special cycles $\cZ_\cN(H)$ are studied in \cite{KRshimuracurve}. To remedy the fact that $\cZ_\cN(x)$ is not a divisor, they defined purified special cycle $\calZ_\cN^{\mathrm{pure}}(x)$ by deleting embedded points. They proved that the derived intersection between two purified special divisors $\calZ_\cN^{\mathrm{pure}}(x)$ and $\calZ_\cN^{\mathrm{pure}}(y)$ only depends on the lattice spanned by $x$ and $y$ (Theorem 5.1 of loc. cit.). We prove this fact for the derived intersection of $\calZ_\cN^{\mathrm{bl}}(x)$ and $\calZ_\cN^{\mathrm{bl}}(y)$ in a different way (Lemma \ref{linear-invariance-N}).
	\end{remark}

	\section{Special cycles on the product of Drinfeld spaces}\label{sec: product}
	\subsection{Special cycles on the product}
	Denote by $\calN^2$ the product of $\calN$ over $\OFb$. For an $\OFb$-scheme where $\varpi$ is locally nilpotent, the set $\calN^2(S)$ consists of a pair of s.f. $O_B$-modules $\left((X_1,\rho_1),(X_2,\rho_2)\right)$. Denote by 
	\begin{equation}
		\left((X_1^{\textup{univ}},\rho_1^{\univ}),(X_2^{\univ},\rho_2^{\univ})\right)
	\end{equation}
	the universal object over $\calN^{2}$. Denote by $\bbV$ the space $\operatorname{End}^{0}_{O_B}(\bbX)$, recall that $\bbV\simeq\textup{M}_2(F)$.
	\begin{definition}\label{Z-Y-cycles}
		For a subset $H\subset \bbV$. 
		\begin{itemize}
			\item Define the special cycle $\mathcal{Z}_{\cN^{2}}(H)\subset\cN^{2}$ to be the closed formal subscheme cut out by the conditions,
			\begin{equation*}
				\rho_2^{\textup{univ}}\circ x \circ (\rho_1^{\textup{univ}})^{-1}\in \textup{Hom}(X_1^{\textup{univ}}, X_2^{\textup{univ}});
			\end{equation*}
			for all $x\in H$.
			\item Define the special cycle $\calY_{\cN^{2}}(H)\subset\cN^{2}$ to be the closed formal subscheme cut out by the conditions,
			\begin{equation*}
				\rho_2^{\textup{univ}}\circ \iota_\mathbb{X}(\Pi)\circ x \circ (\rho_1^{\textup{univ}})^{-1}\in \textup{Hom}(X_1^{\textup{univ}}, X_2^{\textup{univ}});
			\end{equation*}
			for all $x\in H$.
		\end{itemize}    
	\end{definition}
    The $\calZ$-cycles and $\calY$-cycles can be transformed to each other under isomorphisms of $\calN^{2}$. Let $g\in\textup{GL}_2(F)$ be an element. Denote by $f_g$ the following automorphism of $\cN^{2}$:
	\begin{equation}\label{fg}
		f_g:\cN^{2}\xrightarrow{(\textup{id},g)}\cN^{2}.
	\end{equation}
    It's easy to verify that $f_{g_1g_2}=f_{g_1}\circ f_{g_2}$.
	\begin{lemma}\label{z-y-fg}
		Let $H\subset\bbV$ be a subset. Let $g\in\textup{GL}_2(F)$ be an element. Let $g^{\prime}=\varpi^{-[\nu_\varpi(\det g)/2]}g$. We have
		\begin{align*}
			&f_g^{\ast}\calZ_{\calN^2}(H)\coloneqq\calZ_{\calN^2}(H)\times_{\cN^{2},f_g}\cN^2=\begin{cases}
				\calZ_{\calN^2}(g^{\prime-1}H), &\textup{if $g$ is even;}\\
				\calY_{\calN^2}(g^{\prime-1}H), &\textup{if $g$ is odd.}
			\end{cases}\\
			&f_g^{\ast}\calY_{\calN^2}(H)\coloneqq\calY_{\calN^2}(H)\times_{\cN^2,f_g}\cN^2=\begin{cases}
				\calY_{\calN^2}(g^{\prime-1}H), &\textup{if $g$ is even;}\\
				\calZ_{\calN^2}(\varpi g^{\prime-1}H), &\textup{if $g$ is odd.}
			\end{cases}
		\end{align*}
	\end{lemma}
	\begin{proof}
		We only give the proof for the first identity with odd $g$. Let $z\in f_g^{\ast}\calZ_{\calN^2}(H)(S)$ be an object, it is represented by a pair $\left((X_1,\iota_1,\rho_1),(X_2,\iota_2,\rho_2)\right)\in\cN^2(S)$ such that
        \begin{equation*}
            \left((X_1,\iota_1,\rho_1),(X_2,\iota_2^\prime,\rho_2\circ\iota_\mathbb{X}(\Pi)\circ g^{\prime-1}\right)\in\calZ_{\cN^2}(H),
        \end{equation*}
        which is equivalent to saying that for all elements $x\in H$, the quasi-isogeny
        \[\left(\rho_2\circ\iota_\mathbb{X}(\Pi)\circ g^{\prime-1})\right)\circ x\circ\rho_1^{-1}:X_1\dashrightarrow X_2\]
        lifts to an isogeny from $X_1$ to $X_2$. Therefore the quasi-isogeny $\rho_2\circ\left(\iota_\mathbb{X}(\Pi)\circ g^{\prime-1}x\right)\circ\rho_1^{-1}$ lifts to an isogeny from $X_1$ to $X_2$, hence $z\in\calY_{\cN^2}(g^{\prime-1}H)$, so $f_g^{\ast}\calZ_{\calN^2}(H)\subset\calY_{\cN^2}(g^{\prime-1}H)$. The converse direction can be proved similarly.
	\end{proof}

	\subsection{The local Hecke correspondences}\label{local-hecke}
	In $\S$\ref{action-of-pgl2}, we defined an action of the group $\textup{PGL}_2$ on the formal scheme $\cN$.
	\begin{definition}
		Let $x\in\bbV$ be an element such that $\textup{det}(x)\neq0$. Define the local Hecke correspondence associated to the element $x$ to be the graph $\Gamma_x$ of the action on $\cN$ defined by $x$.
	\end{definition}
	By the above definition, the local Hecke correspondence associated to the element $x$ is a closed formal subscheme of $\cN^{2}$ which is isomorphic to $\cN$.
	\begin{lemma}\label{hecke-in-spe}
		Let $x\in\bbV$ be an element such that $\nu_\varpi(\textup{det}(x))\geq0$, we have $\Gamma_x\subset\calZ_{\cN^{2}}(x)$. Moreover, if $\nu_\varpi(\textup{det}(x))\geq1$, we have $\Gamma_x\subset\calY_{\cN^{2}}(\varpi^{-1}x)$.
	\end{lemma}
	\begin{proof}
		We only need to consider the cases when $\nu_\varpi(\textup{det}(x))=0$ or $1$. We only give the verification for the case $\nu_\varpi(\textup{det}(x))=1$. For an $\OFb$-scheme $S$, every object in $\Gamma_x(S)$ takes the following shape:
		\begin{equation*}
			\left((X,\iota,\rho),(X,\iota^{\prime},\rho\circ\iota_\bbX(\Pi)\circ x^{-1})\right)
		\end{equation*}
		We have the following commutative diagram,
		\begin{equation*}
			\begin{tikzcd}
				\bbX \arrow[rr,"\rho"]  \arrow[d, "\iota_\bbX(\Pi\varpi^{-1}x)"'] & & X \arrow[d, "\mathrm{id}"]\\
				\bbX \arrow[rr, "\rho\circ\iota_{\bbX}(\Pi)\circ x^{-1}"] & & X
			\end{tikzcd}
		\end{equation*}
		Therefore we can conclude that $\Gamma_x\subset\calY_{\cN^{2}}(\varpi^{-1}x)\subset\calZ_{\cN^{2}}(x)$.
	\end{proof}

	\subsection{Local equations of special cycles}
	Let $(z,z^{\prime})\in\cN^{2}(\bbF)$ be a pair of superspecial points. Let $x\in\bbV$ be an element. Let $\{e_0,f_1,e_1,f_0\}$, $\{e_0^{\prime},f_1^{\prime},e_1^{\prime},f_0^{\prime}\}$ be the standard basis of $\bbD(X_z)$ and $\bbD(X_{z^{\prime}})$ described in $\S$\ref{coordinate-on-N}. Let $U_z, U_{z^{\prime}}$ be the open formal subscheme with the following identifications
	\begin{align}\label{uzuz}
		U_z&\simeq\textup{Spf}\,\OFb[T_0,T_1,(1-T_0^{q-1})^{-1},(1-T_1^{q-1})^{-1}]/\left(\varpi-T_0T_1\right),\\
		U_{z^{\prime}}&\simeq\textup{Spf}\,\OFb[T_0',T_1',(1-T_0^{\prime q-1})^{-1},(1-T_1^{\prime q-1})^{-1}]/\left(\varpi-T_0^{\prime}T_1^{\prime}\right).\label{uzuz2}
	\end{align}
	%\tc{Maybe we can remark somewhere that this $x$ can be regarded as an special endomorphism of $X_z\times X_{z'}$ somewhere (so that $\kzxz{0}{x}{\bar{x}}{0}^2=\Nm(x)$)?}
	Define $U_{z,z^{\prime}}=U_z\times_{\OFb}U_{z^{\prime}}$.
	\begin{lemma}\label{special-homo-matrix}
		Let $x=\kzxz{a}{b\Pi}{c\Pi}{d}\in\bbV$ where we use the identification as in \eqref{eq: bV in M2}. The quasi-isogeny $\rho_{z^{\prime}}\circ x\circ\rho_z^{-1}:X_z\rightarrow X_{z^{\prime}}$ induces a $\Breve{F}$-homomorphism $\bbD(x)_{z,z^{\prime}}$ from the $\breve{F}$-vector space $\bbD(X_z)[\frac{1}{\varpi}]$ to $\bbD(X_{z^{\prime}})[\frac{1}{\varpi}]$. 
		\begin{itemize}
			\item [(a).]Under the basis $\{e_0,f_1,e_1,f_0\}$, $\{e_0^{\prime},f_1^{\prime},e_1^{\prime},f_0^{\prime}\}$, the homomorphism $\bbD(x)_{z,z^{\prime}}$ takes the following form
			\begin{equation}\label{matrix-x}
				\bbD(x)_{z,z^{\prime}}[e_0,f_1,e_1,f_0]=[e_0^{\prime},f_1^{\prime},e_1^{\prime},f_0^{\prime}]\begin{pmatrix}
					a & \varpi b & 0 & 0\\
					c & d & 0 & 0\\
					0 & 0 & d & \varpi c\\
					0 & 0 & b & a
				\end{pmatrix}
			\end{equation}
			where $a,b,c,d\in F$. 
			\item[(b).] The point $(z,z^{\prime})\in\calZ_{\cN^{2}}(x)$ if and only if $a,b,c,d\in\calO_F$. In that case the special cycle $\calZ_{\cN^{2}}(x)$ is cut out by the following equations on the formal subscheme $U_{z,z^{\prime}}$:
			\begin{align*}
				cT_0T_0^{\prime}+aT_0-dT_0^{\prime}-\varpi b=0,\\
				bT_1T_1^{\prime}+dT_1-aT_1^{\prime}-\varpi c=0.
			\end{align*}
			\item[(c).] the point $(z,z^{\prime})\in\calY_{\cN^{2}}(x)$ if and only if $a,\varpi b,\varpi c,d\in\calO_F$. In that case the special cycle $\calY_{\cN^{2}}(x)$ is cut out by the following equations on the formal subscheme $U_{z,z^{\prime}}$:
			\begin{align*}
				aT_0T_1^{\prime}-\varpi bT_1^{\prime}+\varpi cT_0-\varpi d=0,\\
				dT_0^{\prime}T_1+\varpi bT_1-\varpi cT_0^{\prime}-\varpi a=0.
			\end{align*}
		\end{itemize}    
	\end{lemma}
	\begin{proof}
		The statement   $(a)$ is simply \eqref{eq: x as large matrix}.
		\par
		For $(b)$, the first statement is clear by $(a)$. Let $\calI\subset\calO_{U_{z,z^{\prime}}}$ be the ideal of the special cycle $\calZ_{\cN^{2}}(x)$. Define $R=\calO_{U_{z,z^{\prime}}}/\calI^{2}$ and $\overline{R}=\calO_{U_{z,z^{\prime}}}/\calI=\calO_{\calZ_{\cN^{2}}(x)}$. The formal scheme $\textup{Spf}\,R$ is an object in $\textup{NCRIS}_{\OFb}(\calZ_{\cN^{2}}(x)/\textup{Spec}\,\OFb)$. Denote by $X$ (resp. $X^{\prime}$) the universal $\varpi$-divisible group over $U_z$ (resp. $U_{z^{\prime}}$). By $\S$\ref{coordinate-on-N}, the Hodge filtration of $X$ (resp. $X^{\prime}$) is generated by the following elements:
		\begin{equation*}
			f_1-T_0e_0,\,\,\,\,f_0-T_1e_1\,\,\textup{(resp. $f_1^{\prime}-T_0^{\prime}e_0^{\prime},\,\,\,\,f_0^{\prime}-T_1^{\prime}e_1^{\prime}$)}.
		\end{equation*}
		By the functoriality established by J-F Boutot and Henri Carayol in \cite[Lemma (7.3)]{BC}, the two generators of the Hodge filtration of $\bbD(X)_R$ are mapped to $\bbD(X^{\prime})_R$ in the following way:
		\begin{align*}
			f_1-T_0e_0\mapsto (d-cT_0)f_1^{\prime}+(\varpi b-aT_0)e_0^{\prime};\\
			f_0-T_1e_1\mapsto (a-bT_1)f_0^{\prime}+(\varpi c-dT_1)e_1^{\prime}.
		\end{align*}
		Clearly the image of $f_1-T_0e_0\in\bbD^{0}(X)_R$ (resp. $f_0-T_1e_1\in\bbD^{1}(X)_R$) should lie in the submodule $\textup{Fil}^1\bbD^{0}(X^{\prime})_R$ (resp. $\textup{Fil}^1\bbD^{1}(X')_R$). Therefore we get 
		\begin{equation*}
			-T_0^{\prime}(d-cT_0)=\varpi b-aT_0,\,\,\,\,-T_1^{\prime}(a-bT_1)=\varpi c-dT_1.
		\end{equation*}
		Therefore the equations listed in $(b)$ generate $\calI/\calI^{2}$. By the Nakayama lemma, they generate the whole ideal $\calI$. The proof of $(c)$ is similar, so we omit it.
	\end{proof}
	
	\subsection{The reduced locus of $\cN^{2}$}\label{reduced-locus-product}
	The goal of this section is to give a detailed description of the reduced locus of the formal scheme $\cN^{2}$ in terms of vertex lattices in $\bbV$. Notice that the reduced locus of $\cN^{2}$ is just the reduction mod $\varpi$ of $\cN^{2}$, i.e.,
	\begin{equation*}
		\cN^{2,\textup{red}}=\cN^{2}\times_{\OFb}\bbF=\left(\cN\times_{\OFb}\bbF\right)\times_{\bbF}\left(\cN\times_{\OFb}\bbF\right)=\cN^{\textup{red}}\times_{\bbF}\cN^{\textup{red}}.
	\end{equation*}
	Hence $\cN^{2,\textup{red}}$ is a union of product of projective lines.
	\par
	Let's fix a point $z_0\in\cN(\bbF)$ which corresponds to the framing object $(\bbX,\textup{id})$. Recall that in $\S$\ref{reduced-locus-N-naive}, we defined $\calV_i^{0}=\bbD^{i}(\bbX)^{\mathbf{V}_{z_0}\iota(\Pi)^{-1}}$ for $i=0,1$. The $\calO_F$-lattice $\calV_0^{0}$ span the vector space $U$, we also identify the $\calO_F$-lattice $\calV_1^{0}$ with $\iota(\Pi)\calV_1^{0}\subset U$. 
    
    Based on these identifications, we consider the following vertex lattices in $\mathbb{V}$.
	\begin{itemize}
		\item Type 2: Let $\Lambda_2^{0}\subset\bbV$ be a vertex lattice of type $2$ such that under the standard basis ${e_0,f_1,e_1,f_0}$ of $\bbD(\bbX)$, the lattice $\Lambda_2^{0}$ consists of the following elements
		\begin{equation}
			\begin{pmatrix}
				a & \varpi b & 0 & 0\\
				c & d & 0 & 0\\
				0 & 0 & d & \varpi c\\
				0 & 0 & b & a
			\end{pmatrix},
		\end{equation}
		where $a,b,c,d\in\calO_F$. By Lemma \ref{special-homo-matrix}(b), we get $\calZ(\Lambda_2^{0})=(z_0,z_0)\in\cN^{2}(\bbF)$ is a single point.
		\item Type 4a: Let $\Lambda_4^{0}\subset\bbV$ be a vertex lattice of type $4$ such that under the standard basis ${e_0,f_1,e_1,f_0}$ of $\bbD(\bbX)$, the lattice $\Lambda_4^{0}$ consists of the following elements
		\begin{equation}
			\begin{pmatrix}
				\varpi a & \varpi b & 0 & 0\\
				c & d & 0 & 0\\
				0 & 0 & d & \varpi c\\
				0 & 0 & b & \varpi a
			\end{pmatrix},
		\end{equation}
		where $a,b,c,d\in\calO_F$. By Lemma \ref{special-homo-matrix}(b), we get $\calZ(\Lambda_4^{0})=\bbP(\calV_{0}^{0})\times_{\bbF}\bbP(\calV_1^{0})$.
		\item Type 4b: Let $\Lambda_4^{\prime0}\subset\bbV$ be a vertex lattice of type $4$ such that under the standard basis ${e_0,f_1,e_1,f_0}$ of $\bbD(\bbX)$, the lattice $\Lambda_4^{\prime0}$ consists of the following elements
		\begin{equation}
			\begin{pmatrix}
				a & \varpi b & 0 & 0\\
				c & \varpi d & 0 & 0\\
				0 & 0 & \varpi d & \varpi c\\
				0 & 0 & b & a
			\end{pmatrix},
		\end{equation}
		where $a,b,c,d\in\calO_F$. By Lemma \ref{special-homo-matrix}(b), we get $\calZ(\Lambda_4^{\prime0})=\bbP(\calV_{1}^{0})\times_{\bbF}\bbP(\calV_0^{0})$.
		\item Type 0a: Let $\Lambda_0^{0}\subset\bbV$ be a vertex lattice of type $0$ such that under the standard basis ${e_0,f_1,e_1,f_0}$ of $\bbD(\bbX)$, the lattice $\Lambda_0^{0}$ consists of the following elements
		\begin{equation}\label{0a}
			\begin{pmatrix}
				a & b & 0 & 0\\
				c & d & 0 & 0\\
				0 & 0 & d & \varpi c\\
				0 & 0 & \varpi^{-1}b & a
			\end{pmatrix},
		\end{equation}
		where $a,b,c,d\in\calO_F$. By Lemma \ref{special-homo-matrix}(c), we get $\calY(\Lambda_0^{0})=\bbP(\calV_{0}^{0})\times_{\bbF}\bbP(\calV_0^{0})$.
		\item Type 0b: Let $\Lambda_0^{\prime0}\subset\bbV$ be a vertex lattice of type $0$ such that under the standard basis ${e_0,f_1,e_1,f_0}$ of $\bbD(\bbX)$, the lattice $\Lambda_0^{\prime0}$ consists of the following elements
		\begin{equation}
			\begin{pmatrix}
				a & \varpi b & 0 & 0\\
				\varpi^{-1}c & d & 0 & 0\\
				0 & 0 & d & c\\
				0 & 0 & b & a
			\end{pmatrix},
		\end{equation}
		where $a,b,c,d\in\calO_F$. By Lemma \ref{special-homo-matrix}(c), we get $\calY(\Lambda_0^{\prime0})=\bbP(\calV_{1}^{0})\times_{\bbF}\bbP(\calV_1^{0})$.
	\end{itemize}
	\par
	  Let $\Lambda\in\textup{Vert}(\bbV)$. The type $t(\Lambda)$ of $\Lambda$ must be $0, 2$ or $4$. In the following, denote by $\textup{Vert}^t(\mathbb{V})$ the set of vertex lattices of type $t$. Notice that $\textup{GSpin}(\bbV)\simeq\textup{GL}_2\times_{\bbG_m}\textup{GL}_2$, there exists an element $(g_1,g_2)\in\textup{GSpin}(\bbV)$ such that $g_1\Lambda g_2^{-1}$ equal to one of the 5 types of vertex lattices listed above by the following lemma.
    \begin{lemma}\label{lem: transitive action}
        Let $W$ be a nondegenerate quadratic space over $F$. The group $\mathrm{GSpin}(W)$ acts transitively on the set $\mathrm{Vert}^t(W)$.
    \end{lemma}
    \begin{proof}
Every vertex lattice of type $t$ admits a Jordan decomposition
\[
    \Lambda\simeq L_0\obot L_1,
    \qquad
    \operatorname{rk}(L_0)=\dim W-t,\quad
    \operatorname{rk}(L_1)=t,
\]
where $L_0$ is self-dual and $L_1$ is $\varpi$-modular.
Their determinant square classes are determined by $t$ and the
determinant and Hasse invariant of $V$.
The classification of unimodular lattices therefore implies that any
two vertex lattices of type $t$ are isometric; see
\cite[\S2.2, especially (2.2.3.1)]{HeZhou-vertex}.
Thus $\mathrm{O}(W)(F)$ acts transitively on $\mathrm{Vert}^{t}$.

Negating one vector in an orthogonal integral basis
gives an isometry of determinant $-1$ stabilizing a given vertex
lattice. Hence $\mathrm{SO}(W)(F)$ also acts transitively.
Finally, the exact sequence
\[
    1\longrightarrow\mathbb G_m
    \longrightarrow\mathrm{GSpin}(W)
    \longrightarrow\mathrm{SO}(W)
    \longrightarrow1
\]
and Hilbert 90 imply that
$\mathrm{GSpin}(W)(F)\to\mathrm{SO}(W)(F)$ is surjective.
The assertion follows.
    \end{proof}
    Define
	\begin{equation*}
		\calV(\Lambda)=\begin{cases}
			\calZ_{\cN^2}(\Lambda), &\textup{if $t(\Lambda)=2,4$;}\\
			\calY_{\cN^2}(\Lambda), &\textup{if $t(\Lambda)=0$.}
		\end{cases}
	\end{equation*}
	Since the group $\textup{PGL}_2(F)$ acts transitively on the set of projective lines in $\cN^{\textup{red}}$, we conclude that
	\begin{equation}\label{reduced-locus-N2}
		\cN^{2,\textup{red}}=\bigcup\limits_{\Lambda\in\textup{Vert}(\bbV)}\calV(\Lambda),\,\,\,\,\cN^{2,\textup{ss}}=\bigcup\limits_{\Lambda\in\textup{Vert}^{2}(\bbV)}\calV(\Lambda).
	\end{equation}
	\begin{lemma}\label{rough-int}
		Let $x\in\bbV$ be an element. Let $\Lambda\in\textup{Vert}^t(\bbV)$ be a vertex lattice. Then
		\begin{itemize}
			\item [(a).] If $t=2$, the intersection $\cZ_{\cN^{2}}(x)\cap\calV(\Lambda)\neq\varnothing$ if and only if $x\in\Lambda$. In that case we also have $\calV(\Lambda)\subset\cZ_{\cN^{2}}(x)$.
			\item [(b).] If $t=4$, the intersection $\cZ_{\cN^{2}}(x)\cap\calV(\Lambda)\neq\varnothing$ if and only if the lattice $\Lambda^{\prime}\coloneqq\langle x\rangle+\Lambda\in\textup{Vert}(\bbV)$. In that case, we have $\cZ_{\cN^{2}}(x)\cap\calV(\Lambda)=\calV(\Lambda^{\prime})$.
			\item [(c).] If $t=0$, the intersection $\cZ_{\cN^{2}}(x)\cap\calV(\Lambda)\neq\varnothing$ if and only if $x\in\Lambda$. Moreover, the scheme $\calV(\Lambda)\subset\cZ_{\cN^{2}}(x)$ if and only if $x\in\varpi\Lambda$.
		\end{itemize}
	\end{lemma}
	\begin{proof}
		The statement involving $t=2$ is just another interpretation of Lemma \ref{special-homo-matrix}$(b)$.
		\par
		Next we consider the case $t=4$. It clear that $\calZ_{\cN^{2}}(x)\cap\calV(\Lambda)=\calZ_{\cN^{2}}(x)\cap\calZ_{\cN^{2}}(\Lambda)=\calZ_{\cN^{2}}(\Lambda^{\prime})$. The intersection $\cZ_{\cN^{2}}(x)\cap\calV(\Lambda)\neq\varnothing$ if and only if $\calZ_{\cN^{2}}(\Lambda^{\prime})\neq\varnothing$. If $\calZ_{\cN^2}(\Lambda')\neq\varnothing$, the lattice $\Lambda'$ must be integral. Hence 
        \begin{equation*}
            \Lambda\subset\Lambda'\subset(\Lambda')^\vee\subset\Lambda^\vee,
        \end{equation*}
        Therefore the lattice $\Lambda^{\prime}$ is vertex because $\Lambda$ is.
        If $\Lambda'$ is a vertex lattice, we clearly have $\calZ_{\cN^2}(\Lambda')\neq\varnothing$. Therefore the intersection $\cZ_{\cN^{2}}(x)\cap\calV(\Lambda)\neq\varnothing$ if and only if the lattice $\Lambda^{\prime}$ is vertex.
		\par
		Finally we consider the case $t=0$. We assume that we are in the case that $\Lambda=\Lambda_0^{0}$ is of Type 0a listed above. Then $\calV(\Lambda)=\bbP(\calV_0^{0})\times_\bbF\bbP(\calV_0^{0})$. If $\calZ_\cN^{2}(x)\cap\calV(\Lambda)\neq\varnothing$, let $(z,z^{\prime})\in\calV(\Lambda)(\bbF)$ such that $(z,z^{\prime})\in\calZ_\cN^{2}(x)\cap\calV(\Lambda)$. The isogeny $x$ induces an $\OFb$-linear morphism $\bbD(X_z)\rightarrow\bbD(X_{z^{\prime}})$, hence $\bbD^{0}(X_z)\rightarrow\bbD^{0}(X_{z^{\prime}})$. Notice that $\bbD^{0}(X_z)\simeq\calV_0^{0}\otimes_{\calO_F}\OFb$ and $\bbD^{0}(X_{z^{\prime}})\simeq\calV_0^{0}\otimes_{\calO_F}\OFb$ by the framings $\rho_z$ and $\rho_{z^{\prime}}$. Therefore the matrix of $\bbD(x)$ under the standard basis is given by formula $(\ref{0a})$, i.e., $x\in\Lambda$.
		\par
		If $x\in\Lambda$ whose matrix as an $\calO_F$-linear map of $\bbD(\bbX)$ is given by (\ref{0a}). Let $z\in\bbP(\calV_0^{0})(\bbF)$ be a point corresponding to the line $[l_z]\subset\calV_0^{0}/\varpi\calV_0^{0}$. The image $\bbD(x)([l_z])$ is either $0$ or a line in $\calV_0^{0}/\varpi\calV_0^{0}$. If the image is $0$, then $z\times\bbP(\calV_0^{0})\in\calZ_{\cN^{2}}(x)\cap\calV(\Lambda)$. If the image is another line which corresponds to $z^{\prime}\in\bbP(\calV_0^{0})(\bbF)$, we get $(z,z^{\prime})\in\calZ_{\cN^{2}}(x)\cap\calV(\Lambda)$. In both cases, the intersection $\calZ_{\cN^{2}}(x)\cap\calV(\Lambda)$ is nonempty. Moreover, if $\calV(\Lambda)=\bbP(\calV_0^{0})\times_\bbF\bbP(\calV_0^{0})$ is contained in $\calZ_{\cN^{2}}(x)$, the morphism between $\calV_0^{0}$ must be $0$ modulo $\varpi$, i.e., $x\in\varpi\Lambda$.
	\end{proof}

	\subsection{A regular model}\label{opencover}
	Denote by $\cN^{2,\textup{ss}}$ the closed subscheme $\cN^{\textup{ss}}\times\cN^{\textup{ss}}$ of the formal scheme $\cN^{2}$. Let $\pi:\cM\rightarrow\cN^{2}$ the blow up morphism along the closed subscheme $\cN^{2,\textup{ss}}$.
	\par
	To understand the geometry of $\cM$, we consider an explicit open cover of $\cM$: Let $\Lambda\in\textup{Vert}^{2}(\bbV)$, we know that $\calZ_{\cN^{2}}(\Lambda)=(z,z^{\prime})$ for some point $(z,z^{\prime})\in\cN^{2,\textup{ss}}$. Define $\cM_{\Lambda}=\pi^{-1}\left(U_{z,z^{\prime}}\right)$. The open cover is given by $\{\cM_{\Lambda}\}_{\Lambda\in\textup{Vert}^{2}(\bbV)}$. We will refer to this open cover as the \textit{standard open cover} in the following paragraphs. The formal scheme $\cM_{\Lambda}$ is covered by the following 4 open formal subschemes using (\ref{uzuz}) and (\ref{uzuz2}): In the following the coordinate $u_1,u_2,v_1,v_2$ are chosen such that $u_1v_1=1$ and $u_2v_2=1$ over the intersection of the corresponding formal schemes
	\begin{itemize}
		\item [$\cM_{\Lambda}^{\circ\circ}$:] The formal scheme $\cM_{\Lambda}^{\circ\circ}\simeq\textup{Spf}\,\OFb[v_1,v_2][T_0]/\left(\varpi-v_1v_2T_0^{2}\right)$. The exceptional divisor $\Exc$ is cut out by the equation $T_0$, and
		\begin{equation*}
			T_1=v_1v_2T_0,\,T_0^{\prime}=v_1T_0,\,T_1^{\prime}=v_2T_0.
		\end{equation*}
		\item [$\cM_{\Lambda}^{\circ\bullet}$:] The formal scheme $\cM_{\Lambda}^{\circ\bullet}\simeq\textup{Spf}\,\OFb[u_1,u_2][T_1]/\left(\varpi-u_1u_2T_1^{2}\right)$. The exceptional divisor $\Exc$ is cut out by the equation $T_1$, and
		\begin{equation*}
			T_0=u_1u_2T_1,\,T_1^{\prime}=u_1T_1,\,T_0^{\prime}=u_2T_1.
		\end{equation*}
		\item [$\cM_{\Lambda}^{\bullet\circ}$:] The formal scheme $\cM_{\Lambda}^{\bullet\circ}\simeq\textup{Spf}\,\OFb[u_1,v_2][T_0^{\prime}]/\left(\varpi-u_1v_2T_0^{\prime2}\right)$. The exceptional divisor $\Exc$ is cut out by the equation $T_0^{\prime}$, and
		\begin{equation*}
			T_1^{\prime}=u_1v_2T_0^{\prime},\,T_1=v_2T_0^{\prime},\,T_0=u_1T_0^{\prime}.
		\end{equation*}
		\item [$\cM_{\Lambda}^{\bullet\bullet}$:] The formal scheme $\cM_{\Lambda}^{\bullet\bullet}\simeq\textup{Spf}\,\OFb[v_1,u_2][T_1^{\prime}]/\left(\varpi-v_1u_2T_1^{\prime2}\right)$. The exceptional divisor $\Exc$ is cut out by the equation $T_1^{\prime}$, and
		\begin{equation*}
			T_0^{\prime}=u_2v_1T_1^{\prime},\,T_0=u_2T_1^{\prime},\,T_1=v_1T_1^{\prime}.
		\end{equation*}
	\end{itemize}
	\begin{proposition}\label{geometry-of-M}
		The following facts are true:
		\begin{itemize}
			\item [(a).] The formal scheme $\cM$ is a 3-dimensional regular formal scheme over $\OFb$.
			\item[(b).] Let $(z,z^{\prime})\in\cN^{2,\textup{ss}}$ be a point corresponding to $\Lambda\in\textup{Vert}^{2}(\bbV)$, we have
			\begin{equation*}
				\Exc_{\Lambda}\coloneqq\pi^{-1}(z,z^{\prime})\simeq\bbP_{\bbF}^{1}\times_{\bbF}\bbP_{\bbF}^{1}.
			\end{equation*}
		\end{itemize}
	\end{proposition}
	\begin{proof}
		For part $(a)$, we only need to show that every $\cM_\Lambda$ is a 3-dimensional regular formal scheme. By the explicit cover $\cM^{\circ\circ}$, $\cM^{\circ\bullet}$, $\cM^{\bullet\circ}$ and $\cM^{\bullet\bullet}$ of $\cM_\Lambda$ and the above descriptions of their underlying structural rings, each piece is a 3-dimensional regular formal scheme, hence $\cM$ is a 3-dimensional regular formal scheme.

        For part $(b)$, the exceptional divisor $\Exc_{\Lambda}$ is covered by the following four pieces,
        \begin{equation*}
            \textup{Spec}\,\mathbb{F}[v_1,v_2],\,\,\,\textup{Spec}\,\mathbb{F}[u_1,u_2],\,\,\,\textup{Spec}\,\mathbb{F}[u_1,v_2],\,\,\,\textup{Spec}\,\mathbb{F}[v_1,u_2],
        \end{equation*}
        with the relation $u_1v_1=1$ and $u_2v_2=1$, hence $\Exc_{\Lambda}\simeq\bbP_{\bbF}^{1}\times_{\bbF}\bbP_{\bbF}^{1}$.
	\end{proof}
	\par
	Let $\Lambda\in\textup{Vert}(\bbV)$, denote by $\widetilde{\calV}(\Lambda)$ the strict transform of the special cycle $\calV(\Lambda)$ under the blow up morphism $\pi$. Define
	\begin{equation*}
		\calV^{\bl}(\Lambda)=\begin{cases}
			\widetilde{\calV}(\Lambda), &\textup{if $t(\Lambda)=0,4$;}\\
			\pi^{-1}\left(\calV(\Lambda)\right), &\textup{if $t(\Lambda)=2$.}
		\end{cases}
	\end{equation*}
	Denote by $\pi_{\Lambda}$ the morphism $\calV^{\bl}(\Lambda)\rightarrow\calV(\Lambda)$.
	\par
	When $t(\Lambda)=0,4$, the morphism $\pi_{\Lambda}$ is the blow up of $\bbP_{\bbF}^{1}\times_{\bbF}\bbP_{\bbF}^{1}$ at the $(q+1)^{2}$ rational points $\bbP^{1}(\bbF_q)\times\bbP^{1}(\bbF_q)$, while when $t(\Lambda)=2$, the variety $\calV^{\bl}(\Lambda)$ is just $\bbP_{\bbF}^{1}\times_{\bbF}\bbP_{\bbF}^{1}$ by Proposition \ref{geometry-of-M}(b). Hence we have $\textup{dim}\,\cV^{\bl}(\Lambda)=2$ for all $\Lambda\in\textup{Vert}(\bbV)$. Moreover, by (\ref{reduced-locus-N2}),
	\begin{equation}\label{reduced-locus-M}
		\cM^{\textup{red}}=\bigcup\limits_{\Lambda\in\textup{Vert}(\bbV)}\calV^{\bl}(\Lambda).
	\end{equation}

	\subsection{Special cycles on the regular model}
	\begin{definition}\label{Z-Y-cycles-M}
		For a subset $H\subset \bbV$. Define
		\begin{align*}
			\cZ(H)\coloneqq\cZ_{\cN^{2}}(H)\times_{\cN^{2}}\cM,\,\,\,\,\cY(H)\coloneqq\cY_{\cN^{2}}(H)\times_{\cN^{2}}\cM.
		\end{align*}
		We have similar moduli interpretations of these cycles as in Definition \ref{Z-Y-cycles}.
	\end{definition}
	\begin{lemma}\label{divisor-on-M}
		Let $x\in\bbV$ be a nonzero element, the special cycle $\cZ(x)$ is an effective Cartier divisor on $\cM$.
	\end{lemma}
	\begin{proof} 
        If $\calZ(x)=\varnothing$, there is nothing to show. Therefore we consider the case that $\calZ(x)\neq\varnothing$.
        Let $z_0\in\calZ(x)(\mathbb{F})$ be a point. Define $(z,z^\prime)\coloneq\pi(z_0)\in\calZ_{\calN^2}(x)(\mathbb{F})$. We claim that there exists a vertex lattice $\Lambda\in\textup{Vert}^2(\bbV)$ such that $x\in\Lambda$ and $z_0\in\cM_{\Lambda}(\bbF)$. 
        
        If both $z$ and $z^\prime$ belong to $\calN^{\textup{ss}}$, then we take $\Lambda$ to be the lattice corresponding to the point $(z,z^\prime)$.

        If there exists a vertex lattice $\Lambda^\prime\in\textup{Vert}^4(\bbV)$ such that $(z,z^\prime)\in\calV(\Lambda^\prime)$, we can take the lattice $\Lambda$ to be any type 2 vertex lattice containing the vertex lattice $\langle x\rangle+\Lambda^\prime$ by Lemma \ref{rough-int}($b$).

        If the point $(z,z^\prime)$ doesn't belong to the above two situations, there exists a vertex lattice $\Lambda^\prime\in\textup{Vert}^0(\bbV)$ such that $(z,z^\prime)\in\calV(\Lambda')$. By the proof of Lemma \ref{rough-int}($c$), the special cycle $\calV(\Lambda^\prime)\simeq\mathbb{P}(\calV_1)_{\mathbb{F}}\times_{\mathbb{F}}\mathbb{P}(\calV_2)_{\mathbb{F}}$ where $\calV_1$ and $\calV_2$ are two 2-dimensional vector spaces over $\mathbb{F}_q$, and the element $x\in\Lambda^\prime$. Moreover, there is a natural identification $\Lambda'/\varpi\Lambda'\simeq\textup{Hom}_{\mathbb{F}_q}(\calV_1,\calV_2)$. Let $l_{1}\subset\calV_1$ be a line. 
        If $\overline{x}(l_1)\neq 0$, let $l_2$ be a line contained in $\overline{x}(l_1)\subset\calV_2$. If $\overline{x}(l_1)=0$, choose an arbitrary line in $\calV_2$. Then the point $([l_1],[l_2])\in\calV(\Lambda^\prime)$ corresponds to a point in $\calN^{2,\textup{ss}}$, hence a vertex lattice $\Lambda\in\textup{Vert}^2(\mathbb{V})$. Therefore $x\in\Lambda$ and $z_0\in\cM_\Lambda(\mathbb{F})$.

        Now we prove $\calZ(x)$ is a divisor. We aim to show that it is locally a divisor at every point $z_0\in\calZ(x)(\mathbb{F})$. Let $\Lambda\in\textup{Vert}^2(\mathbb{V})$ be a vertex lattice such that $x\in\Lambda$ and $z_0\in\cM_\Lambda(\mathbb{F})$. Let $(z,z^\prime)=\pi(z_0)$ be a point. Suppose the matrix of $\mathbb{D}(x)_{z,z^\prime}$ is given by (\ref{matrix-x}). The equations of the special cycle $\calZ_{\cN^2}(x)$ is given by Lemma \ref{special-homo-matrix}($b$). 
        
        Over the formal scheme $\cM_\Lambda^{\circ\circ}$, the two equations are:
		\begin{align*}
				cv_1T_0^{2}+aT_0-dv_1T_0-bv_1v_2 T_0^{2}=0,\\
				bv_1v_2^{2}T_0^{2}+dv_1v_2T_0-av_2T_0-cv_1v_2T_0^{2}=0.
			\end{align*}
        Notice that the second equation is $-v_2$ multiple of the first equation, therefore $\calZ(x)\cap\cM_\Lambda^{\circ\circ}$ is an effective divisor. Over the other three pieces $\cM^{\circ\bullet}$, $\cM^{\bullet\circ}$ and $\cM^{\bullet\bullet}$, the two equations of $\calZ(x)$ in Lemma \ref{special-homo-matrix}($b$) all reduce to one equation. Therefore $\calZ(x)\cap\cM_\Lambda$ is a divisor, since $z_0\in\cM_\Lambda$ and $\cM_\Lambda$ is an open formal subscheme of $\cM$, we have shown that the special cycle $\calZ(x)$ is locally a divisor at every point $z_0\in\calZ(x)(\mathbb{F})$.
	\end{proof}

	\subsection{Automorphism of $\cM$}
	Let $g\in\textup{GL}_2(F)$ be an element. Recall that we defined an automorphism $f_g$ of $\cN^2$ in (\ref{fg}), it maps $\cN^{2,\textup{ss}}$ to $\cN^{2,\textup{ss}}$ since $g$ maps $\cN^{\textup{ss}}$ to $\cN^{\textup{ss}}$. Therefore $f_g$ induces an automorphism of $\cM$, which we still denote by $f_g$. We have the following corollary of Lemma \ref{z-y-fg}.
	\begin{corollary}\label{cor: y-z-translate}
		Let $g\in\textup{GL}_2(F)$ be an element. Let $g^{\prime}=\varpi^{-[\nu_\varpi(\det g)/2]}g$. For $H\subset\bbV$,
		\begin{align*}
			&f_g^{\ast}\calZ(H)\coloneqq\calZ(H)\times_{\cM,f_g}\cM=\begin{cases}
				\calZ(g^{\prime-1}H), &\textup{if $g$ is even;}\\
				\calY(g^{\prime-1}H), &\textup{if $g$ is odd.}
			\end{cases}\\
			&f_g^{\ast}\calY(H)\coloneqq\calY(H)\times_{\cM,f_g}\cM=\begin{cases}
				\calY(g^{\prime-1}H), &\textup{if $g$ is even;}\\
				\calZ(\varpi g^{\prime-1}H), &\textup{if $g$ is odd.}
			\end{cases}
		\end{align*}
	\end{corollary}
    \begin{remark}
        By the corollary, every $\calY$-cycle $\calY(x)$ is also a divisor on $\cM$.
    \end{remark}

	\section{Derived special cycles and arithmetic intersections}
	\subsection{Intersections between $\calV^{\bl}(\Lambda)$}
	We say two vertex lattices $\Lambda_1$ and $\Lambda_2$ are connected if
	\begin{equation*}
		\Lambda_1\subset\Lambda_2\,\,\,\,\textup{or}\,\,\,\,\Lambda_2\subset\Lambda_1.
	\end{equation*}
	For a subset $S\subset\textup{Vert}(\bbV)$, denote by $\textup{Vert}(\bbV,S)$ (resp. $\textup{Vert}^{t}(\bbV,S)$) the set of vertex lattices (resp. of type $t$) connected to all $\Lambda\in S$.
	\par
	For a vertex lattice $\Lambda\in\textup{Vert}(\bbV)$ with $t(\Lambda)=0$ or $4$, the rational points on $\calV(\Lambda)$ are indexed by $\Lambda^{\prime}\in\textup{Vert}^{2}(\bbV,\Lambda)\coloneqq\textup{Vert}^{2}(\bbV,\{\Lambda\})$ by Lemma \ref{rough-int}.
	\begin{lemma}\label{int-bl-vertex}
		For two vertex lattices $\Lambda_1$ and $\Lambda_2$, the intersection $\calV^{\bl}(\Lambda_1)\cap\calV^{\bl}(\Lambda_2)\neq\varnothing$ if and only if $\Lambda_1$ and $\Lambda_2$ are connected. The intersection is also proper if $\Lambda_1\neq\Lambda_2$.    
	\end{lemma}
	\begin{proof}
		We only give the proof that if $\Lambda_1,\Lambda_2\in\textup{Vert}^{4}(\bbV)$ are two different lattices, then we have $\calV^{\bl}(\Lambda_1)\cap\calV^{\bl}(\Lambda_2)=\varnothing$.
		\par
		We can assume that $\calV^{\bl}(\Lambda_1)\cap\calV^{\bl}(\Lambda_2)\neq\varnothing$, then we must have $\calV(\Lambda_1)\cap\calV(\Lambda_2)\neq\varnothing$. By $\S$\ref{reduced-locus-product}, we can further assume that $\Lambda_1$ is of type 4a and $\Lambda_2$ is of type 4b. Hence $\calV(\Lambda_1)\cap\calV(\Lambda_2)=\calV(\Lambda)$ for some $\Lambda\in\textup{Vert}^{2}(\bbV)$. Therefore $\calV^{\bl}(\Lambda_1)\cap\calV^{\bl}(\Lambda_2)\subset\cM_{\Lambda}$. Using the open cover of $\cM_\Lambda$ in $\S$\ref{opencover}, the special cycle $\calV^{\bl}(\Lambda_1)\cap\cM_{\Lambda}$ is cut out by $v_1=0$ while the special cycle $\calV^{\bl}(\Lambda_2)\cap\cM_{\Lambda}$ is cut out by $u_1=0$. Notice that $u_1v_1=1$, hence $\calV^{\bl}(\Lambda_1)\cap\calV^{\bl}(\Lambda_2)\subset\calV^{\bl}(\Lambda_1)\cap\calV^{\bl}(\Lambda_2)\cap\cM_{\Lambda}=\varnothing$.
		\par
		Same proof can be applied to the fact that if $\Lambda_1,\Lambda_2\in\textup{Vert}^{0}(\bbV)$ are two different lattices, then we have $\calV^{\bl}(\Lambda_1)\cap\calV^{\bl}(\Lambda_2)=\varnothing$. The remaining cases can be proved using Lemma \ref{rough-int}. 
	\end{proof}
	
	\subsection{Line bundles on $\calV^{\bl}(\Lambda)$}
	For a lattice $\Lambda^{\prime}\in\textup{Vert}^{2}(\bbV)$ and a vertex lattice $\Lambda$ of type $0$ or $4$ connected to it. Denote by $\Exc^{\Lambda}_{\Lambda^{\prime}}$ the exceptional divisor associated to the point $\calZ(\Lambda^{\prime})$ under the blow up morphism $\pi_\Lambda:\calV^{\bl}(\Lambda)\rightarrow\calV(\Lambda)$, and $\calO_\Lambda(\Exc_{\Lambda^{\prime}}^{\Lambda})$ the line bundle on $\calV^\bl(\Lambda)$ associated to this divisor. Notice that
	\begin{equation*}
		\Exc_{\Lambda^{\prime}}^{\Lambda}=\Exc_{\Lambda^{\prime}}\cap\calV^{\bl}(\Lambda)\simeq\bbP_\bbF^{1}.
	\end{equation*}
	For $n\in\bbZ$, denote by $\calO_{\Lambda^{\prime}}^{\Lambda}(n)$ the degree $n$ line bundle on $\Exc_{\Lambda^{\prime}}^{\Lambda}\simeq\bbP_\bbF^{1}$.
	\par
	Denote by $\Exc^{\Lambda}$ the exceptional divisor of the blow up morphism $\pi_\Lambda:\calV^{\bl}(\Lambda)\rightarrow\calV(\Lambda)$, and $\calO_\Lambda(\Exc^{\Lambda})$ the line bundles on $\calV^\bl(\Lambda)$ associated to this divisor. We have
	\begin{equation*}
		\Exc^{\Lambda}=\sum\limits_{\Lambda^{\prime}\in\textup{Vert}^{2}(\bbV,\Lambda)}\Exc_{\Lambda^{\prime}}^{\Lambda},\quad\quad\calO_\Lambda(\Exc^{\Lambda})=\sum\limits_{\Lambda^{\prime}\in\textup{Vert}^{2}(\bbV,\Lambda)}\calO_\Lambda(\Exc_{\Lambda^{\prime}}^{\Lambda}).
	\end{equation*}
    
	The line bundles on $\bbP_\bbF^{1}\times_{\bbF}\bbP_\bbF^{1}$ are parametrized by pairs of ordered integers: for $(m,n)\in\bbZ^{2}$, define $\calO(m,n)=p_1^{\ast}\calO_{\bbP_\bbF^{1}}(m)\otimes p_2^{\ast}\calO_{\bbP_\bbF^{1}}(n)$. Define
	\begin{equation*}
		\calO_\Lambda(m,n)=\begin{cases}
			\pi_\Lambda^{\ast}\calO(m,n), &\textup{if $t(\Lambda)=0$ or $4$;}\\
			\calO(m,n), &\textup{if $t(\Lambda)=2$.}\\
		\end{cases}
	\end{equation*}
	\par
	In the following, for two line bundles $\calL$ and $\calG$ on $\calV^{\bl}(\Lambda)$, denote by $\left(\mathcal{L},\mathcal{G}\right)$ or simply $\calL\cdot\calG$ the intersection product $\textup{Pic}(\calV^{\bl}(\Lambda))\times\textup{Pic}(\calV^{\bl}(\Lambda))\rightarrow\mathbb{Z}$ on the group $\textup{Pic}(\calV^{\bl}(\Lambda))$.
	\begin{lemma}\label{int-divisors-on-V}
		Let $\Lambda\in\textup{Vert}(\bbV)$ be a vertex lattice of type $t$.\\
		(a). For $(m_1,n_1)$, $(m_2,n_2)\in\bbZ^{2}$, we have
		\begin{equation*}
			\left(\calO_\Lambda(m_1,n_1),\calO_\Lambda(m_2,n_2)\right)_{\Lambda}=m_1n_2+m_2n_1.
		\end{equation*}
		(b). If $t=0$ or $4$, we have the following equalities for all lattices $\Lambda^{\prime}\in\textup{Vert}^{2}(\bbV,\Lambda)$
		\begin{equation*}
			\left(\calO_\Lambda(m,n),\calO_\Lambda(\Exc_{\Lambda^{\prime}}^{\Lambda})\right)_{\Lambda}=0,\,\,\,\,\left(\calO_\Lambda(\Exc_{\Lambda^{\prime}}^{\Lambda}),\calO_\Lambda(\Exc_{\Lambda^{\prime}}^{\Lambda})\right)_{\Lambda}=-1.
		\end{equation*}
		Equivalently, we have the following equalities in $\textup{Pic}(\Exc_{\Lambda^{\prime}}^{\Lambda})$:
		\begin{equation*}
			\calO_\Lambda(m,n)\otimes^{\bbL}_{\calO_{\cV^{\bl}(\Lambda)}}\calO_\Lambda(\Exc_{\Lambda^{\prime}}^{\Lambda})=\calO_{\Lambda^{\prime}}^{\Lambda}(0),\,\,\,\,\calO_\Lambda(\Exc_{\Lambda^{\prime}}^{\Lambda})\otimes^{\bbL}_{\calO_{\cV^{\bl}(\Lambda)}}\calO_\Lambda(\Exc_{\Lambda^{\prime}}^{\Lambda})=\calO_{\Lambda^{\prime}}^{\Lambda}(-1).
		\end{equation*}
	\end{lemma}
	\begin{proof}
    Part ($a$) and the first identity of part ($b$) follows from projection formula. We are left to prove $\left(\calO_\Lambda(\Exc_{\Lambda^{\prime}}^{\Lambda}),\calO_\Lambda(\Exc_{\Lambda^{\prime}}^{\Lambda})\right)_{\Lambda}=-1$. We can view the exceptional divisor $\Exc_{\Lambda^{\prime}}^{\Lambda}$ as the exceptional divisor of blowing-up a point on a smooth surface. It's a classical fact that the self-intersection of the exceptional divisor of the blow up $\textup{Bl}_{(0,0)}\mathbb{A}_{\mathbb{F}}^2\rightarrow\mathbb{A}_{\mathbb{F}}^{2}$ is $-1$.
    \end{proof}

	\subsection{Derived cycles on $\calV^{\bl}(\Lambda)$}
    Let $\Lambda\in\textup{Vert}^t(\bbV)$. For $i=0,1,2$, we have $\textup{F}^{3-i}K_{0}^{\calV^{\bl}(\Lambda)}(\M)\simeq\textup{F}_{i}K_0(\calV^{\bl}(\Lambda))$. Notice that
\begin{align*}
    \textup{Gr}^{2}K_{0}^{\calV^{\bl}(\Lambda)}(\cM)&\coloneqq\textup{F}^{2}K_{0}^{\calV^{\bl}(\Lambda)}(\cM)\big/\textup{F}^{3}K_{0}^{\calV^{\bl}(\Lambda)}(\cM)\\&\simeq\textup{F}_{1}K_0(\calV^{\bl}(\Lambda))\big/\textup{F}_{0}K_0(\calV^{\bl}(\Lambda))\simeq\textup{CH}^{1}(\calV^{\bl}(\Lambda))\simeq\textup{Pic}(\calV^{\bl}(\Lambda)).
\end{align*}
The isomorphism is given by $\mathcal{L}\in\textup{Pic}(\calV^{\bl}(\Lambda))\longmapsto [\mathcal{L}]-[\mathcal{O}_{\calV^{\bl}(\Lambda)}]\in\textup{Gr}^{2}K_{0}^{\calV^{\bl}(\Lambda)}(\cM)$. In the following lemma, we compute several derived tensor product $\calO_D\otimes_{\calO_\cM}^\mathbb{L}\calO_{\calV^\bl(\Lambda)}$ where $D\subset\cM$ is a divisor. By the above isomorphism, the result will be a line bundle on $\calV^\bl(\Lambda)$.
	\begin{lemma}
		Let $\Lambda\in\textup{Vert}(\bbV)$ be a vertex lattice of type $t$.\\
		(a). If $t=2$, we have the following equalities in $\textup{Pic}(\calV^{\bl}(\Lambda))=\textup{Pic}(\Exc_{\Lambda})$ for all $\Lambda^{\prime}\in\textup{Vert}(\bbV,\Lambda)$,
		\begin{equation*}
			\calO_{\cV^{\bl}(\Lambda^{\prime})}\otimes^{\bbL}_{\calO_{\cM}}\calO_{\calV^{\bl}(\Lambda)}=\begin{cases}
				\calO_{\Lambda}(1,0), &\textup{if $\Lambda^{\prime}\in\textup{Vert}^{4}(\bbV,\Lambda)$;}\\
				\calO_{\Lambda}(0,1), &\textup{if $\Lambda^{\prime}\in\textup{Vert}^{0}(\bbV,\Lambda)$;}\\
				\calO_{\Lambda}(-1,-1), &\textup{if $\Lambda^{\prime}=\Lambda$.}
			\end{cases}       
		\end{equation*}
		(b). If $t\neq 2$, we have the following equalities in $\textup{Pic}(\calV^{\bl}(\Lambda))$ for all vertex lattices $\Lambda^{\prime}\in\textup{Vert}(\bbV,\Lambda)$,
		\begin{equation*}
			\calO_{\cV^{\bl}(\Lambda^{\prime})}\otimes^{\bbL}_{\calO_{\cM}}\calO_{\calV^{\bl}(\Lambda)}=\begin{cases}
				\calO_\Lambda(\Exc_{\Lambda^{\prime}}^{\Lambda}), &\textup{if $\Lambda^{\prime}\in\textup{Vert}^{2}(\bbV,\Lambda)$;}\\
				\calO_{\Lambda}(-1-q,-1-q), &\textup{if $\Lambda^{\prime}=\Lambda$.}
			\end{cases}    
		\end{equation*}
		While for vertex lattices $\Lambda^{\prime}\in\textup{Vert}^{\vert 4-t\vert}(\bbV,\Lambda)$, we have
		\begin{equation}\label{04-int}
			\calO_{\cV^{\bl}(\Lambda^{\prime})}\otimes^{\bbL}_{\calO_{\cM}}\calO_{\calV^{\bl}(\Lambda)}=-\sum\limits_{\Lambda^{\prime\prime}\in\textup{Vert}^{2}(\bbV,\{\Lambda,\Lambda^{\prime}\})}\calO_\Lambda(\Exc_{\Lambda^{\prime\prime}}^{\Lambda})+\left(\calO_{\Lambda}(0,1)\,\,\textup{or}\,\,\calO_{\Lambda}(1,0)\right),
		\end{equation}
		here both $\calO_{\Lambda}(0,1)$ and $\calO_{\Lambda}(1,0)$ can appear.
	\end{lemma}
	\begin{proof}
		We first prove $(a)$. Let $\Lambda^{\prime}\in\textup{Vert}(\bbV)$ with type not equal to 2. The intersection $\calV^{\bl}(\Lambda^{\prime})\cap\calV^{\bl}(\Lambda)$ is nonempty if and only if $\Lambda^{\prime}\in\textup{Vert}(\bbV,\Lambda)$ by Lemma \ref{int-bl-vertex}. Using the open cover of $\cM_{\Lambda}$ in $\S$\ref{opencover} which induces an open cover of $\calV^{\bl}(\Lambda)$, the special cycle $\calV^{\bl}(\Lambda^{\prime})$ is cut out by $v_1$ or $u_1$ if $\Lambda^{\prime}\in\textup{Vert}^{4}(\bbV,\Lambda)$, by $v_2$ or $u_2$ if $\Lambda^{\prime}\in\textup{Vert}^{0}(\bbV,\Lambda)$. Hence we obtain the first two equalities in $(a)$.   If $\Lambda^{\prime}=\Lambda$, we know that the line bundle $\mathcal{O}_{\calV^{\bl}(\Lambda)}\otimes^{\mathbb{L}}_{\calO_{\cM}}\mathcal{O}_{\calV^{\bl}(\Lambda)}$ is given by restricting the line bundle corresponding to $\Exc_{\Lambda}=\calV^{\bl}(\Lambda)$ on $\cM$ to $\Exc_{\Lambda}$. Under the open cover of $\cM_{\Lambda}$ in $\S$\ref{opencover}, the divisor $\Exc_{\Lambda}$ is given by the following equations and transformation rules:
		\begin{equation*}
			\begin{tikzcd}
				\Mcc & \Mcb & \Mbc & \Mbb
				\\
				T_0 \arrow[r,shift left,"\times v_1v_2"] \arrow[Subseteq]{u}{}
				&
				T_1 \arrow[l,shift left,"\times (v_1v_2)^{-1}"] \arrow[r,shift left, "\times u_2"] \arrow[Subseteq]{u}{}
				&
				T_0^{\prime} \arrow[l, shift left, "\times \nu_2"] \arrow[r,shift left,"\times u_1v_2"] \arrow[Subseteq]{u}{}
				&
				T_1^{\prime} \arrow[l,shift left,"\times u_2v_1"] \arrow[Subseteq]{u}{}
			\end{tikzcd}
		\end{equation*}
		The same transformation rule also applies to the corresponding open cover of $\Exc_{\Lambda}\simeq\mathbb{P}_{\mathbb{F}}^{1}\times\mathbb{P}_{\mathbb{F}}^{1}$. Therefore the corresponding line bundle is $\mathcal{O}_{\Lambda}(-1,-1)$.
		\par
		Now we prove $(b)$. If $\Lambda^{\prime}\in\textup{Vert}^{2}(\bbV,\Lambda)$, the equality $\calO_{\cV^{\bl}(\Lambda^{\prime})}\otimes^{\bbL}_{\calO_{\cM}}\calO_{\calV^{\bl}(\Lambda)}=\calO_\Lambda(\Exc_{\Lambda^{\prime}}^{\Lambda})$ is easy to see by Lemma \ref{rough-int}. Next we prove (\ref{04-int}). Without loss of generality, we can assume that $\Lambda\in\textup{Vert}^{0}(\bbV)$ while $\Lambda^{\prime}\in\textup{Vert}^{4}(\bbV)$ and they are connected. By the description in $\S$\ref{reduced-locus-product}, the intersection $\calV(\Lambda)\cap\calV(\Lambda^{\prime})$ is a projective line of the form either $\bbP_{\bbF}^{1}\times(\textup{a superspecial point})$ (line bundle $\calO(0,1)$ on $\calV(\Lambda)$) or $(\textup{a superspecial point})\times\bbP_{\bbF}^{1}$ (line bundle $\calO(1,0)$ on $\calV(\Lambda)$). Notice that both can happen by $\S$\ref{reduced-locus-product}. By direct calculations using $\S$\ref{opencover}, the intersection $\calV^{\bl}(\Lambda)\cap\calV^{\bl}(\Lambda^{\prime})$ is the strict transform of this projective line under the blow up morphism $\pi_\Lambda:\calV^{\bl}(\Lambda)\rightarrow\calV(\Lambda)$. The right hand side of (\ref{04-int}) is exactly the line bundle corresponding to this strict transform.
		\par
		Next we calculate $\calO_{\cV^{\bl}(\Lambda)}\otimes^{\bbL}_{\calO_{\cM}}\calO_{\calV^{\bl}(\Lambda)}$ by intersection theory. For $\Lambda^{\prime}\in\textup{Vert}^{2}(\bbV,\Lambda)$,
		\begin{align*}
			&\chi\left(\cM,\calO_{\cV^{\bl}(\Lambda)}\otimes^{\bbL}_{\calO_{\cM}}\calO_{\calV^{\bl}(\Lambda)}\otimes^{\bbL}_{\calO_{\cM}}\calO_{\calV^{\bl}(\Lambda^{\prime})}\right)\\
			&=\chi\left(\calV^{\bl}(\Lambda^{\prime}),\calO_{\cV^{\bl}(\Lambda)\cap\cV^{\bl}(\Lambda^{\prime})}\otimes^{\bbL}_{\calO_{\cV^{\bl}(\Lambda^{\prime})}}\calO_{\calV^{\bl}(\Lambda)\cap\cV^{\bl}(\Lambda^{\prime})}\right)\overset{(a)}{=}0.
		\end{align*}
		Hence there exist $m,n\in\bbZ$ such that $\calO_{\cV^{\bl}(\Lambda)}\otimes^{\bbL}_{\calO_{\cM}}\calO_{\calV^{\bl}(\Lambda)}=\calO_{\Lambda}(m,n)$. Let $\Lambda^{\prime\prime}\in\textup{Vert}^{\vert 4-t\vert}(\bbV,\Lambda)$ be a lattice such that (\ref{04-int}) holds with $\calO_{\Lambda}(0,1)$. Then we have
		\begin{align*}
			&\chi\left(\cM,\calO_{\cV^{\bl}(\Lambda)}\otimes^{\bbL}_{\calO_{\cM}}\calO_{\calV^{\bl}(\Lambda)}\otimes^{\bbL}_{\calO_{\cM}}\calO_{\calV^{\bl}(\Lambda^{\prime\prime})}\right)\\
			&=\chi\left(\calV^{\bl}(\Lambda^{\prime\prime}),\calO_{\calV^{\bl}(\Lambda)\cap\cV^{\bl}(\Lambda^{\prime\prime})}\otimes^{\bbL}_{\calO_{\cV^{\bl}(\Lambda^{\prime\prime})}}\calO_{\calV^{\bl}(\Lambda)\cap\cV^{\bl}(\Lambda^{\prime\prime})}\right)\overset{(a)}{=}-(q+1).
		\end{align*}
		While on the other hand,
		\begin{align*}
			&\chi\left(\cM,\calO_{\cV^{\bl}(\Lambda)}\otimes^{\bbL}_{\calO_{\cM}}\calO_{\calV^{\bl}(\Lambda)}\otimes^{\bbL}_{\calO_{\cM}}\calO_{\calV^{\bl}(\Lambda^{\prime\prime})}\right)\\
			&=\chi\left(\calV^{\bl}(\Lambda),\calO_{\Lambda}(m,n)\otimes^{\bbL}_{\calO_{\cV^{\bl}(\Lambda)}}\calO_{\calV^{\bl}(\Lambda)\cap\cV^{\bl}(\Lambda^{\prime\prime})}\right)=m.
		\end{align*}
		Similar arguments imply that $m=n=-(q+1)$.
	\end{proof}
	\begin{proposition}\label{prop: spe-vertex}
		Let $x\in\bbV$ be a nonzero element. Let $\Lambda\in\textup{Vert}(\bbV)$ be a vertex lattice with type $t(\Lambda)$. We have the following equalities in $\textup{Pic}(\calV^{\bl}(\Lambda))$:\\
		(a). If $t(\Lambda)=2$,
		\begin{equation*}
			\calO_{\calZ(x)}\otimes^{\bbL}_{\calO_{\cM}}\calO_{\cV^{\bl}(\Lambda)}=\begin{cases}
				\calO_{\Lambda}(0,-1), &\textup{if $x\in\Lambda$;}\\
				0, &\textup{otherwise.}
			\end{cases}
		\end{equation*}\\
		(b). If $t(\Lambda)=0$,
		\begin{equation*}
			\calO_{\calZ(x)}\otimes^{\bbL}_{\calO_{\cM}}\calO_{\cV^{\bl}(\Lambda)}=\begin{cases}
				\calO_{\Lambda}(1,1), &\textup{if $x\in\Lambda$;}\\
				0, &\textup{otherwise.}
			\end{cases}
		\end{equation*}\\
		(c). If $t(\Lambda)=4$,
		\begin{equation*}
			\calO_{\calZ(x)}\otimes^{\bbL}_{\calO_{\cM}}\calO_{\cV^{\bl}(\Lambda)}=\begin{cases}
				\calO_\Lambda(\Exc_{\Lambda^{\prime}}^{\Lambda}), &\textup{if $\Lambda^{\prime}\coloneqq\langle x\rangle+\Lambda\in\textup{Vert}^{2}(\bbV)$;}\\
				\calO_\Lambda(\Exc^{\Lambda})+\calO_{\Lambda}(-q,-q), &\textup{if $x\in\Lambda$;}\\
				0, &\textup{otherwise.}
			\end{cases}
		\end{equation*}
	\end{proposition}
	\begin{proof}
		For $(a)$, it's clear that if $x\notin\Lambda$, we have $\calZ_{\cN^{2}}(x)\cap\calV(\Lambda)=\varnothing$ by Lemma \ref{rough-int}, hence $\calO_{\calZ(x)}\otimes^{\bbL}_{\calO_{\cM}}\calO_{\cV^{\bl}(\Lambda)}=0$. If $x\in\Lambda$, we assume the linear morphism $\bbD(x)$ is given by (\ref{matrix-x}) with $a,b,c,d\in\calO_F$. By Lemma \ref{special-homo-matrix}(b), we can see that the special    $\calZ(x)$ is cut out by the following equations under the following open cover of $\cM_{\Lambda}$:
		\begin{align*}
			&\Mcc:bv_1v_2T_0^{2}-aT_0+dv_1T_0-cv_1T_0^{2}=0,\,\,\,\,&\Mcb:bu_1T_1^{2}+dT_1-au_1T_1-cu_1u_2T_1^{2}=0,\\
			&\Mbc:bu_1v_2T_0^{\prime2}-au_1T_0^{\prime}+dT_0^{\prime}-cu_1T_0^{\prime2}=0,\,\,\,\,&\Mbb:bv_1T_1^{\prime2}+dv_1T_1^{\prime}-aT_1^{\prime}-cv_1u_2T_1^{\prime2}=0.
		\end{align*}
		The transformation law reflected by these equations can be summarized by the following:
		\begin{equation*}
			\begin{tikzcd}
				\Mcc \arrow[r,shift left,"\times v_2"] 
				&
				\Mcb \arrow[l,shift left,"\times u_2"] \arrow[r,shift left, "\times u_2"] 
				&
				\Mbc \arrow[l, shift left, "\times v_2"] \arrow[r,shift left,"\times v_2"] 
				&
				\Mbb \arrow[l,shift left,"\times u_2"] 
			\end{tikzcd}
		\end{equation*}
		This corresponds to the line bundle $\calO_\Lambda(0,-1)$. Hence $\calO_{\calZ(x)}\otimes^{\bbL}_{\calO_{\cM}}\calO_{\cV^{\bl}(\Lambda)}=\calO_\Lambda(0,-1)$.
		\par
		The strategy for proving $(b)$ is similar to that of $(a)$, so we omit it.
		\par
		For $(c)$, it's easy to see that if the lattice $\langle x\rangle+\Lambda$ is not vertex anymore, we must have $\calZ_{\cN^{2}}(x)\cap\calV(\Lambda)=\varnothing$ by Lemma \ref{rough-int}. If $\Lambda^{\prime}\coloneqq\langle x\rangle+\Lambda\in\textup{Vert}^{2}(\bbV)$, we have $\calZ_{\cN^{2}}(x)\cap\calV(\Lambda)=\calV(\Lambda^{\prime})$ by Lemma \ref{rough-int}. Hence $\calZ(x)\cap\calV^{\bl}(\Lambda)$ is the total transform of the closed subscheme $\calV(\Lambda^{\prime})$ under the blow up morphism $\pi_\Lambda$, i.e., $\calZ(x)\cap\calV^{\bl}(\Lambda)=\Exc_{\Lambda^{\prime}}^{\Lambda}$.
		\par
		Finally we assume $x\in\Lambda$. Let $\Lambda^{\prime}\in\textup{Vert}^{2}(\bbV,\Lambda)$, we have
		\begin{align}\label{test1}
			&\chi\left(\cM,\calO_{\calZ(x)}\otimes^{\bbL}_{\calO_{\cM}}\calO_{\calV^{\bl}(\Lambda)}\otimes^{\bbL}_{\calO_{\cM}}\calO_{\calV^{\bl}(\Lambda^{\prime})}\right)\\
			&=\chi\left(\calV^{\bl}(\Lambda^{\prime}),\left(\calO_{\calZ(x)}\otimes^{\bbL}_{\calO_{\cM}}\calO_{\calV^{\bl}(\Lambda^{\prime})}\right)\otimes^{\bbL}_{\calO_{\calV^{\bl}(\Lambda^{\prime})}}\left(\calO_{\calV^{\bl}(\Lambda)}\otimes^{\bbL}_{\calO_{\cM}}\calO_{\calV^{\bl}(\Lambda^{\prime})}\right)\right)\notag\\
			&=\chi\left(\calV^{\bl}(\Lambda^{\prime}),\calO_{\Lambda^{\prime}}(0,-1)\otimes^{\bbL}_{\calO_{\calV^{\bl}(\Lambda^{\prime})}}\calO_{\Lambda^{\prime}}(1,0)\right)=-1.\notag
		\end{align}
		Hence there exist $m,n\in\bbZ$ such that 
		\begin{equation}\label{eq: zx-temporary}
			\calO_{\calZ(x)}\otimes^{\bbL}_{\calO_{\cM}}\calO_{\cV^{\bl}(\Lambda)}=\calO_\Lambda(\Exc^{\Lambda})+\calO_{\Lambda}(m,n)\quad\textup{in $\mathrm{Pic}(\calV^\bl(\Lambda))$}.
		\end{equation}
		\par
		Let $\Lambda^{\prime\prime}\in\textup{Vert}^{0}(\bbV,\Lambda)$ such that 
		\begin{equation*}
			\calO_{\cV^{\bl}(\Lambda^{\prime\prime})}\otimes^{\bbL}_{\calO_{\cM}}\calO_{\calV^{\bl}(\Lambda)}=-\sum\limits_{\Lambda^{\prime}\in\textup{Vert}^{2}(\bbV,\{\Lambda,\Lambda^{\prime\prime}\})}\calO_\Lambda(\Exc_{\Lambda^{\prime}}^{\Lambda})+\calO_{\Lambda}(1,0)\quad\textup{in $\mathrm{Pic}(\calV^\bl(\Lambda))$}.
		\end{equation*}
		By $(b)$ and Lemma \ref{int-divisors-on-V}, we have
		\begin{align}\label{test2}
			&\chi\left(\cM,\calO_{\calZ(x)}\otimes^{\bbL}_{\calO_{\cM}}\calO_{\calV^{\bl}(\Lambda)}\otimes^{\bbL}_{\calO_{\cM}}\calO_{\calV^{\bl}(\Lambda^{\prime\prime})}\right)\\
			&=\chi\left(\calV^{\bl}(\Lambda^{\prime\prime}),\left(\calO_{\calZ(x)}\otimes^{\bbL}_{\calO_{\cM}}\calO_{\calV^{\bl}(\Lambda^{\prime\prime})}\right)\otimes^{\bbL}_{\calO_{\calV^{\bl}(\Lambda^{\prime\prime})}}\left(\calO_{\calV^{\bl}(\Lambda)}\otimes^{\bbL}_{\calO_{\cM}}\calO_{\calV^{\bl}(\Lambda^{\prime\prime})}\right)\right)\notag\\
			&=\chi\left(\calV^{\bl}(\Lambda^{\prime\prime}),\calO_{\Lambda^{\prime\prime}}(1,1)\otimes^{\bbL}_{\calO_{\calV^{\bl}(\Lambda^{\prime\prime})}}\calO_{\Lambda^{\prime\prime}}(1,0)\right)=1.\notag
		\end{align}
		On the other hand, by \eqref{eq: zx-temporary} and \eqref{04-int},
		\begin{align}
			&\chi\left(\cM,\calO_{\calZ(x)}\otimes^{\bbL}_{\calO_{\cM}}\calO_{\calV^{\bl}(\Lambda)}\otimes^{\bbL}_{\calO_{\cM}}\calO_{\calV^{\bl}(\Lambda^{\prime\prime})}\right)\notag\\
			=&\,\,\chi\left(\calV^{\bl}(\Lambda),\left(\calO_{\calZ(x)}\otimes^{\bbL}_{\calO_{\cM}}\calO_{\calV^{\bl}(\Lambda)}\right)\otimes^{\bbL}_{\calO_{\calV^{\bl}(\Lambda)}}\left(\calO_{\calV^{\bl}(\Lambda^{\prime\prime})}\otimes^{\bbL}_{\calO_{\cM}}\calO_{\calV^{\bl}(\Lambda)}\right)\right)\notag\\
			=&\,\,\chi\left(\calV^{\bl}(\Lambda),\calO_{\Lambda}(m,n)\otimes^{\bbL}_{\calO_{\calV^{\bl}(\Lambda)}}\calO_{\Lambda}(1,0)\right)\notag\\&-\sum\limits_{\Lambda^{\prime}\in\textup{Vert}^{2}(\bbV,\{\Lambda,\Lambda^{\prime\prime}\})}\chi\left(\calV^{\bl}(\Lambda), \calO_\Lambda(\Exc^{\Lambda})\otimes^{\bbL}_{\calO_{\calV^{\bl}(\Lambda)}}\calO_\Lambda(\Exc_{\Lambda^{\prime}}^{\Lambda})\right)\notag\\
			=&\,\,n+q+1.\notag
		\end{align}
		Therefore $n=-q$. Similar arguments imply that $m=-q$.
	\end{proof}

	\subsection{Horizontal and vertical parts of special cycles}\label{hor-ver-def}
	The following definition of horizontal and vertical decomposition of formal schemes over $\textup{Spf}\,\OFb$.
	\begin{definition}
		A formal scheme $Z$ over $\textup{Spf}\,\OFb$ is called vertical (resp. horizontal ) if $\varpi$ is locally nilpotent on $Z$ (resp. flat over $\textup{Spf}\,\OFb$). Clearly the formal scheme-theoretic union of two vertical (resp. horizontal) formal subschemes of a formal scheme is also vertical (resp. horizontal).\par
		We define the horizontal part $Z_{\mathscr{H}}\subset Z$ to be the closed formal subscheme defined by the ideal sheaf $\calO_{Z}[\varpi^{\infty}]$. Then $Z_{\mathscr{H}}$ is the maximal horizontal closed formal subscheme of $Z$.
		\par
		When $Z$ is noetherian, there exists $N\gg0$ such that $\varpi^N \calO_Z[\varpi^\infty] = 0$, and we define the vertical part $Z_{\mathscr{V}}\subset Z$ to be the closed formal subscheme defined by the ideal sheaf $\varpi^{N}\calO_Z$. Since $\calO_Z [\varpi^{\infty}] \cap \varpi^{N} \calO_Z = 0$, we have a decomposition
		\begin{equation*}
			Z = Z_{\mathscr{H}} \cup Z_{\mathscr{V}}
		\end{equation*}
		as a union of horizontal and vertical formal subschemes. Notice that the horizontal part $Z_{\mathscr{H}}$ is canonically defined, while the vertical part $Z_{\mathscr{V}}$ depends on the choice of $N$.
		\par
		When $Z_{\mathscr{H}}=\varnothing$, we simply define the vertical part $Z_{\mathscr{V}}$ to be the entire $Z$.
	\end{definition}

	\subsection{Horizontal part of a special divisor}\label{hor-specialdiv}
	For an element $x\in\bbV$ such that $q(x)\neq0$, the local Hecke correspondence $\Gamma_x$ is a closed formal subscheme of $\cN^{2}$ (cf. $\S$\ref{local-hecke}). Denote by $\widetilde{\Gamma}_x$ the strict transform of $\Gamma_x$ under the blow up morphism $\pi:\cM\rightarrow\cN^{2}$. Notice that the composition of the closed immersion $\Gamma_x\hookrightarrow\cN^2$ and the projection to the first factor $\cN^2\rightarrow\cN$ is an isomorphism between $\Gamma_x$ and $\cN$, which also induces an isomorphism between $\Gamma_x\cap\cN^{2,\mathrm{ss}}$ and $\cN^{\mathrm{ss}}$. Therefore $\widetilde{\Gamma}_x\rightarrow\cN^\bl$ is also an isomorphism.
	\begin{lemma}\label{hor-divisor}
		Let $x\in\bbV$ be a nonzero element such that $n\coloneqq\nu_\varpi(\textup{det}(x))\geq0$.\\
		(i). If $n<\infty$, define $x^{\prime}=\varpi^{-[n/2]}x$. We have $\widetilde{\Gamma}_x=\calZ(x)_{\mathscr{H}}=\calZ(x^{\prime})_{\mathscr{H}}$. Moreover, if $n\geq1$, we also have $\widetilde{\Gamma}_x=\calY(\varpi^{-1}x)_{\mathscr{H}}=\calY(x^{\prime})_{\mathscr{H}}$.
        (ii). If $n=\infty$, i.e., $q_\bbV(x)=0$, we have $\calZ(x)_{\mathscr{H}}=\calY(x)_{\mathscr{H}}=\varnothing$.
	\end{lemma}
	\begin{proof}
		We first prove $(i)$. We will show that the equations cutting out the formal schemes $\calZ(x)_{\mathscr{H}}$, $\calZ(x^{\prime})_{\mathscr{H}}$, $\calY(\varpi^{-1}x)_{\mathscr{H}}$ and $\calY(x^{\prime})_{\mathscr{H}}$ are the same. For a point $z\in\cN^{2}(\bbF)$, define $\widehat{\cM}_{z}$ to be the completion of the formal scheme $\cM$ along the closed subscheme $\pi^{-1}(z)$. We only give the verification when $z\in\cN^{2,\textup{ss}}$ since the other cases are simpler. In that case, the formal scheme $\widehat{\cM}_{z}$ is covered by four open formal subschemes $\{\widehat{\cM}_z^{\ast_1\ast_2}\}$ where $\ast_1,\ast_2\in\{\circ,\bullet\}$ (cf. $\S$\ref{opencover}). We also assume that $z\in\calZ(x)$, otherwise both $\calZ(x)_{\mathscr{H}}$ and $\calY(\varpi^{-1}x)_{\mathscr{H}}$ are trivial at $z$ and the conclusion is obvious. By the action of $\Gamma_0(\varpi)$ on the standard basis at $z$ (cf. (\ref{action-gamma0p})), there are essentially four different possible types for the matrix $\bbD(x)_z$ according to Bushnell and Henniart \cite[$\S$17.1]{LLCforGL(2)}:
		\begin{align*}
			&a\cdot\begin{pmatrix}
				1 & 0 & 0 & 0\\
				0 & \varepsilon\varpi^{m} & 0 & 0\\
				0 & 0 & \varepsilon\varpi^{m} & 0\\
				0 & 0 & 0 & 1
			\end{pmatrix},&a\cdot\begin{pmatrix}
				\varepsilon\varpi^{m} & 0 & 0 & 0\\
				0 & 1 & 0 & 0\\
				0 & 0 & 1 & 0\\
				0 & 0 & 0 & \varepsilon\varpi^{m}
			\end{pmatrix},\end{align*}\begin{align*}
			 &a\cdot\begin{pmatrix}
				0 & \varepsilon\varpi^{m+1} & 0 & 0\\
				1 & 0 & 0 & 0\\
				0 & 0 & 0 & \varpi\\
				0 & 0 & \varepsilon\varpi^{m} & 0
			\end{pmatrix},&a\cdot\begin{pmatrix}
				0 & \varpi & 0 & 0\\
				\varepsilon\varpi^{m} & 0 & 0 & 0\\
				0 & 0 & 0 & \varepsilon\varpi^{m+1}\\
				0 & 0 & 1 & 0
			\end{pmatrix}.
		\end{align*}
		where $m\geq0$ is an integer and $a\in\calO_F\backslash\{0\}$. Without loss of generality, we can assume the matrix $\bbD(x)_z$ takes the following form:
		\begin{equation*}
			\bbD(x)_z=a\cdot\begin{pmatrix}
				1 & 0 & 0 & 0\\
				0 & \varepsilon\varpi^{m} & 0 & 0\\
				0 & 0 & \varepsilon\varpi^{m} & 0\\
				0 & 0 & 0 & 1
			\end{pmatrix},
		\end{equation*}
		for some integer $m\geq0$, $\varepsilon\in\calO_F^{\times}$ and $a\in\calO_F\backslash\{0\}$. The proof for the other three cases are similar so we omit it. Over $\widehat{\cM}^{\circ\circ}_z$, the divisors $\calZ(x)$ and $\calY(\varpi^{-1}x)$ are given by the following equations:
		\begin{align}
			\calZ(x): a\cdot T_0(1-\varpi^{m}\varepsilon v_1)=0,\,\,\,\,
			\calY(\varpi^{-1}x): a\varpi^{-1}\cdot v_2T_0^{2}(1-\varpi^{m}\varepsilon v_1)=0.\notag
		\end{align}
		Therefore when $m=0$ (notice that for the equation of the $\calY$-cycle, the element $a\varpi^{-1}\in\calO_F$ since we assume $n\geq1$), the four formal schemes $\calZ(x)_{\mathscr{H}}$, $\calZ(x^{\prime})_{\mathscr{H}}$, $\calY(\varpi^{-1}x)_{\mathscr{H}}$ and $\calY(x^{\prime})_{\mathscr{H}}$ are all cut out by the equation $1-\varepsilon v_1=0$. When $m\geq1$, these formal schemes are trivial at this point hence they are equal again. The same argument works for other open cover pieces so we omit them.
		\par
		Now we prove $(ii)$. Similar to the case $q_\bbV(x)\neq0$, the matrix $\bbD(x)_z$ has the following four possible types:
		\begin{equation*}
			a\cdot\begin{pmatrix}
				\varepsilon & 0 & 0 & 0\\
				0 & 0 & 0 & 0\\
				0 & 0 & 0 & 0\\
				0 & 0 & 0 & \varepsilon
			\end{pmatrix},a\cdot\begin{pmatrix}
				0 & 0 & 0 & 0\\
				0 & \varepsilon & 0 & 0\\
				0 & 0 & \varepsilon & 0\\
				0 & 0 & 0 & 0
			\end{pmatrix},a\cdot\begin{pmatrix}
				0 & \varepsilon\varpi & 0 & 0\\
				0 & 0 & 0 & 0\\
				0 & 0 & 0 & 0\\
				0 & 0 & \varepsilon & 0
			\end{pmatrix},a\cdot\begin{pmatrix}
				0 & 0 & 0 & 0\\
				\varepsilon & 0 & 0 & 0\\
				0 & 0 & 0 & \varepsilon\varpi\\
				0 & 0 & 0 & 0
			\end{pmatrix}.
		\end{equation*}
		where $a\in\calO_F\backslash\{0\}$. By calculating local equations similar to $(i)$, we can easily verify that $\calZ(x)_\mathscr{H}=\calY(x)_\mathscr{H}=\varnothing$.
	\end{proof}
	Let $x\in\bbV$ be an element such that $\nu_\varpi(q_\bbV(x))\geq0$, there is a morphism $\calZ(x)_{\mathscr{H}}$ ($=\calY(\varpi^{-1}x)_{\mathscr{H}}$ when $\nu_\varpi(\textup{det}(x))\geq1$) $\rightarrow\cN$ given by the composition of the equality $\calZ(x)_{\mathscr{H}}=\widetilde{\Gamma}_x$ by Lemma \ref{hor-divisor}, and the closed immersion $\widetilde{\Gamma}_x\rightarrow\cM$, and finally the projection to the first factor $\cM\rightarrow\cN^{2}\rightarrow\cN$. It induces an isomorphism $\iota_x:\calZ(x)_{\mathscr{H}}\xrightarrow{\sim}\cN^{\bl}$.
	\begin{lemma}\label{spe-divisor-pull-back}
		Let $x\in\bbV$ be an element such that $0\le n\coloneqq\nu_\varpi(\textup{det}(x))<\infty$. Denote by $x^{\prime}$ the element $\varpi^{-[n/2]}x$. Let $y\in\bbV$ be another element such that $(x,y)_\bbV=0$. We have $y_0\coloneqq x^{\prime-1}y\in\bbV^{0}$.\\
		(i). If $n$ is even, the morphism $\iota_x$ induces the following isomorphisms:
		\begin{align*}
			\calZ(x)_{\mathscr{H}}\cap\calZ(y)\xrightarrow{\sim}\calZ_{\cN^{\bl}}(y_0),\,\,\,\,\calZ(x)_{\mathscr{H}}\cap\calY(y)\xrightarrow{\sim}\calY_{\cN^{\bl}}(y_0[1]).
		\end{align*}
		(ii). If $n$ is odd, the morphism $\iota_x$ induces the following isomorphisms:
		\begin{align*}
			\calZ(x)_{\mathscr{H}}\cap\calZ(y)\xrightarrow{\sim}\calY_{\cN^{\bl}}(y_0[1]),\,\,\,\,\calZ(x)_{\mathscr{H}}\cap\calY(y)\xrightarrow{\sim}\calZ_{\cN^{\bl}}(\varpi y_0).
		\end{align*}
	\end{lemma}
	\begin{proof}
		We only give the proof for the case $n$ is even and the intersection of $\calZ$-cycles. It's easy to verify that we have the following isomorphism under the projection to the first factor morphism $\cN^{2}\rightarrow\cN$:
		\begin{equation*}
			\Gamma_x\cap\calZ_{\cN^{2}}(y)\xrightarrow{\sim}\calZ_{\cN}(y_0)
		\end{equation*}
		Then we get $\calZ(x)_{\mathscr{H}}\cap\calZ(y)\xrightarrow{\sim}\calZ_{\cN^{\bl}}(y_0)$ by Lemma \ref{hor-divisor}.
	\end{proof}
	Lemma \ref{spe-divisor-pull-back} has the following immediate corollary:
	\begin{corollary}\label{divisor-on-blow-up-N}
		Let $x\in\bbV^{0}$ (resp. $\bbV^{1}$) be a nonzero element, the special cycle $\calZ_{\cN}^{\bl}(x)$ (resp. $\calY^{\bl}_{\cN}(x)$) is an effective Cartier divisor on $\cN^{\bl}$.
	\end{corollary}
    
\subsection{Noetherian property}
	\begin{lemma}\label{co-an-iso}
		Let $L\subset\bbV$ be an $\calO_F$-lattice of rank $r$.\\
		(i). If $r=3$, or $r=2$ and $L$ is co-anisotropic, then $\calZ(L)$ and $\calY(L)$ are noetherian.\\
		(ii). If $r=3$, or $r=2$ and $L$ is co-isotropic, then $\calZ(L)_{\mathscr{H}}=\calY(L)_{\mathscr{H}}=\varnothing$.
	\end{lemma}
	\begin{proof}
		Notice that for all lattices $L\subset\bbV$, we have $\calY(L)\subset\calZ(\varpi L)$, hence we only need to prove the two statements for $\calZ(L)$. The proof of $(i)$ is similar to \cite[Lemma 4.12.2 (i)]{LiZhang-orthogonalKR} since we have the stratification (\ref{reduced-locus-M}) of $\cM^{\textup{red}}$.
		\par
		Now we consider $(ii)$. We first prove the case $r=2$. Let $L\subset\bbV$ be a rank 2 co-isotropic lattice with two $\calO_F$-generators $x_1,x_2$ such that $(x_1,x_2)_\bbV=0$. Let $n_i=\nu_\varpi(q_\bbV(x_i))$ and $x_i^{\prime}=\varpi^{-[n_i/2]}x_i$ for $i=1,2$. The co-isotropic property of $L$ implies that $L_{F}$ itself is isotropic. We have the following inclusions:
		\begin{equation*}
			\calZ(L)_{\mathscr{H}}\subset\calZ(x_1)_{\mathscr{H}}\cap\calZ(x_2)_{\mathscr{H}}\subset\calZ(x_1)_{\mathscr{H}}\cap\calZ(x_2^{\prime}).
		\end{equation*}
		Isotropicity of $L$ implies that $n_1\equiv n_2$ mod $2$. Therefore we discuss the following cases:
		\begin{itemize}
			\item If $n_1$ and $n_2$ are both even. By Lemma \ref{spe-divisor-pull-back} and \cite[Corollary 3.4]{KRshimuracurve}, the intersection $\calZ(x_1)_{\mathscr{H}}\cap\calZ(x_2^{\prime})$ is purely vertical. Hence $\calZ(L)_{\mathscr{H}}=\varnothing$.
			\item If $n_1$ and $n_2$ are both odd. By Lemma \ref{spe-divisor-pull-back}, we have $\calZ(x_1)_{\mathscr{H}}\cap\calZ(x_2^{\prime})=\calY_{\cN^{\bl}}(y_1)$, where $y_1=\iota(\Pi)x_1^{\prime-1}x_2^{\prime}$. By Remark \ref{quadratic-form}, we have
			\begin{equation*}
				q^{1}(y_1)=-\varpi\cdot\frac{\textup{det}(x_2^{\prime})}{\textup{det}(x_1^{\prime})}.
			\end{equation*}
			Since $L$ is isotropic, the quadratic lattice spanned by $\delta\Pi$ and $y_1$ is anisotropic. Hence $\calY_{\cN^{\bl}}(y_1)$ is purely vertical by \cite[Lemma 3.5]{Ter11} (see also \cite[Lemma 4.12.2 (ii)]{LiZhang-orthogonalKR}).
		\end{itemize}
		\par
		If $r=3$, the rank $3$ lattice $L\subset\mathrm{M}_2(F)$ must contain an isotropic vector $x$. Hence $\calZ(L)_{\mathscr{H}}\subset\calZ(x)_{\mathscr{H}}=\varnothing$ by Lemma \ref{hor-divisor}(ii).
	\end{proof}

	\subsection{Linear invariance}
    \begin{lemma}\label{lem: suitable filtration}
        Let $\boldsymbol{x}=(x_1,\cdots,x_n)\in\bbV^{n}$ be an element where $1\leq n\leq 3$ is a positive integer, and $x_1,\cdots,x_n$ are linearly independent. Then the element $\calO_{\calZ(x_1)}\otimes^{\bbL}_{\calO_{\cM}}\cdots\otimes^{\bbL}_{\calO_{\cM}}\calO_{\calZ(x_n)}$ belongs to the group $\textup{F}^{n}K_0^{\cap_{i=1}^n\calZ(x_i)}(\cM)$.
    \end{lemma}
    \begin{proof}
        For $n=1$, this is the direct consequence of Lemma \ref{divisor-on-M}. For $n=2$, formula \eqref{reduced-locus-M} and $\S$\ref{hor-specialdiv} imply the following decomposition of the special divisor $\calZ(x)$:
        \begin{equation}\label{eq: decom-special-div}
			\calZ(x)=\calZ(x)_{\mathscr{H}}+\sum\limits_{\Lambda\in\textup{Vert}(\bbV)}m_{\Lambda}(x)\cdot\calV^{\bl}(\Lambda),
		\end{equation}
        where $m_{\Lambda}(x)$ are non-negative integers. By \cite[Lemma 4.1.1]{HZmodular},
        \begin{equation}\label{eq: decom zx}
            \calO_{\calZ(x)}-\calO_{\calZ(x)_{\scrH}}-\sum\limits_{\Lambda\in\textup{Vert}(\bbV)}m_{\Lambda}(x)\calO_{\calV^\bl(\Lambda)}\in\mathrm{F}^2K_0^{\calZ(x)}(\calM).
        \end{equation}
        Hence for $x_1$, $x_2\in\bbV$, the following element belongs to $\mathrm{F}^2K_0^{\calZ(x_1)\cap\calZ(x_2)}(\calM)$:
        \begin{equation*}
            \calO_{\calZ(x_1)}\otimes_{\calO_\cM}^\mathbb{L}\calO_{\calZ(x_2)}-\calO_{\calZ(x_1)_{\scrH}}\otimes_{\calO_\cM}^\mathbb{L}\calO_{\calZ(x_2)}-\sum\limits_{\Lambda\in\textup{Vert}(\bbV)}m_{\Lambda}(x_1)\calO_{\calV^\bl(\Lambda)}\otimes_{\calO_\cM}^\mathbb{L}\calO_{\calZ(x_2)}
        \end{equation*}

        There exists some positive integer $m$ such that $\varpi^{m}x_2=ax_1+y$ where $a\in\calO_F$ and $(y,x_1)=0$. Then $\calZ(x_1)_\scrH\cap\calZ(x_2)\subset\calZ(x_1)_\scrH\cap\calZ(\varpi^mx_2)=\calZ(x_1)_\scrH\cap\calZ(y)$. By Lemma \ref{spe-divisor-pull-back}, $\calZ(x_1)_\scrH\cap\calZ(y)$ is an effective divisor on $\calZ(x_1)_\scrH$, hence $\calO_{\calZ(x_1)_{\scrH}}\otimes_{\calO_\cM}^\mathbb{L}\calO_{\calZ(x_2)}=\calO_{\calZ(x_1)_\scrH\cap\calZ(x_2)}\in\mathrm{F}^2K_0^{\calZ(x_1)\cap\calZ(x_2)}(\calM)$.

       For each $\Lambda\in\mathrm{Vert}(\bbV)$, 
        \begin{equation*}
            \calO_{\calV^\bl(\Lambda)}\otimes_{\calO_\cM}^\mathbb{L}\calO_{\calZ(x_2)}=\calO_{\calV^\bl(\Lambda)}-\calO(-\calZ(x_2))|_{\calV^\bl(\Lambda)}.
        \end{equation*}
        The right hand side is clearly an element in $\mathrm{F}^2K_0^{\calZ(x_1)\cap\calZ(x_2)}(\calM)$. Therefore we conclude that $\calO_{\calZ(x_1)}\otimes_{\calO_\cM}^\mathbb{L}\calO_{\calZ(x_2)}\in\mathrm{F}^2K_0^{\calZ(x_1)\cap\calZ(x_2)}(\calM)$.

        For $n=3$, the first two derived tensor product $\calO_{\calZ(x_1)}\otimes_{\calO_\cM}^\mathbb{L}\calO_{\calZ(x_2)}$ is a locally finite linear combinations of $\calO_{\mathrm{Spf}W}$ and $\calO_{\bbP_\bbF^1}$ by Lemma \ref{spe-divisor-pull-back} and \ref{lem: sim special}, where $W$ is either $\OFb$ or a ramified extension of it. By the linearly independence property, 
        \begin{equation*}
            \calO_{\mathrm{Spf}W}\otimes_{\calO_\cM}^\bbL\calO_{\calZ(x_3)},\,\,\calO_{\bbP_\bbF^1}\otimes_{\calO_\cM}^\bbL\calO_{\calZ(x_3)}=\calO_{\bbP_\bbF^1}-\calO(-\calZ(x_3))|_{\bbP_\bbF^1}\in F^3K_0^{\cap_{i=1}^3\calZ(x_i)}(\cM).
        \end{equation*}
        Hence $\calO_{\calZ(x_1)}\otimes_{\calO_\cM}^\mathbb{L}\calO_{\calZ(x_2)}\otimes_{\calO_\cM}^\mathbb{L}\calO_{\calZ(x_3)}\in\mathrm{F}^3K_0^{\cap_{i=1}^3\calZ(x_i)}(\calM)$.
    \end{proof}
	
    In the following paragraphs, denote by $[\calO_{\calZ(x_1)}\otimes^{\bbL}_{\calO_{\cM}}\cdots\otimes^{\bbL}_{\calO_{\cM}}\calO_{\calZ(x_n)}]$ the image of $\calO_{\calZ(x_1)}\otimes^{\bbL}_{\calO_{\cM}}\cdots\otimes^{\bbL}_{\calO_{\cM}}\calO_{\calZ(x_n)}$ in the quotient group $\textup{Gr}^{n}K_0^{\cap_{i=1}^n\calZ(x_i)}(\cM)$.
	\begin{lemma}\label{linear-invariance}
		Let $M\subset\bbV$ be a non-degenerate $\calO_F$-lattice of rank $2$. Let $\{x,y\}$ be an $\calO_F$-basis of $M$. The elements $[\calO_{\calZ(x)}\otimes^{\mathbb{L}}_{\calO_{\cM}}\calO_{\calZ(y)}]\in\textup{Gr}^{2}K_0^{\mathcal{Z}(M)}(\cM)$ and $[\calO_{\calY(x)}\otimes^{\mathbb{L}}_{\calO_{\cM}}\calO_{\calY(y)}]\in\textup{Gr}^{2}K_0^{\mathcal{Y}(M)}(\cM)$ are independent of the choices of the basis $\{x,y\}$.
	\end{lemma}
	\begin{proof}
		  We only give the proof for $\calZ$-cycles, the proof for $\calY$-cycles follows from it and Corollary \ref{cor: y-z-translate}. By the decomposition (\ref{eq: decom zx}), we have the following identity in $\mathrm{Gr}^2K_0^{\mathcal{Z}(M)}(\cM)$:
		\begin{align*}
			[\calO_{\calZ(x)}\otimes^{\mathbb{L}}_{\calO_{\cM}}\calO_{\calZ(y)}]=[\calO_{\calZ(x)_{\mathscr{H}}}\otimes^{\mathbb{L}}_{\calO_{\cM}}\calO_{\calZ(y)}]+\sum\limits_{\Lambda\in\textup{Vert}(\bbV)}m_{\Lambda}(x)\cdot[\calO_{\calV^{\bl}(\Lambda)}\otimes^{\mathbb{L}}_{\calO_{\cM}}\calO_{\calZ(y)}].
		\end{align*}
        
		Let $y^{\prime}=ay+bx$ where $a\in\calO_F^{\times}$ and $b\in\calO_F$. By the proof of Lemma \ref{lem: suitable filtration}, the intersections $\calZ(x)_\scrH\cap\calZ(y)$ and $\calZ(x)_\scrH\cap\calZ(y')$ are proper. Hence
		\begin{align*}
			\calO_{\calZ(x)_\mathscr{H}}\otimes^{\mathbb{L}}_{\calO_{\cM}}\calO_{\calZ(y)}=\calO_{\calZ(x)_\mathscr{H}}\otimes_{\calO_{\cM}}\calO_{\calZ(y)}&=\calO_{\calZ(x)_\mathscr{H}\cap\calZ(y)}\\&=\calO_{\calZ(x)_\mathscr{H}\cap\calZ(y^{\prime})}=\calO_{\calZ(x)_\mathscr{H}}\otimes^{\mathbb{L}}_{\calO_{\cM}}\calO_{\calZ(y^{\prime})}.
		\end{align*}
		Next we prove that for all vertex lattices $\Lambda\subset\bbV$ such that $m_\Lambda(x)\neq0$, we have
		\begin{equation}\label{vert-invariance}
			[\calO_{\calV^{\bl}(\Lambda)}\otimes^{\mathbb{L}}_{\calO_{\cM}}\calO_{\calZ(y)}]=[\calO_{\calV^{\bl}(\Lambda)}\otimes^{\mathbb{L}}_{\calO_{\cM}}\calO_{\calZ(y^{\prime})}].
		\end{equation}
		\par
		If $t(\Lambda)=0$, we have $x\in\varpi\Lambda$ if $m_\Lambda(x)\neq0$ by Lemma \ref{rough-int}, then (\ref{vert-invariance}) follows from Proposition \ref{prop: spe-vertex} (b). If $t(\Lambda)=2$, we have $x\in\Lambda$ if $m_\Lambda(x)\neq0$ by Lemma \ref{rough-int}, then (\ref{vert-invariance}) follows from Proposition \ref{prop: spe-vertex} (a). If $t(\Lambda)=4$, we have $x\in\Lambda$ if $m_\Lambda(x)\neq0$ by Lemma \ref{rough-int}, then (\ref{vert-invariance}) follows from Proposition \ref{prop: spe-vertex} (c). Therefore we have shown that the element $[\calO_{\calZ(x)}\otimes^{\mathbb{L}}_{\calO_{\cM}}\calO_{\calZ(y)}]$ is invariant under the matrix $\left(\begin{smallmatrix}
			1 & b\\
			0 & a
		\end{smallmatrix}\right)$, it is also invariant under scalar multiplication and $\left(\begin{smallmatrix}
			0 & 1\\
			1 & 0
		\end{smallmatrix}\right)$. Therefore the element $[\calO_{\calZ(x)}\otimes^{\mathbb{L}}_{\calO_{\cM}}\calO_{\calZ(y)}]$ is invariant under the group $\textup{GL}_2(\calO_F)$, i.e., it is independent of the choices of the basis $\{x,y\}$.
	\end{proof}
	\subsection{Intersection numbers on $\cM$}
	Let $L\subset\bbV$ be an $\calO_F$-lattice of rank $r$ where $1\leq r\leq 3$. Let $\boldsymbol{x}=\{x_1,\cdots,x_r\}$ be a basis of $L$. Define
	\begin{equation*}
		{^{\mathbb{L}}\mathcal{Z}}(\boldsymbol{x})\coloneqq[\calO_{\mathcal{Z}(x_1)}\otimes^{\mathbb{L}}_{\calO_{\cM}}\cdots\otimes^{\mathbb{L}}_{\calO_{\cM}}\calO_{\mathcal{Z}(x_r)}]\in\textup{Gr}^{r}K_0^{\mathcal{Z}(L)}(\cM).
	\end{equation*}
	and \begin{equation*}
		{^{\mathbb{L}}\mathcal{Y}}(\boldsymbol{x})\coloneqq[\calO_{\mathcal{Y}(x_1)}\otimes^{\mathbb{L}}_{\calO_{\cM}}\cdots\otimes^{\mathbb{L}}_{\calO_{\cM}}\calO_{\mathcal{Y}(x_r)}]\in\textup{Gr}^{r}K_0^{\mathcal{Y}(L)}(\cM).
	\end{equation*}
	Notice that the elements ${^{\mathbb{L}}\mathcal{Z}}(\boldsymbol{x})$ and ${^{\mathbb{L}}\mathcal{Y}}(\boldsymbol{x})$ are invariant under permutations and operations of the form $x_i\rightarrow a_ix_i+a_jx_j$ for some $a_i\in\calO_F^{\times}$ and $a_j\in\calO_F$ by Lemma \ref{linear-invariance}. We can also transform the basis $\boldsymbol{x}$ by permutations and operations of the form $x_i\rightarrow a_ix_i+a_jx_j$ for some $a_i\in\calO_F^{\times}$ and $a_j\in\calO_F$ to get any another basis $\boldsymbol{x}^{\prime}=\{x_1^{\prime},\cdots,x_r^{\prime}\}$ of $L$. Therefore the elements ${^{\mathbb{L}}\mathcal{Z}}(\boldsymbol{x})$ and ${^{\mathbb{L}}\mathcal{Y}}(\boldsymbol{x})$ only depend on $L$.
	\begin{definition}
		Let $L\subset\bbV$ be an $\calO_F$-lattice of rank $r$ where $1\leq r\leq 3$. Let $\{x_1,\cdots,x_r\}$ be a basis of $L$. Define the derived special cycle 
		\begin{equation*}
			{^{\mathbb{L}}\mathcal{Z}}(L)\coloneqq[\calO_{\mathcal{Z}(x_1)}\otimes^{\mathbb{L}}_{\calO_{\cM}}\cdots\otimes^{\mathbb{L}}_{\calO_{\cM}}\calO_{\mathcal{Z}(x_r)}]\in\textup{Gr}^{r}K_0^{\mathcal{Z}(L)}(\cM).
		\end{equation*}
		\begin{equation*}
			{^{\mathbb{L}}\mathcal{Y}}(L)\coloneqq[\calO_{\mathcal{Y}(x_1)}\otimes^{\mathbb{L}}_{\calO_{\cM}}\cdots\otimes^{\mathbb{L}}_{\calO_{\cM}}\calO_{\mathcal{Y}(x_r)}]\in\textup{Gr}^{r}K_0^{\mathcal{Y}(L)}(\cM).
		\end{equation*}
	\end{definition}
	\begin{definition}
		Let $L\subset\bbV$ be a $\calO_F$-lattice of rank 3. Define the arithmetic intersection numbers
		\begin{equation*}
			\Int^{\mathcal{Z}}(L)\coloneqq\chi(\cM,{^{\mathbb{L}}\mathcal{Z}}(L)),\,\,\,\,\Int^{\mathcal{Y}}(L)\coloneqq\chi(\cM,{^{\mathbb{L}}\mathcal{Y}}(L))
		\end{equation*}
		Here $\chi$ denotes the Euler--Poincare characteristic.
	\end{definition}

    Later on, we will only study the number $\Int^\calZ$, because by Corollary \ref{cor: y-z-translate}, for all rank $3$ lattices $L\subset\bbV$,
    \begin{equation}\label{equ: inty-z}
        \Int^{\mathcal{Y}}(L)=\Int^\calZ(\varpi g^{-1}L),
    \end{equation}
    where $g\in\mathrm{GL}_2(F)$ is an arbitrary element with $\nu_\varpi(\det g)=1$.

	\subsection{Finiteness of the intersection numbers}
	\begin{lemma}\label{finiteness}
		Let $L\subset\bbV$ be an $\calO_F$-lattice of rank $3$. Then the formal schemes $\calZ(L)$ and $\calY(L)$ are proper schemes over $\textup{Spf}\,\OFb$. In particular, the intersection numbers $\Int^{\mathcal{Z}}(L)$ and $\Int^{\mathcal{Y}}(L)$ are finite.
	\end{lemma}
	\begin{proof}
		By Lemma \ref{co-an-iso}($i$), the formal scheme $\calZ(L)$ is noetherian. Hence the vertical part $\calZ(L)_{\mathscr{V}}$ is a closed formal subscheme of $\cM\times_{\Spf\OFb}\Spf\OFb/(\varpi^N)$ for some number $N>0$, hence $\calZ(L)_{\mathscr{V}}$ is a scheme. By Lemma \ref{co-an-iso} ($ii$), the horizontal part $\calZ(L)_{\mathscr{H}}$ is empty, and so $\calZ(L)$ is a scheme. By Lemma \ref{co-an-iso} ($i$), we know that $\calZ(L)$ noetherian, hence is contained in finitely many irreducible components of $\cM^{\textup{red}}$. Since the scheme $\calZ(L)$ is a closed formal subscheme of $\cM$ and each irreducible component of $\cM^{\textup{red}}$ is proper over $\textup{Spec}\,\mathbb{F}$, it follows that the scheme $\calZ(L)$ is proper over $\textup{Spf}\,\OFb$. The same argument also applies to $\calY(L)$. 
	\end{proof}

	\section{Arithmetic intersection numbers on a single Drinfeld space}
	In this section, we revisit the single Drinfeld space case studied by Kudla--Rapoport in \cite{KRshimuracurve} and \cite{Ter08}.%in the framework as in \S \ref{sec: KR conjecture}.

	\subsection{The reduced locus of $\cN$}
	Similar to $\S$\ref{reduced-locus-product}, the goal of this section is to give a detailed description of the reduced locus of the formal scheme $\cN$ in terms of vertex lattices in $\bbV^{0}$. Recall that $\cN^{\textup{red}}$ is a union of projective lines.
	\par
	Let $z_0\in\cN(\bbF)$ be a point corresponding to the framing object $(\bbX,\textup{id})$. Recall that in $\S$\ref{reduced-locus-N-naive}, we defined $\calV_i^{0}=\bbD^{i}(\bbX)^{\mathbf{V}_{z_0}\iota(\Pi)^{-1}}$ for $i=0,1$. The $\calO_F$-lattice $\calV_0^{0}$ span the vector space $U$, we also identify the $\calO_F$-lattice $\calV_1^{0}$ with $\iota(\Pi)\calV_1^{0}\subset U$. In the following, we still use $\Lambda_{2}^{0}$ and $\Lambda_0^{0}$ to denote vertex lattices of type $2$ and $0$, but they are contained in the space $\bbV^{0}$ and have rank $3$ over $\calO_F$.
	\begin{itemize}
		\item Type 2: Let $\Lambda_2^{0}\subset\bbV^{0}$ be a vertex lattice of type $2$ such that under the standard basis ${e_0,f_1,e_1,f_0}$ of $\bbD(\bbX)$, the lattice $\Lambda_2^{0}$ consists of the following elements
		\begin{equation}\label{type-2-typical}
			\begin{pmatrix}
				a & \varpi b & 0 & 0\\
				c & -a & 0 & 0\\
				0 & 0 & -a & \varpi c\\
				0 & 0 & b & a
			\end{pmatrix},
		\end{equation}
		where $a,b,c\in\calO_F$. By Lemma \ref{thm: equation of Z(x) flat model of curve}, we get $\calZ(\Lambda_2^{0})=\calY\left(\left(\Lambda_2^{0}\right)^{\vee}[1]\right)=z_0\in\cN(\bbF)$ is a single point.
		\item Type 0a: Let $\Lambda_0^{0}\subset\bbV^{0}$ be a vertex lattice of type $0$ such that under the standard basis ${e_0,f_1,e_1,f_0}$ of $\bbD(\bbX)$, the lattice $\Lambda_0^{0}$ consists of the following elements
		\begin{equation}
			\begin{pmatrix}
				a & b & 0 & 0\\
				c & -a & 0 & 0\\
				0 & 0 & -a & \varpi c\\
				0 & 0 & \varpi^{-1}b & a
			\end{pmatrix},
		\end{equation}
		where $a,b,c\in\calO_F$. By Lemma \ref{thm: equation of Z(x) flat model of curve}, we get $\calY\left(\Lambda_0^{0}[1]\right)=\bbP(\calV_{0}^{0})$.
		\item Type 0b: Let $\Lambda_0^{\prime0}\subset\bbV^{0}$ be a vertex lattice of type $0$ such that under the standard basis ${e_0,f_1,e_1,f_0}$ of $\bbD(\bbX)$, the lattice $\Lambda_0^{\prime0}$ consists of the following elements
		\begin{equation}
			\begin{pmatrix}
				a & \varpi b & 0 & 0\\
				\varpi^{-1}c & -a & 0 & 0\\
				0 & 0 & -a & c\\
				0 & 0 & b & a
			\end{pmatrix},
		\end{equation}
		where $a,b,c\in\calO_F$. By Lemma \ref{thm: equation of Z(x) flat model of curve}, we get $\calY\left(\Lambda_0^{\prime0}[1]\right)=\bbP(\calV_{1}^{0})$.
	\end{itemize}
	\par
	Let $\Lambda\in\textup{Vert}(\bbV^{0})$. The type $t(\Lambda)$ of $\Lambda$ must be $0, 2$. Notice that $\textup{GSpin}(\bbV^{0})\simeq\textup{GL}_2$, there exists an element $g\in\textup{GSpin}(\bbV^{0})$ such that $g\Lambda g^{-1}$ equal to one of the 3 types of vertex lattices listed above. Define
	\begin{equation*}
		\calV_{\cN}(\Lambda)=\calY_{\cN}\left(\Lambda^{\vee}[1]\right).
	\end{equation*}
	Since the group $\textup{PGL}_2(F)$ acts transitively on the set of projective lines in $\cN^{\textup{red}}$, we conclude that
	\begin{equation}\label{reduced-locus-N}
		\cN^{\textup{red}}=\bigcup\limits_{\Lambda\in\textup{Vert}(\bbV^{0})}\calV_{\cN}(\Lambda),\,\,\,\,\cN^{\textup{ss}}=\bigcup\limits_{\Lambda\in\textup{Vert}^{2}(\bbV^{0})}\calV_{\cN}(\Lambda).
	\end{equation}
	\par
	We can also deduce a description of the reduced locus of $\cN^{\bl}$. Let $\Lambda\in\textup{Vert}^{0}(\bbV^{0})$ (resp. $\Lambda\in\textup{Vert}^{2}(\bbV^{0})$), denote by $\calV^{\bl}_{\cN}(\Lambda)$ the strict transform (resp. the total transform) of the special cycle $\calV_{\cN}(\Lambda)$ under the blow up morphism $\pi_{\cN}$. Both of them are isomorphic to $\bbP_{\bbF}^{1}$. By (\ref{reduced-locus-N}), we have
	\begin{equation}\label{reduced-locus-N-bl}
		(\cN^{\bl})^\mathrm{red}=\bigcup\limits_{\Lambda\in\textup{Vert}(\bbV^{0})}\calV^{\bl}_{\cN}(\Lambda).
	\end{equation}
	\begin{remark}
		It's actually more natural to write down the stratifications (\ref{reduced-locus-N}) and (\ref{reduced-locus-N-bl}) in terms of the vertex lattices of $\bbV^{1}$. Our notations are taken to keep consistence with that of \cite{KRshimuracurve}.
	\end{remark}

    \subsection{An open cover of $\cN^\bl$}
    To understand the geometry of $\cN^\bl$, we consider an explicit open cover: Let $\Lambda\in\textup{Vert}^{2}(\bbV^0)$, we know that $\calZ_{\cN}(\Lambda)=z$ for a point $z\in\cN^{\textup{ss}}$. Define $\cN_{\Lambda}^\bl=\pi_\cN^{-1}\left(U_{z}\right)$. The open cover is given by $\{\cN_{\Lambda}^\bl\}_{\Lambda\in\textup{Vert}^{2}(\bbV^0)}$. We will refer to this open cover as the \textit{standard open cover} of $\cN^\bl$ in the following paragraphs. The formal scheme $\cN^\bl_{\Lambda}$ is covered by the following 2 open formal subschemes:
	\begin{itemize}
		\item [$\cN_{\Lambda}^{\bl,\circ}$:] The formal scheme $\cN_{\Lambda}^{\bl,\circ}\simeq\textup{Spf}\,\OFb[v][T_0]/\left(\varpi-vT_0^{2}\right)$. The exceptional divisor $\Exc$ is cut out by the equation $T_0$, and $T_1=vT_0$.
		\item [$\cN_{\Lambda}^{\bl,\bullet}$:] The formal scheme $\cN_{\Lambda}^{\bl,\bullet}\simeq\textup{Spf}\,\OFb[u][T_1]/\left(\varpi-uT_1^{2}\right)$. The exceptional divisor $\Exc$ is cut out by the equation $T_1$, and $T_0=uT_1$.
	\end{itemize}
    The above two open formal subschemes are glued together by $uv=1$.
    
	\subsection{Equations of special cycles on $\cN$}
	Let $z$ be a superspecial point with a standard basis of $\bD(X_z)$ chosen as in \S\ref{coordinate-on-N}.
	\begin{lemma}\label{thm: equation of Z(x) flat model of curve}
		Let $z\in \cN(\F)$ be a superspecial point. Let $x=\kzxz{a}{b\Pi}{c\Pi}{-a}\in \bV^0$ where we use the identification $\bV^0=\mathrm{M}_2(F)^{\mathrm{tr}=0}$ with $\bX$ in \eqref{eq: bV in M2} replaced by $X_z$. Then 
		\begin{itemize}
			\item [(i)]The point $z\in\calZ_{\cN}(x)$ if and only if $a,b,c\in\calO_F$. In that case the special cycle $\calZ_{\cN}(x)$ is cut out by the following equations on the formal subscheme $U_{z}$:
			\begin{align*}
				T_0(bT_1-2a -cT_0) &=0,\\
				T_1(bT_1-2a-cT_0)&=0.
			\end{align*}
			\item[(ii)] The point $z\in\calY_{\cN}(x[1])$ if and only if $b^{\prime}\coloneqq\varpi b\in\calO_F$ and $c^{\prime}\coloneqq\varpi c\in\calO_F$. In that case the special cycle $\calY_{\cN}(x[1])$ is cut out by the following equations on the formal subscheme $U_{z}$:
			\begin{align*}
				2aT_0T_1-b^{\prime}T_1+c^{\prime}T_0=0.
			\end{align*}
		\end{itemize}
	\end{lemma}
	\begin{proof}
		By taking $x=1$ in Lemma \ref{spe-divisor-pull-back}, we can see both statements follow from Lemma \ref{special-homo-matrix}.
	\end{proof}
    \begin{remark}\label{rem: eq special div on N-blow}
        Let $\Lambda\in\mathrm{Vert}^2(\bbV^0)$ be the lattice corresponding to $z$, then the special cycle $\calZ_\cN^\bl(x)$ is given by the following equations in the open cover $\cN_\Lambda^\bl$:
\begin{equation*}
  \begin{tikzcd}[row sep=0.6em]
    \cN^{\bl,\circ}_\Lambda
      \arrow[r, <->, "uv=1"]
    &
    \cN^{\bl,\bullet}_\Lambda
    \\
    T_0(bvT_0-2a-cT_0)
      \arrow[r, shift left, "\times v"]
    &
    T_1(bT_1-2a-cuT_1)
      \arrow[l, shift left, "\times u"]
  \end{tikzcd}
\end{equation*}
    \end{remark}

   \subsection{Some simple special divisors on $\cN^{\mathrm{bl}}$}
   \begin{lemma}\label{lem: sim special}
       Let $x\in\bbV^{0}$ be an element, let $L^\flat$ be the $\calO_F$-lattice spanned by $x$.
       \begin{itemize}
           \item [(i).] If $\mathrm{val}(L^{\flat})=0$ and $L^\flat$ is co-anisotropic in $\bbV^{0}$, then there exists a unique $\Lambda\in\mathrm{Vert}^{0}(\bbV^{0})$ such that $x\in \Lambda$, then
           \begin{equation*}
               \calZ_\cN^{\bl}(x)=\textup{two}\,\,\textup{Spf}\,\OFb\textup{-points supported on }\calV_{\cN}^{\bl}(\Lambda)\backslash\cup_{\substack{\Lambda^\prime\in\mathrm{Vert}^{2}(\bbV^0)\\\Lambda^\prime\subset\Lambda}}\calV_\cN^{\bl}(\Lambda^\prime).
           \end{equation*}
           \item [(ii).] If $\mathrm{val}(L^{\flat})=0$ and $L^\flat$ is co-isotropic in $\bbV^{0}$, then
           \begin{equation*}
               \calZ_\cN^{\bl}(x)=\sum\limits_{\substack{\Lambda\in\mathrm{Vert}^{2}(\bbV^{0})\\x\in\Lambda}}\calV_{\cN}^{\bl}(\Lambda)
           \end{equation*}
           \item [(iii).] If $\mathrm{val}(L^{\flat})=1$, then $L^\flat$ is co-anisotropic in $\bbV^{0}$ and there exists a unique $\Lambda\in\mathrm{Vert}^{2}(\bbV^{0})$ such that $x\in \Lambda$, and
           \begin{equation*}
               \calZ_\cN^{\bl}(x)=\calZ_\cN^{\bl}(x)_{\scrH}+2\cdot\calV_{\cN}^{\bl}(\Lambda),
           \end{equation*}
           here $\calZ_\cN^{\bl}(x)_{\scrH}$ is supported on $\calV^{\bl}_{\cN}(\Lambda)$ and is isomorphic to $\textup{Spf}\,W$, where $W$ is a ramified extension of $\OFb$ of degree $2$.
       \end{itemize}
   \end{lemma}
   \begin{proof}
       Part (i) is proved in \cite[Corollary 2.7(i), Proposition 3.2]{KRshimuracurve}, with the fact that the blow-up morphism $\cN^\bl\rightarrow\cN$ is an isomorphism outside $\cN^{\textup{ss}}$.

       Part (ii) and (iii) are proved similarly. We only present the proof of (iii). It is proved in \cite[Proposition 3.3(iii)]{KRshimuracurve} that the special cycle $\calZ_\cN(x)$ is supported on $\cN^{\textup{ss}}$. Let $z\in\calZ_\cN(x)(\mathbb{F})$ be a point corresponding to $\Lambda\in\mathrm{Vert}^2(\mathbb{V}^0)$ such that $x=\kzxz{a}{b\Pi}{c\Pi}{-a}$ with $a,b,c\in\calO_F$. Since $\val(L^\flat)=1$, $\nu_\varpi(a)\geq1$ and $b,c\in\calO_F^\times$. Let $a=\varpi a^\prime$. By Remark \ref{rem: eq special div on N-blow}, the equation of $\calZ_\cN^\bl(x)$ is given by
       \begin{equation}\label{eq: x val =1}
           T_0^{2}(bv-c-2va^\prime T_0)\,\,\textup{on $\cN^{\bl,\circ}_\Lambda$},\,\,\,T_1^{2}(b-cu-2ua^\prime T_1)\,\,\textup{on $\cN^{\bl,\bullet}_\Lambda$}
       \end{equation}
       The two equations $bv-c-2va^\prime T_0$ and $b-cu-2ua^\prime T_1$ gives a closed formal subscheme isomorphic to $\textup{Spf}\,W$ supported on the exceptional divisor $\calV^{\bl}_{\cN}(\Lambda)$. The multiplicity of $\calV^{\bl}_{\cN}(\Lambda)$ is clearly 2 by (\ref{eq: x val =1}).
   \end{proof}

   \subsection{Linear invariance}
   \begin{lemma}\label{linear-invariance-N}
		Let $M\subset\bbV^0$ (resp. $\bbV^1$) be a nondegenerate $\calO_F$-lattice of rank $2$. Let $\{x,y\}$ be an $\calO_F$-basis of $M$. The element $[\calO_{\calZ_\cN^\bl(x)}\otimes^{\mathbb{L}}_{\calO_{\cN^\bl}}\calO_{\calZ_\cN^\bl(y)}]\in\textup{Gr}^{2}K_0^{\mathcal{Z}_\cN^\bl(M)}(\cN^\bl)$ (resp. $[\calO_{\calY_\cN^\bl(x)}\otimes^{\mathbb{L}}_{\calO_{\cN^\bl}}\calO_{\calY_\cN^\bl(y)}]\in\textup{Gr}^{2}K_0^{\mathcal{Y}_\cN^\bl(M)}(\cN^\bl)$) is independent of the choices of the basis $\{x,y\}$.
	\end{lemma}
    \begin{proof}
        Recall that there is an isomorphism $\iota_1:\calZ(1)_{\scrH}\xrightarrow{\sim}\cN^\bl$. Therefore for a closed formal subscheme $Z$ of $\cM$, there is an isomorphism:
        \begin{equation}\label{equ: k-group-transfer}
            K_0^{Z\cap\calZ(1)_{\scrH}}(\cM)\xrightarrow{\sim}K_0^{\iota_1(Z\cap\calZ(1)_{\scrH})}(\cN^\bl),
        \end{equation}

        We only give the proof for the $\calZ$-cycles, while that of $\calY$-cycles are similar. By Lemma \ref{spe-divisor-pull-back}(i), let $Z=Z(M)\subset\cM$, the element $\calO_{\calZ(x)}\otimes^{\mathbb{L}}_{\calO_\cM}\calO_{\calZ(y)}\otimes_{\calO_\cM}^{\mathbb{L}}\calO_{\calZ(1)_{\scrH}}$ is mapped to $\calO_{\calZ_\cN^\bl(x)}\otimes^{\mathbb{L}}_{\calO_{\cN^\bl}}\calO_{\calZ_\cN^\bl(y)}$ by (\ref{equ: k-group-transfer}). The lemma then follows from Lemmas \ref{lem: suitable filtration} and \ref{linear-invariance}.
    \end{proof}

	\subsection{Derived cycles on $\cN^{\bl}$}
	Let $L\subset\bbV^{0}$ (resp. $L\subset\bbV^{1}$) be an $\calO_F$-lattice of rank $2$. Let $\boldsymbol{x}=\{x_1,x_2\}$ be a basis of $L$. Define
	\begin{equation*}
		{^{\mathbb{L}}\mathcal{Z}}_{\cN^{\bl}}(L)\coloneqq[\calO_{\mathcal{Z}_{\cN^{\bl}}(x_1)}\otimes^{\mathbb{L}}_{\calO_{\cN^{\bl}}}\calO_{\mathcal{Z}_{\cN^{\bl}}(x_2)}]\in\textup{Gr}^{2}K_0^{\mathcal{Z}_{\cN^{\bl}}(L)}(\cN^{\bl}).
	\end{equation*}
	\big(resp. ${^{\mathbb{L}}\mathcal{Y}}_{\cN^{\bl}}(L)\coloneqq[\calO_{\mathcal{Y}_{\cN^{\bl}}(x_1)}\otimes^{\mathbb{L}}_{\calO_{\cN^{\bl}}}\calO_{\mathcal{Y}_{\cN^{\bl}}(x_2)}]\in\textup{Gr}^{2}K_0^{\mathcal{Y}_{\cN^{\bl}}(L)}(\cN^{\bl})$\big).
	The element ${^{\mathbb{L}}\mathcal{Z}}_{\cN^{\bl}}(L)$ (resp. ${^{\mathbb{L}}\mathcal{Y}}_{\cN^{\bl}}(L)$) is well-defined by Lemma \ref{linear-invariance-N}. 
    
    Moreover, the special cycles $\mathcal{Z}_{\cN^{\bl}}(L)$ and $\mathcal{Y}_{\cN^{\bl}}(L)$ are noethrian schemes by Lemma \ref{co-an-iso}, \ref{spe-divisor-pull-back} and similar arguments in Lemma \ref{finiteness}. Therefore we make the following definition.
 	\begin{definition}
		Let $L\subset\bbV^{0}$ (resp. $L\subset\bbV^{1}$) be an $\calO_F$-lattice of rank 2. Define the arithmetic intersection numbers
		\begin{equation*}
			\Int^{\mathcal{Z}}_{\cN^{\bl}}(L)\coloneqq\chi(\cN^{\bl},{^{\mathbb{L}}\mathcal{Z}}_{\cN^{\bl}}(L))\,\,\,\,(\textup{resp. }\Int^{\mathcal{Y}}_{\cN^{\bl}}(L)\coloneqq\chi(\cN^{\bl},{^{\mathbb{L}}\mathcal{Y}}_{\cN^{\bl}}(L))).
		\end{equation*}
		Here $\chi$ denotes the Euler--Poincare characteristic.
	\end{definition}
	
	\begin{theorem}\label{thm: almost self dual}
		Let $L\subset\bbV^{1}$ be an $\calO_F$-lattice of rank $2$ with diagonalized quadratic form $\diag\{\varepsilon_1\varpi^{a},\varepsilon_2\varpi^{b}\}$, where $0\leq a\leq b$ and $\varepsilon_i\in\calO_F^\times$. Then
		\begin{align}\label{eq: y-int-n}
			\Int^{\mathcal{Y}}_{\cN^{\bl}}(L)=&\,a+b+3\\&-\begin{cases}
			    q^{(a+1)/2}+2\frac{q^{(a+1)/2}-1}{q-1}, &\textup{if $a$ is odd and $\chi(\varepsilon_1)=-1$;}\\
                (b-a+1)q^{(a+1)/2}+2\frac{q^{(a+1)/2}-1}{q-1}, &\textup{if $a$ is odd and $\chi(\varepsilon_1)=1$;}\\
                2\frac{q^{a/2+1}-1}{q-1}, &\textup{if $a$ is even.}
			\end{cases}\notag
		\end{align}
	\end{theorem}
    \begin{proof}
        As explained in Remark \ref{rem: with HZZ}, our $\calY$-cycles on $\cN$ correspond to the $\calZ$-cycles of \cite{HZZ}. By \cite[Corollary 6.1.2]{HZZ}, the derived intersection number of $\calY_{\cN}^{\bl}(x_1)$ and $\calY_{\cN}^{\bl}(x_2)$ on $\cN^\bl$ agrees with that of $\calY_{\cN}(x_1)$ and $\calY_{\cN}(x_2)$ on $\cN$. Terstiege \cite[Theorem 0.2]{Ter08} computed the latter intersection number and established \eqref{eq: y-int-n} for all rank-$2$ lattices $L$ except in the case $q=3$ and $a=0$. This remaining case is covered by \cite[Theorem 5.9.3]{HZZ} (the paper requires $q>3$ for computing $\calY$-cycles, but the calculations for $\calZ$-cycles work for all the odd primes). 
    \end{proof}

    \subsection{Derived intersections on $\calV_\cN^{\bl}(\Lambda)$} The following proposition is the analogue of Proposition \ref{prop: spe-vertex}. The proof is similar and easier so we omit it.
    \begin{proposition}\label{prop: spe-vertex-N}
		Let $x\in\bbV^0$ be a nonzero element. Let $\Lambda\in\textup{Vert}(\bbV^0)$ be a vertex lattice with type $t(\Lambda)$. The special cycle $\calV_{\cN}^\bl(\Lambda)$ are isomorphic to $\bbP_\bbF^1$, hence we denote by $\calO_\Lambda(n)$ for the degree $n$ line bundle on $\calV_{\cN}^\bl(\Lambda)$. We have the following equalities in $\textup{Pic}(\calV_\cN^{\bl}(\Lambda))$:
		\begin{equation*}
			\calO_{\calZ_\cN^\bl(x)}\otimes^{\bbL}_{\calO_{\cN^\bl}}\calO_{\cV_\cN^{\bl}(\Lambda)}=\begin{cases}
				\calO_{\Lambda}(-1), &\textup{if $x\in\Lambda$ and $t(\Lambda)=2$;}\\
                \calO_{\Lambda}(2), &\textup{if $x\in\Lambda$ and $t(\Lambda)=0$;}\\
				0, &\textup{otherwise.}
			\end{cases}
		\end{equation*}
	\end{proposition}
    The following lemma can be deduced easily from Proposition \ref{prop: spe-vertex-N}.
    \begin{lemma}\label{lem: int-vertex-z-n}
        Let $x\in\bbV^0$ be a nonzero element. Let $\Lambda\in\textup{Vert}(\bbV^0)$ be a vertex lattice with type $t(\Lambda)$. Then
		\begin{equation*}
			\Int_{\cN^\bl,\Lambda}^\calZ(x)\coloneqq\chi\left(\cN^\bl,\calO_{\calZ_\cN^\bl(x)}\otimes^{\bbL}_{\calO_{\cN^\bl}}\calO_{\cV_\cN^{\bl}(\Lambda)}\right)=\begin{cases}
				-\boldsymbol{1}_\Lambda(x), &\textup{if $t(\Lambda)=2$;}\\
                2\cdot\boldsymbol{1}_\Lambda(x), &\textup{if $t(\Lambda)=0$.}
			\end{cases}
		\end{equation*}
    \end{lemma}
    
    \subsection{The identity for horizontal lattices}
    \begin{theorem}\label{lem: int curve base case}
        Let $L=L^\flat\obot\langle x\rangle\subset\bbV^0$ be an $\calO_F$-lattice of rank $2$ with $L^\flat$ horizontal, then
        \begin{equation}\label{equ: hor-N}
            \Int^{\mathcal{Z}}_{\cN^{\bl}}(L)=\pDen_{1,2}^{-,-}(L).
        \end{equation}
    \end{theorem}
    \begin{proof}
        Let $x_0$ be a generator of the $\calO_F$-module $L^\flat$. Then $\nu_\varpi(q^0(x_0))=0$ or $1$ since $L^\flat$ is horizontal (Remark \ref{rem: horizontal lattice}). Let $b=\nu_\varpi(q^0(x))$. 
        
        We first consider the case that $\val(L^\flat)=0$. If $L^\flat$ is co-anisotropic, there is a unique type $0$ vertex lattice $\Lambda$ containing $L^\flat$. Then $(L^{\flat})^\perp\cap\Lambda$ is isometric to $H_2^{-}$, hence $x=\varpi^{b/2}x^\prime$ where $x^\prime$ is a primitive element in the lattice $(L^{\flat})^\perp\cap\Lambda$. For every type $2$ vertex lattice $\Lambda^\prime$ contained in $\Lambda$, $\varpi x^\prime\in\varpi\Lambda\subset\Lambda^\prime$, hence the multiplicity of the divisor $\calV_\cN^\bl(\Lambda)$ in $\calZ_\cN^\bl(x)$ is $b/2$. By Lemma \ref{lem: sim special}(i) and (ii),
        \begin{equation*}
            \Int^{\mathcal{Z}}_{\cN^{\bl}}(L)=2\cdot(b/2)=b,
        \end{equation*}
        while $\pDen_{1,2}^{-,-}(L)=b$ by Lemma \ref{prop: pDen curve case}. Therefore (\ref{equ: hor-N}) holds for such lattices.

        If $L^\flat$ is co-isotropic, we have the following identity by Proposition \ref{prop: spe-vertex-N},
        \begin{align*}
            \Int^{\mathcal{Z}}_{\cN^{\bl}}(L)=\sum\limits_{\substack{\Lambda\in\mathrm{Vert}^2(\bbV^0)\\L\subset\Lambda}}(-1)=\sum\limits_{\substack{\Lambda\in\mathrm{Vert}^2(L^{\flat,\perp}_F)\\x\in\Lambda}}(-1)=-b,
        \end{align*}
        while $\pDen_{1,2}^{-,-}(L)=-b$ by Lemma \ref{prop: pDen curve case}. Therefore (\ref{equ: hor-N}) holds for such lattices.

        Now we consider the case that $\val(L^\flat)=1$, then it is automatically co-anisotropic. There exists a unique type $2$ lattice $\Lambda$ containing $L^\flat$. Let $\Lambda_1$ and $\Lambda_2$ be the two type $0$ lattices containing $\Lambda$.

        If $b$ is even, the element $x=\varpi^{b/2}x^\prime$ where $x^\prime$ is a primitive element in the lattice $(L^{\flat})^\perp\cap\Lambda$ and $\langle x^\prime\rangle$ is co-isotropic. By Lemma \ref{lem: sim special}(ii), the multiplicity of the divisor $\calV_\cN^\bl(\Lambda)$ in $\calZ_\cN^\bl(x)$ is $1+2\cdot(b/2)=b+1$. The multiplicities of the divisors $\calV_\cN^\bl(\Lambda_1)$ and $\calV_\cN^\bl(\Lambda_2)$ in $\calZ_\cN^\bl(x)$ are both $b/2$. Hence by Lemma \ref{lem: sim special}(iii) and Proposition \ref{prop: spe-vertex-N},
        \begin{align*}
            \Int^{\mathcal{Z}}_{\cN^{\bl}}(L)=\calZ_\cN^{\bl}(x_0)\cdot\left((b+1)\calV_\cN^\bl(\Lambda)+b/2\left(\calV_\cN^\bl(\Lambda_1)+\calV_\cN^\bl(\Lambda_2)\right)\right)=b-1,
        \end{align*}
        while $\pDen_{1,2}^{-,-}(L)=b-1$ by Lemma \ref{prop: pDen curve case}. Therefore (\ref{equ: hor-N}) holds for such lattices.

        If $b$ is odd, the element $x=\varpi^{(b-1)/2}x^\prime$ where $x^\prime$ is a primitive element in the lattice $(L^{\flat})^\perp\cap\Lambda$ and $\langle x^\prime\rangle$ is co-anisotropic. By Lemma \ref{lem: sim special}(iii), the multiplicity of the divisor $\calV_\cN^\bl(\Lambda)$ in $\calZ_\cN^\bl(x)$ is $2+2\cdot(b-1)/2=b+1$. 
        
        The multiplicities of the divisors $\calV_\cN^\bl(\Lambda_1)$ and $\calV_\cN^\bl(\Lambda_2)$ in $\calZ_\cN^\bl(x)$ are both $(b-1)/2$. 
        The difference between this case and the previous case is that the horizontal part $\calZ_{\cN}^\bl(x)_{\scrH}=\calZ_{\cN}^\bl(x^\prime)_{\scrH}\neq\varnothing$. However, we claim that
        \begin{equation}\label{eq: hor-int-empty}
            \calZ_{\cN}^\bl(x)_{\scrH}\cap\calZ_{\cN}^\bl(x_0)_{\scrH}=\varnothing.
        \end{equation}
        Assume that $x=\kzxz{a}{b\Pi}{c\Pi}{-a}$ and $x_0=\kzxz{a_0}{b_0\Pi}{c_0\Pi}{-a_0}$. By \eqref{eq: x val =1}, the intersection $\calZ_{\cN}^\bl(x)_{\scrH}\cap\calV_\cN^\bl(\Lambda)$ (resp. $\calZ_{\cN}^\bl(x_0)_{\scrH}\cap\calV_\cN^\bl(\Lambda)$) is the point $v_x=\overline{b^{-1}c}$ (resp. $v_{x_0}=\overline{b_0^{-1}c_0}$) on $\calV_\cN^\bl(\Lambda)$. Since $(x,x_0)=0$, we have $\overline{b^{-1}c}\neq \overline{b_0^{-1}c_0}$. Hence the two intersection points $v_x\neq v_{x_0}$ on $\calV_\cN^\bl(\Lambda)$. Hence \eqref{eq: hor-int-empty} is true.
        Meanwhile, the exceptional divisor gives the uniformizer of the horizontal part $\calZ_{\cN}^\bl(x)_{\scrH}$ by \eqref{eq: x val =1}, hence 
        \begin{align*}
            \calZ_\cN^{\bl}(x_0)\cdot\calZ_{\cN}^\bl(x)_{\scrH}=\left(\calZ_{\cN}^\bl(x_0)_{\scrH}+2\calV_\cN^\bl(\Lambda)\right)\cdot\calZ_{\cN}^\bl(x)_{\scrH}=2,
        \end{align*}
        Hence by Lemma \ref{lem: sim special}(iii) and Proposition \ref{prop: spe-vertex-N},
        \begin{align*}
            \Int^{\mathcal{Z}}_{\cN^{\bl}}(L)=\calZ_\cN^{\bl}(x_0)\cdot\left(\calZ_{\cN}^\bl(x)_{\scrH}+(b+1)\calV_\cN^\bl(\Lambda)+(b-1)/2\left(\calV_\cN^\bl(\Lambda_1)+\calV_\cN^\bl(\Lambda_2)\right)\right)=b-1,
        \end{align*}
        while $\pDen_{1,2}^{-,-}(L)=b-1$ by Lemma \ref{prop: pDen curve case}. Therefore (\ref{equ: hor-N}) holds for such lattices.
    \end{proof}

	\section{Fourier transform: the geometric side}
	\subsection{Horizontal and vertical parts of ${^{\mathbb{L}}\mathcal{Z}}(L^{\flat})$}
	Let $L^{\flat}\subset\bbV$ be an $\calO_F$-lattice of rank $2$. If $L^{\flat}$ is co-isotropic, the horizontal part $\calZ(L^{\flat})_{\mathscr{H}}=\varnothing$ by Lemma \ref{co-an-iso}. If $L^{\flat}$ is co-anisotropic, the horizontal part $\calZ(L^{\flat})_{\mathscr{H}}$ is 1-dimensional by Lemma \ref{spe-divisor-pull-back}. The vertical part $\calZ(L^{\flat})_{\mathscr{V}}$ is supported on the reduced scheme $\cM^{\textup{red}}$. The intersection $\calZ(L^{\flat})_{\mathscr{H}}\cap\calZ(L^{\flat})_{\mathscr{V}}$ is either empty or $0$-dimensional. It follows that there is a decomposition of the second graded piece:
	\begin{equation}\label{decom-graded-2}
		\textup{Gr}^{2}K_0^{\calZ(L^{\flat})}(\cM)=\textup{Gr}^{2}K_0^{\calZ(L^{\flat})_{\mathscr{H}}}(\cM)\oplus\textup{Gr}^{2}K_0^{\calZ(L^{\flat})_{\mathscr{V}}}(\cM).
	\end{equation}
	\begin{definition}
		The decomposition (\ref{decom-graded-2}) induces a decomposition of the derived special cycle into horizontal and vertical parts
		\begin{equation}\label{hor-ver-decom}
			{^{\mathbb{L}}\mathcal{Z}}(L^{\flat})={^{\mathbb{L}}\mathcal{Z}}(L^{\flat})_{\mathscr{H}}+{^{\mathbb{L}}\mathcal{Z}}(L^{\flat})_{\mathscr{V}}\in\textup{Gr}^{2}K_0^{\calZ(L^{\flat})}(\cM).
		\end{equation}
		From this decomposition, we see that even though the vertical part $\calZ(L^{\flat})_{\mathscr{V}}$ may depend on the choice of an integer $N\gg0$ ($\S$\ref{hor-ver-def}), the element ${^{\mathbb{L}}\mathcal{Z}}(L^{\flat})_{\mathscr{V}}\in\textup{Gr}^{2}K_0^{\calZ(L^{\flat})}(\cM)$ is canonical and independent of the choice of $N$. 

        Same definition can also be applied to $\cN^{\bl}$ and rank $1$ lattice $L^\flat\subset\bbV^0$.
	\end{definition}
	
	\subsection{Horizontal and vertical parts of the intersection numbers}
    \begin{lemma}\label{lem: vertical is scheme}
        Let $L^{\flat}\subset\bbV$ (resp. $\bbV^0$) be an $\calO_F$-lattice of rank $2$ (resp. rank $1$). Then $\calZ(L^\flat)_\scrV$ (resp. $\calZ_\cN^\bl(L^\flat)_\scrV$) is a scheme.
    \end{lemma}
    \begin{proof}
        We only give the proof for the case that $\mathrm{rank}(L^\flat)=2$. If $L^\flat$ is co-isotropic, the horizontal part $\calZ(L^\flat)_\scrH=\varnothing$ by Lemma \ref{co-an-iso} and $\calZ(L^\flat)_\scrV=\calZ(L^\flat)$. Therefore $\calO_{\calZ(L^\flat)}[\varpi^\infty]=\calO_{\calZ(L^\flat)}$ by the definition of horizontal part and vertical part in $\S$\ref{hor-ver-def}. Hence the element $\varpi$ is locally nilpotent on $\calZ(L^\flat)_\scrV$. Since the closed formal subscheme $V(\varpi)\subset\cM$ is a scheme (although non-reduced), the formal scheme $\calZ(L^\flat)_\scrV=\calZ(L^\flat)$ is a scheme. 

        If $L^\flat$ is co-anisotropic, the formal scheme $\calZ(L^\flat)_\scrV$ is a closed formal subscheme of $\calZ(L^\flat)$. Therefore $\calZ(L^\flat)_\scrV$ is noetherian because $\calZ(L^\flat)$ is by Lemma \ref{co-an-iso}. Hence $\calO_{Z(L^\flat)_\scrV}=\calO_{Z(L^\flat)}/(\varpi^N)$ for some integer $N>0$. Therefore the formal scheme $\calZ(L^\flat)_\scrV=\calZ(L^\flat)$ is a scheme since the closed formal subscheme $V(\varpi)\subset\cM^\red$ is a scheme.
    \end{proof}
    \begin{lemma}\label{lem: hor-identity K-group}
        Let $L^{\flat}\subset\bbV$ (resp. $\bbV^0$) be an $\calO_F$-lattice of rank $2$ (resp. rank $1$). Then
        \begin{equation*}
            \calZ(L^\flat)_{\scrH}\,(\textup{resp. }\calZ_{\cN}^\bl(L^\flat)_{\scrH})=\sum\limits_{M^\flat\in\mathrm{Hor}(L^\flat)}\calZ(M^\flat)_{\scrH}\,(\textup{resp. }\calZ_{\cN}^\bl(M^\flat)_{\scrH})
        \end{equation*}
    \end{lemma}
    \begin{proof}
        If $L^\flat$ is co-isotropic, both sides are $0$, hence we assume that $L^\flat$ is co-anisotropic, then the set $\mathrm{Hor}(L^\flat)$ consists of the unique vertex lattice $M^\flat$ contained in the $2$(resp. $1$)-dimensional anisotropic space $L^\flat_F$.

        If $\mathrm{rank}(L^\flat)=1$, the lattice $M^\flat=\varpi^{-[\val(L^\flat)/2]}L^\flat$. It is proved in \cite[Proposition 4.5]{KRshimuracurve} that
        \begin{equation}\label{equ: hor-saturated}
            \calZ_\cN^\bl(L^\flat)_\scrH=\calZ_\cN^\bl(M^\flat)_\scrH.
        \end{equation}
        Moreover, for all rank 1 lattice $L_1^\flat\subset\bbV^1$, define $M_1^\flat=\varpi^{-[\val(L_1^\flat)/2]}L_1^\flat$, it is porved in \cite[Lemma 3.5]{Ter11} that
        \begin{equation}\label{equ: hor-saturated-Y}
            \calY_\cN^\bl(L_1^\flat)_\scrH=\calY_\cN^\bl(M_1^\flat)_\scrH.
        \end{equation}

        If $\mathrm{rank}(L^\flat)=2$, let $x_1,x_2$ be an orthogonal basis of $M^\flat$ such that $\nu_\varpi(q(x_1))=0$ or $1$. If $\nu_\varpi(q(x_1))=0$, by Lemma \ref{spe-divisor-pull-back} and the already proved rank 1 case,
        \begin{equation*}
            \calZ(L^\flat)_\scrH\xrightarrow[\sim]{\iota_{x_1}}\calZ_{\cN}^\bl(x_1^{-1}x_2)_\scrH\xrightarrow[\sim]{\iota_{x_1}^{-1}}\calZ(M^\flat)_\scrH
        \end{equation*}
        Therefore $\calZ(L^\flat)_\scrH=\calZ(M^\flat)_\scrH$. If $\nu_\varpi(q(x_1))=1$, by Lemma \ref{spe-divisor-pull-back} and (\ref{equ: hor-saturated-Y}),
        \begin{equation*}
            \calZ(L^\flat)_\scrH\xrightarrow[\sim]{\iota_{x_1}}\calY_{\cN}^\bl(x_1^{-1}x_2[1])_\scrH\xrightarrow[\sim]{\iota_{x_1}^{-1}}\calZ(M^\flat)_\scrH
        \end{equation*}
        Therefore $\calZ(L^\flat)_\scrH=\calZ(M^\flat)_\scrH$.
    \end{proof}
    \begin{definition}
        Let $L^{\flat}\subset\bbV$ (resp. $\bbV^0$) be an $\calO_F$-lattice of rank $2$ (resp. rank $1$). Define modified horizontal cycle $^{\bbL}\calZ(L^\flat)_\scrH^{\ast}\in\mathrm{Gr}^2K_0^{\calZ(L^\flat)}(\cM)$ (resp. $^{\bbL}\calZ_\cN^\bl(L^\flat)_\scrH^{\ast}\in\mathrm{Gr}^1K_0^{\calZ_\cN^\bl(L^\flat)}(\cN^\bl)$) by
        \begin{equation}\label{eq: hor-part of derived cycle}
            ^{\bbL}\calZ(L^\flat)_\scrH^{\ast}\,\,(\textup{resp. }^{\bbL}\calZ_{\cN}^\bl(L^\flat)_{\scrH}^\ast)=\sum\limits_{M^\flat\in\mathrm{Hor}(L^\flat)}{^\bbL\calZ}(M^\flat)\,(\textup{resp. }\calZ_{\cN}^\bl(M^\flat)),
        \end{equation}
        and modified vertical cycle $^{\bbL}\calZ(L^\flat)_\scrV^{\ast}\in\mathrm{Gr}^2K_0^{\calZ(L^\flat)}(\cM)$ (resp. $^{\bbL}\calZ_\cN^\bl(L^\flat)_\scrV^{\ast}\in\mathrm{Gr}^1K_0^{\calZ_\cN^\bl(L^\flat)}(\cN^\bl)$) by
        \begin{equation}\label{eq: ver-part of derived cycle}
            ^{\bbL}\calZ(L^\flat)_\scrV^{\ast}\,\,(\textup{resp. }^{\bbL}\calZ_{\cN}^\bl(L^\flat)_{\scrV}^\ast)={^{\bbL}\calZ}(L^\flat)-{^{\bbL}\calZ}(L^\flat)_\scrH^{\ast}\,\,(\textup{resp. }^{\bbL}\calZ_\cN^\bl(L^\flat)-{^{\bbL}\calZ}_\cN^\bl(L^\flat)_\scrH^{\ast}),
        \end{equation}
    \end{definition}
    \begin{remark}
        Lemma \ref{lem: hor-identity K-group} implies that ${^{\bbL}\calZ}(L^\flat)_\scrV^{\ast}\in\mathrm{Gr}^2K_0^{\calZ(L^\flat)_\scrV}(\cM)$ (resp. ${^{\bbL}\calZ}_\cN^\bl(L^\flat)_\scrV^{\ast}\in\mathrm{Gr}^1K_0^{\calZ_\cN^\bl(L^\flat)_\scrV}(\cN^\bl)$).
    \end{remark}
	\begin{definition}
		Let $L^{\flat}\subset\bbV$ (resp. $\bbV^0$) be a nondegenerate $\calO_F$-lattice of rank $2$ (resp. rank $1$). Denote by $\bbW\coloneqq (L_F^{\flat})^{\perp}\subset\bbV$, a $2$-dimensional non-degenerate quadratic space over $F$. Define
		\begin{equation*}
			\Omega(L^{\flat})\coloneqq L_F^{\flat}\times\bbW^{\textup{an}},
		\end{equation*}
		an open dense subset of $\bbV$. Then we have
		\begin{equation*}
			\Omega(L^{\flat})=\{x\in\bbV:L^{\flat}+\langle x\rangle \,\,\textup{is a non-degenerate $\calO_F$-lattice of rank $3$ (resp. rank $2$)}\}.
		\end{equation*}
	\end{definition}
	\begin{definition}
		For $x\in\Omega(L^{\flat})\subset\bbV$ (resp. $\bbV^0$), define the arithmetic intersection number
		\begin{align}\label{eq: int function}
			\textup{Int}^{\calZ}_{L^{\flat}}(x)\coloneqq\textup{Int}^{\calZ}(L^{\flat}+\langle x\rangle)\,\,(\textup{resp. } \textup{Int}_{\cN^\bl}^{\calZ}(L^{\flat}+\langle x\rangle)).
		\end{align}
        
		Define its horizontal part to be
		\begin{equation}\label{eq: def of hor int}
			\textup{Int}^{\calZ}_{L^{\flat},\mathscr{H}}(x)\coloneqq\sum\limits_{M^\flat\in\mathrm{Hor}(L^\flat)}\textup{Int}^{\calZ}_{M^{\flat}}(x).
		\end{equation}
		and its vertical part to be
		\begin{equation}\label{eq: def of ver int}
			\textup{Int}^{\calZ}_{L^{\flat},\mathscr{V}}(x)\coloneqq\textup{Int}^{\calZ}_{L^{\flat}}(x)-\textup{Int}^{\calZ}_{L^{\flat},\mathscr{H}}(x).
		\end{equation}
		Then there is a decomposition
		\begin{equation}\label{eq: decom of int}
			\textup{Int}^{\calZ}_{L^{\flat}}(x)=\textup{Int}^{\calZ}_{L^{\flat},\mathscr{H}}(x)+\textup{Int}^{\calZ}_{L^{\flat},\mathscr{V}}(x).
		\end{equation}
	\end{definition}
    %\begin{remark}
     %   Notice that although we use the same notations, formulas (\ref{eq: int function})--(\ref{eq: decom of int}) refer to intersections on different spaces depending on the rank of $L^\flat$.\end{remark}
        \begin{remark}\label{rem: ver-part}
        By our definition of the modified horizontal and vertical cycles,
        \begin{equation*}
            \textup{Int}^{\calZ}_{L^{\flat},\mathscr{H}}(x)=\chi(\cM,^{\bbL}\calZ(L^\flat)_\scrH^{\ast}\otimes_{\calO_{\cM}}^{\bbL}[\calO_{\calZ(x)}]),\,\,\textup{Int}^{\calZ}_{L^{\flat},\mathscr{V}}(x)=\chi(\cM,^{\bbL}\calZ(L^\flat)_\scrV^{\ast}\otimes_{\calO_{\cM}}^{\bbL}[\calO_{\calZ(x)}]).
        \end{equation*}
        The same formula also holds for intersection numbers on $\cN^\bl$. 
    \end{remark}
	
	\subsection{Decomposition of $\textup{Int}^{\calZ}_{L^{\flat},\mathscr{V}}$}
	By Lemma \ref{lem: vertical is scheme}, we have a change-of-support homomorphism:
	\begin{equation*}
		\textup{Gr}^{2}K_0^{\calZ(L^{\flat})_{\mathscr{V}}}(\cM)\longrightarrow\textup{Gr}^{2}K_0^{\cM^{\textup{red}}}(\cM).
	\end{equation*}
	Abusing notation we will also denote the image of ${^{\mathbb{L}}\mathcal{Z}}(L^{\flat})_{\mathscr{V}}$ in the target by the same symbol.
	\begin{lemma}\label{decom-int_v}
		There exist countably many (and finitely many, if $L^{\flat}$ is co-anisotropic) curves $C_i\subset\cM^{\textup{red}}$ and $\textup{mult}_{C_i}\in\bbQ$ such that
		%\begin{equation}\label{decom-vert-Z}
			%{^{\bbL}}\calZ(L^{\flat})_{\mathscr{V}}=\sum\limits_{i}\textup{mult}_{C_i}[\calO_{C_i}]\in\textup{Gr}^{2}K_0^{\cM^{\textup{red}}}(\cM),
		%\end{equation}
		%and 
		\begin{equation}\label{decom-vert-int}
			\textup{Int}^{\calZ}_{L^{\flat},\mathscr{V}}(x)=\sum\limits_{i}\textup{mult}_{C_i}\cdot\chi(\cM,[\calO_{C_i}]\otimes^{\bbL}_{\calO_\cM}\calO_{\calZ(x)})
		\end{equation}
		as functions on $\Omega(L^{\flat})$, where the sum on the right-hand-side is locally finite (and finite if $L^{\flat}$ is co-anisotropic).
	\end{lemma}
	\begin{proof}
        By Lemma \ref{lem: vertical is scheme}, there exists countably many (and finitely many if $L^\flat$ is co-anisotropic) curves $C_i\subset\cM^{\mathrm{red}}$ and $\textup{mult}_{C_i}\in\mathbb{Q}$ such that
        \begin{equation}\label{eq: decom vertical into curves}
            {^{\bbL}\calZ(L^\flat)^\ast_\scrV} = \sum\limits_{i}\textup{mult}_{C_i}[\calO_{C_i}].
        \end{equation}
        Formula \eqref{decom-vert-int} follows from \eqref{eq: decom vertical into curves}. The local finiteness of the sum is due to the noetherianess of $\calZ(L^{\flat}+\langle x\rangle)$ (Lemma \ref{co-an-iso}).
	\end{proof}
	By the Bruhat--Tits stratification (\ref{reduced-locus-M}), we have the following explicit descriptions of the class $[\calO_{C}]$ where $C\subset\cM^\red$ is a curve:
    \begin{enumerate}
        \item $C\subset\calV^\bl(\Lambda)$ for some $\Lambda\in\mathrm{Vert}^2(\bbV)$, then $[\calO_{C}]=\calO_\Lambda(a,b)$ for some $a,b\in\mathbb{Z}$. Define
        \begin{equation*}
            \Int_{C}^\calZ(x)\coloneq\chi(\cM, [\calO_{C}]\otimes^{\bbL}_{\calO_\cM}\calO_{\calZ(x)}),\quad x\in\bbV\setminus\{0\}.
        \end{equation*}
        By Proposition \ref{prop: spe-vertex}, for $x\in\bbV\setminus\{0\}$,
        \begin{equation}\label{eq: intc 1}
            \Int_{C}^\calZ(x) = -a\boldsymbol{1}_\Lambda(x).
        \end{equation}
        \item $C\subset\calV^\bl(\Lambda)$ for some $\Lambda\in\mathrm{Vert}^0(\bbV)\cup\mathrm{Vert}^4(\bbV)$, then $[\calO_{C}]$ is a linear combination of $\calO_\Lambda(a,b)$ and $\calO_{\Lambda}(\Exc_{\Lambda'}^\Lambda)$ where $a,b\in\bbZ$ and $\Lambda'\in\mathrm{Vert}^2(\bbV,\Lambda)$. Define
        \begin{equation*}
            \Int_{C}^\calZ(x)\coloneq\chi(\cM, [\calO_{C}]\otimes^{\bbL}_{\calO_\cM}\calO_{\calZ(x)}),\quad x\in\bbV\setminus\{0\}.
        \end{equation*}
        By Proposition \ref{prop: spe-vertex}, for $x\in\bbV\setminus\{0\}$,
        \begin{equation}\label{eq: intc 2}
            \Int_{C}^\calZ(x) = \textup{a linear combination of }\boldsymbol{1}_{\Lambda}(x)\,\,\textup{and }\boldsymbol{1}_{\Lambda'}(x),
        \end{equation}
        where the coefficients of the linear combination only depends on the class $[\calO_{C}]$.
    \end{enumerate}
    The formulas \eqref{eq: intc 1} and \eqref{eq: intc 2} imply the following lemma.
    \begin{lemma}\label{lem: decom-local-function}
        Let $C\subset\cM^\red$ be a curve. The function $\Int_{C}^\calZ(x)$ on $\bbV\setminus\{0\}$ extends to a (necessarily unique) function in $\mathscr{S}(\bbV)$, which we still denote by the same symbol. The extended function is a linear combination of characteristic functions of vertex lattices in $\bbV$.
    \end{lemma}
	By Lemma \ref{lem: decom-local-function}, we obtain the following corollary by the same arguments as \cite[Corollary 7.4.6]{LiZhang-orthogonalKR}.
	\begin{corollary}\label{cor: extension}
		Let $L^\flat\subset\bbV$ be a nondegenerate $\calO_F$-lattice of rank $2$. The function $\textup{Int}^{\calZ}_{L^{\flat},\mathscr{V}}$ is in $\textup{L}^{1}_{\textup{loc}}(\Omega(L^{\flat}))$ (see Notations) and extends to a distribution in $\mathscr{D}(\bbV)$ (and a function in $\mathscr{S}(\bbV)$ if $L^{\flat}$ is co-anisotropic), which we still denote by the same symbol.
	\end{corollary}
    \begin{remark}\label{rem: ext n=3}
       For a rank $1$ $\calO_F$-lattice $L^\flat\subset\bbV^0$ and a curve $C\subset(\cN^{\bl})^\red$, the function $\Int_{C}^\calZ$ can be defined similarly as a function on $\bbV^0\setminus\{0\}$, and can be extended to a function in $\mathscr{S}(\bbV^0)$. The extended function is also a linear combination of characteristic functions of vertex lattices in $\bbV^0$ as in Lemma \ref{lem: decom-local-function} by the geometric cancellation (Lemma \ref{lem: decomposition-Z(x)}) and Lemma \ref{lem: int-vertex-z-n}. Hence Corollary \ref{cor: extension} also holds in this case with $\bbV$ replaced by $\bbV^0$. The details are left to the readers.
    \end{remark}
	
	\subsection{The identity for horizontal lattices}
	Let $L^{\flat}\subset\bbV$ be an $\calO_F$-lattice of rank $2$. In this section we study the intersection number $\textup{Int}^{\calZ}_{L^{\flat},\scrH}$.
	\begin{lemma}\label{lem: decomposition-Z(x)}
		Let $x\in\bbV$ be an element such that $\nu_\varpi(q_\bbV(x))=0$ or $1$, we have the following identity as Cartier divisors on $\cM$:
		\begin{equation*}
			\calZ(x)=\begin{cases}
			    \calZ(x)_{\mathscr{H}}+\sum\limits_{\substack{\Lambda\in\textup{Vert}^{2}(\bbV)\\x\in\Lambda}}\calV^{\bl}(\Lambda), &\textup{$\nu_\varpi(q_\bbV(x))=0$;}\\
                \calZ(x)_{\mathscr{H}}+\sum\limits_{\substack{\Lambda\in\textup{Vert}^{4}(\bbV)\\x\in\Lambda}}\calV^{\bl}(\Lambda)+\sum\limits_{\substack{\Lambda\in\textup{Vert}^{2}(\bbV)\\x\in\Lambda}}2\cdot\calV^{\bl}(\Lambda), &\textup{$\nu_\varpi(q_\bbV(x))=1$.}
			\end{cases}
		\end{equation*}
	\end{lemma}
	\begin{proof}
		We only give the proof for the case that $\nu_\varpi(q_\bbV(x))=1$, the other case $\nu_\varpi(q_\bbV(x))=0$ is similar and easier. Notice that by Lemma \ref{rough-int}, the variety $\calV^{\bl}(\Lambda)\subset\calZ(x)$ if and only if $x\in\Lambda$ when $t(\Lambda)=2$ or $4$. If there exists a vertex lattice $\Lambda$ of type $0$ such that $\calV^{\bl}(\Lambda)\subset\calZ(x)$, we have $x\in\varpi\Lambda$, hence $\nu_\varpi(q_\bbV(x))\geq2$. Therefore we are left to show the multiplicity of $\calV^{\bl}(\Lambda)$ in $\calZ(x)$ is $1$ (when $t(\Lambda)=4$), or $2$ (when $t(\Lambda)=2$).
		\par
		We compute these multiplicities by studying the local equations of $\calZ(x)$ at a point $z\in\calZ(x)(\bbF)\cap\cN^{2,\textup{ss}}$. Recall that $\widehat{\cM}_{z}$ is the completion of the formal scheme $\cM$ along the closed subscheme $\pi^{-1}(z)$. By the action of $\Gamma_0(\varpi)$ on the standard basis at $z$ (cf. (\ref{action-gamma0p})), we can assume the matrix $\bbD(x)_z$ takes the following form:
		\begin{equation*}
			\bbD(x)_z=a\cdot\begin{pmatrix}
				0 & \varepsilon\varpi & 0 & 0\\
				1 & 0 & 0 & 0\\
				0 & 0 & 0 & \varpi\\
				0 & 0 & \varepsilon & 0
			\end{pmatrix},
		\end{equation*}
		where $a,\varepsilon\in\calO_F^{\times}$. Over $\widehat{\cM}^{\circ\circ}_z$, the divisors $\calZ(x)$ is given by the following equations:
		\begin{align*}
			&\cM^{\circ\circ}: v_1T_0^{2}(1-\varepsilon v_2)=0,\,\,\,\,\cM^{\circ\bullet}: u_1T_1^{2}(\varepsilon-u_2)=0,\\
			&\cM^{\bullet\circ}: u_1T_0^{\prime2}(1-\varepsilon v_2)=0,\,\,\,\,\cM^{\bullet\bullet}:v_1T_1^{\prime2}(\varepsilon-u_2)=0.
		\end{align*}
		These equations imply that the multiplicity of $\calV^{\bl}(\Lambda)$ in $\calZ(x)$ is $1$ (when $t(\Lambda)=4$), or $2$ (when $t(\Lambda)=2$).
	\end{proof}
	\begin{lemma}\label{base-case}
		Let $L^{\flat}\subset\bbV$ be an integral $\calO_F$-lattice of rank $2$ such that $\nu_{\varpi}(q(l))\geq1$ for all elements $l\in L^{\flat}$. Let $x\in \left(L^{\flat}\right)^{\perp}$ be an element and $\bbV_x=\{x\}^{\perp}\subset\bbV$.
        \begin{itemize}
            \item [(i).]If $\nu_\varpi(q_\bbV(x))=0$, let $L_0^\flat\coloneq x^{-1}L^\flat\subset\mathbb{V}^0$. Then
            \begin{align*}
			\textup{Int}^{\calZ}_{L^{\flat}}(x)=
			\textup{Int}^{\calZ}_{\cN^{\bl}}(L_0^{\flat}).
		\end{align*}
            \item[(ii).] If $\nu_\varpi(q_\bbV(x))=1$. Let $L_{1}^{\flat}\coloneqq\iota(\Pi)x^{-1}L^{\flat}\subset\bbV^{1}$. Then
		\begin{align*}
			\textup{Int}^{\calZ}_{L^{\flat}}(x)=
			\textup{Int}^{\calY}_{\cN^{\bl}}(L_1^{\flat})&+(q^{2}-3q-2)\cdot\sharp\{\Lambda\in\textup{Vert}^{3}(\bbV_x):L^{\flat}\subset\Lambda\}\\&+2\cdot\sharp\{\Lambda\in\textup{Vert}^{1}(\bbV_x):L^{\flat}\subset\varpi\Lambda^{\vee}\}.
		\end{align*}
        \end{itemize}
	\end{lemma}
	\begin{proof}
		For (i), we calculate $\textup{Int}^{\calZ}_{L^{\flat}}(x)$ by Lemma \ref{lem: decomposition-Z(x)} and the isomorphism $\iota_x:\calZ(x)_\scrH\xrightarrow{\sim}\cN^{\bl}$. The identity follows from Lemma \ref{spe-divisor-pull-back} and Proposition \ref{prop: spe-vertex}. We left the details to the reader and only give the detailed proof for part (ii).
        
        By Lemma \ref{lem: decomposition-Z(x)}, Lemma \ref{spe-divisor-pull-back} (ii) and Proposition \ref{prop: spe-vertex}, we get
		\begin{align}\label{dengshi1}
			\textup{Int}^{\calZ}_{L^{\flat}}(x)=
			\textup{Int}^{\calY}_{\cN^{\bl}}(L_1^{\flat})+\sum\limits_{\substack{\Lambda\in\textup{Vert}^{4}(\bbV):\\x\in\Lambda, L^{\flat}\subset\Lambda}}(2q^{2}-(q+1)^{2})+\sum\limits_{\substack{\Lambda\in\textup{Vert}^{4}(\bbV):x\in\Lambda\\ \textup{dim}_{\bbF_q}\,L^{\flat}+\Lambda/\Lambda=1}}(-1).
		\end{align}
		In the second summation, the condition $\textup{dim}_{\bbF_q}\,L^{\flat}+\Lambda/\Lambda=1$ implies that $L^{\flat}\subset\Lambda^{\vee}$. We will construct a bijection $\vartheta$ between the following sets:
		\begin{align*}
			\vartheta:\{\Lambda\in\textup{Vert}^{4}(\bbV):x\in\Lambda,\textup{dim}_{\bbF_q}\,L^{\flat}+\Lambda/\Lambda=1\}\xrightarrow{\sim}\{\Lambda_1\in\textup{Vert}^{1}(\bbV_x):L^{\flat}\subset\Lambda_1, L^{\flat}\nsubseteq\varpi\Lambda_1^{\vee}\}
		\end{align*}
		The map $\vartheta$ is given as follows: Let $\Lambda$ be an element of the set on the left hand side. Since $\nu_{\varpi}(q(x))=1$, we have $\Lambda=\Lambda^{\prime}\obot\calO_F\cdot x$ where $\Lambda^{\prime}\in\textup{Vert}^{3}(\bbV_x)$. Define $\vartheta(\Lambda)=\Lambda^{\prime}+L^{\flat}$. It's easy to see that $\textup{dim}_{\bbF_q}\,L^{\flat}+\Lambda^{\prime}/\Lambda^{\prime}=1$. Moreover, the lattice $L^{\flat}+\Lambda^{\prime}$ is integral since $L^{\flat}$ is integral and $L^{\flat}\subset\Lambda^{\vee}$, hence $\Lambda_1\coloneqq L^{\flat}+\Lambda^{\prime}\in\textup{Vert}^{1}(\bbV_x)$. Now we prove that $L^{\flat}\nsubseteq\varpi\Lambda_1^{\vee}$. We assume the converse that $L^{\flat}\subset\varpi\Lambda_1^{\vee}$, then $\Lambda_1\subset\Lambda^{\prime}$ because $L^\flat\subset\varpi\Lambda_1^{\vee}\subset\Lambda^{\prime}$, which is a contradiction. Hence $\vartheta(\Lambda)=\Lambda^{\prime}+L^{\flat}$ is an element of the set on the right hand side.
		\par
		Now we show that this map $\vartheta$ is a bijection. If $\vartheta(\Lambda^{\circ})=\vartheta(\Lambda^{\bullet})=\Lambda_1$ and $\Lambda^{\circ}\neq\Lambda^{\bullet}$, we have 
		\begin{equation}\label{equalityss}
			\varpi\Lambda_1^{\vee}\subset\Lambda^{\circ\prime}\textup{(resp. $\Lambda^{\bullet\prime}$)}\subset\Lambda_1,\,\,\,\, L^{\flat}+\Lambda^{\circ\prime}=L^{\flat}+\Lambda^{\bullet\prime}=\Lambda_1
		\end{equation}
		Notice that the quotient space $\overline{\Lambda}_1\coloneqq\Lambda_1/\varpi\Lambda_1^{\vee}$ is a 2-dimensional nondegenerate isotropic quadratic space over $\bbF_q$, the two lines $\Lambda^{\circ\prime}/\varpi\Lambda_1^{\vee}$ and $\Lambda^{\bullet\prime}/\varpi\Lambda_1^{\vee}$ are two isotropic lines of $\overline{\Lambda}_1$. By (\ref{equalityss}), there must exist an element $l\in L^{\flat}$ such that $\nu_{\varpi}(q(l))=0$, which is a contradiction. Therefore we must have $\Lambda^{\circ}=\Lambda^{\bullet}$ if $\vartheta(\Lambda^{\circ})=\vartheta(\Lambda^{\bullet})$.
		\par
		Finally, let $\Lambda_1$ be an element of the set on the right hand side. The lattice $L^{\flat}+\varpi\Lambda_1^{\vee}$ is a vertex lattice of $\bbV_x$ of type 3. There are exactly two type $3$ vertex lattices contained in the type $1$ vertex lattice $\Lambda_1$. Let $\tilde{\Lambda}$ be the type $3$ vertex lattice contained in $\Lambda_1$ other than $L^{\flat}+\varpi\Lambda_1^{\vee}$, then it's easy to check that $\vartheta(\tilde{\Lambda}\obot\calO_F\cdot x)=\Lambda_1$. Therefore $\vartheta$ is also surjective.
		\par
		Notice that for a vertex lattice $\Lambda\subset\bbV_x$ of type $3$, there are exactly $q+1$ vertex lattices of type $1$ containing it. Therefore, 
		\begin{align*}
			(q+1)\sum\limits_{\substack{\Lambda\in\textup{Vert}^{3}(\bbV_x)\\L^{\flat}\subset\Lambda}}1&=\sum\limits_{\substack{\Lambda\in\textup{Vert}^{3}(\bbV_x)\\L^{\flat}\subset\Lambda}}\sum\limits_{\substack{\Lambda^{\prime}\in\textup{Vert}^{1}(\bbV_x,\Lambda)\\L^{\flat}\subset\varpi\Lambda^{\prime\vee}}}1+\sum\limits_{\substack{\Lambda\in\textup{Vert}^{3}(\bbV_x)\\L^{\flat}\subset\Lambda}}\sum\limits_{\substack{\Lambda^{\prime}\in\textup{Vert}^{1}(\bbV_x,\Lambda)\\L^{\flat}\nsubseteq\varpi\Lambda^{\prime\vee}}}1\\
			&=2\sum\limits_{\substack{\Lambda^{\prime}\in\textup{Vert}^{1}(\bbV_x)\\L^{\flat}\subset\varpi\Lambda^{\prime\vee}}}1+\#\{\Lambda^{\prime}\in\textup{Vert}^{1}(\bbV_x):L^{\flat}\subset\Lambda^{\prime}, L^{\flat}\nsubseteq\varpi\Lambda^{\prime\vee}.\}.
		\end{align*}
		Then the lemma follows from (\ref{dengshi1}) and the bijectivity of $\vartheta$.
	\end{proof}
    \begin{theorem}\label{thm: hor-rank2}
		Let $L=L^\flat\obot\langle x\rangle\subset\bbV$ be an $\calO_F$-lattice of rank $3$ such that $L^\flat$ is horizontal, then
		\begin{align*}
			\Int^\calZ(L) =\pden_{2,2}^{-,-}(L)
		\end{align*}
	\end{theorem}
	\begin{proof}
		Let $x_1,x_2$ be an orthogonal basis of $L^\flat$ with $\nu_\varpi(q(x_1))\leq\nu_\varpi(q(x_2))$. If $\nu_\varpi(q(x_1))=0$, let $L_0=\langle x_1^{-1}x_2,x_1^{-1}x\rangle$ and $L_0^\flat=\langle x_1^{-1}x_2\rangle\subset\bbV^0$. Notice that the lattice $L_0^\flat$ is horizontal in $\bbV^0$. By Lemma \ref{base-case} (i) and Lemma \ref{lem: ana cancell}, 
        \begin{equation*}
            \Int^\calZ(L) =\Int_{\cN^\bl}^\calZ(L_0)=\pDen_{1,2}^{-,-}(L_0)=\pDen_{2,2}^{-,-}(L).
        \end{equation*}

        If $\nu_\varpi(q(x_1))=1$, we have $\nu_\varpi(q(x_2))=1$. Let $b=\nu_\varpi(q(x))$. If $b=0$, the lattice $L=\langle x, x_1\rangle\obot\langle x_2\rangle$, where $\langle x,x_1\rangle$ is a horizontal lattice with $\nu_\varpi(q(x))=0$. The theorem holds by the previous discussion. Therefore we assume that $b\geq1$.
        Let $\tilde{L}^\flat$ be the $\calO_F$-lattice spanned by $x_2$ and $x$, and $\tilde{L}_1^\flat=\iota(\Pi)x_1^{-1}\tilde{L}^\flat\subset\bbV^1$ following the notations in Lemma \ref{base-case}.
        
        The lattice $L^\flat$ is isometric to either $H_2^{-}[\varpi]$ or $H_2^{+}[\varpi]$. Assume that $L^\flat$ is isometric to $H_2^{-}[\varpi]$. Then $(L^\flat)^{\perp}$ is isometric to $\left(H_{2}^{-}[\varpi]\right)_F$, hence $b$ must be an odd number.  Assume that $q(x_1)=\varpi$, it's easy to check that $\tilde{L}_1^\flat$ has the diagonalized form $\diag\{\eta\varpi,\varepsilon\varpi^b\}$ for some $\varepsilon\in\calO_F^\times$. Hence
        \begin{equation*}
            \Int_{\cN^\bl}^{\calY}(\tilde{L}_1^\flat)=b+2-q
        \end{equation*}
        by Theorem \ref{thm: almost self dual}.
        
        The quadratic lattice $\tilde{L}^\flat$ has the diagonalized form $\diag\{-\eta\varpi,-\varepsilon^\prime\varpi^b\}$ for some $\varepsilon^\prime\in\calO_F^\times$, while all the type 3 vertex lattice in the quadratic space $\bbV_{x_1}$ can be diagonalized into the form $\diag\{\varpi,-\varpi,-\varpi\}$. Hence 
        \begin{equation*}
            \sharp\{\Lambda\in\textup{Vert}^{3}(\bbV_{x_1}):\tilde{L}^{\flat}\subset\Lambda\}=1.
        \end{equation*}
        For all $\Lambda\in\mathrm{Vert}^1(\bbV_{x_1})$, the quadratic lattice $\varpi\Lambda^\vee$ can be diagonalized as $\diag\{\varpi^2,-\varpi^2,-\varpi\}$, therefore
        \begin{equation*}
            \sharp\{\Lambda\in\textup{Vert}^{1}(\bbV_{x_1}):\tilde{L}^{\flat}\subset\varpi\Lambda^\vee\}=0.
        \end{equation*}
        Then by Lemma \ref{base-case}, $\Int^\calZ(L)=b+2-q+q^{2}-3q-2=q^{2}-4q+b$, which agrees with $\pDen_{2,2}^{-,-}(L)$ by Lemma \ref{prop: partial pden}.

        Now we assume that $L^\flat$ is isometric to $H_2^{+}[\varpi]$. Then the number $b\coloneqq\nu_\varpi(q(x))$ can be either odd or even. It's easy to check that $\tilde{L}_1^\flat$ has the diagonalized form $\diag\{\varpi,\varepsilon\varpi^b\}$ for some $\varepsilon\in\calO_F^\times$. Hence
        \begin{equation*}
            \Int_{\cN^\bl}^{\calY}(\tilde{L}_1^\flat)=b+2-bq
        \end{equation*}
        by Theorem \ref{thm: almost self dual}.
        
        The quadratic lattice $\tilde{L}^\flat$ has the diagonalized form $\diag\{-\varpi,-\varepsilon^\prime\varpi^b\}$. Hence 
        \begin{equation*}
            \sharp\{\Lambda\in\textup{Vert}^{3}(\bbV_{x_1}):\tilde{L}^{\flat}\subset\Lambda\}=b,\,\,\,\,\sharp\{\Lambda\in\textup{Vert}^{1}(\bbV_{x_1}):\tilde{L}^{\flat}\subset\varpi\Lambda^\vee\}=b-1.
        \end{equation*}
        Then by Lemma \ref{base-case}, $\Int^\calZ(L)=b+2-bq+b(q^{2}-3q-2)+2(b-1)=b(q^{2}-4q+1)$, which agrees with $\pDen_{2,2}^{-,-}(L)$ by Lemma \ref{prop: partial pden}.
		
	\end{proof}
%	\begin{theorem}\label{thm: Lflat basic}
%		Assume $L=L^\flat \obot\langle x\rangle$ where $L^\flat$  has  fundamental invariants $(1,1)$, $q(x)=u \varpi$ and $u \in \mathcal{O}_F^{\times}$. Then
%		\begin{align*}
%			\Int(L) =\pden(L) =  
%			\p^2-4\q+1 . 
%		\end{align*}
%	\end{theorem}
%	\begin{proof}
%		We have already computed $\pden(L)$ in Corollary \ref{cor: basic partial den}. So it remains to compute $ \Int(L)$. 
%		
%		
%		By Lemma \ref{base-case}, we have 
%		\begin{align*}
%			\Int(L)= 
%			\Int_{\cN^\bl}^\cY(L_1^\flat)+q^2-3q-2.
%		\end{align*}
%		By Lemma \ref{spe-divisor-pull-back} and Theorem \ref{thm: almost self dual}, we know 
%		\begin{align*}
%			\Int_{\cN^\bl}^\cY(L_1^\flat)=\pden_{2,1}^{-,-}(L^\flat)&=
%			\begin{cases}
%				\ppden_{2,1}^{-,-}(L^\flat)       & \text{ if $L^\flat$ is anisotropic},\\
%				\ppden_{2,1}^{-,-}(L^\flat)+ 2 \cdot\ppden_{2,1}^{-,-}(H_2^+)      &  \text{ if $L^\flat$ is isotropic},
%			\end{cases} \\
%			&= \begin{cases}
%				3-q & \text{ if $L^\flat$ is anisotropic},\\
%				1-q+2\cdot 1  &  \text{ if $L^\flat$ is isotropic},
%			\end{cases} 
%		\end{align*}
%		where we use Theorem \ref{thm: decom of Pden} to compute $\ppden_{2,1}^{-,-}(L^\flat)=1-q$ and $\ppden_{2,1}^{-,-}(H_2^+)=1$.

%	\end{proof}

	\section{Invariant distributions and the proof of the main theorem}
	\subsection{Invariant distributions on isotropic 2-dimensional quadratic spaces}
	The main goal of this section is to extend \cite[Proposition 9.1.3]{LiZhang-orthogonalKR} to a larger class of distributions on an isotropic 2-dimensional quadratic spaces. Let $\bbW$ be a general non-degenerate 2-dimensional quadratic space over a non-archimedean local field $F$ with odd residue characteristic. The general linear group $\textup{GL}(\bbW)(F)$ naturally acts on $\mathscr{S}(\bbW)$ and $\mathscr{D}(\bbW)$ (see $\S$\ref{ssec: notations for functions}) via
	\begin{equation*}
		(h\varphi)(x) = \varphi(h^{-1}x), \,\,(hT)(\varphi) = T (h^{-1}\varphi), h \in \textup{GL}(\bbW)(F), \varphi \in \mathscr{S}(\bbW), T \in \mathscr{D}(\bbW).
	\end{equation*}
	\begin{definition}\label{def: distribution}
		Let $k \geq 0$. Let $\mathscr{D}(\bbW)_{k}^{1}$ (resp. $\mathscr{D}(\bbW)_{k}$) be the space of distributions $T \in \mathscr{D}(\bbW)$ such that
		\begin{itemize}
			\item [(i)] $T$ is $\textup{O}(\bbW)(F)$-invariant.
			\item[(ii)] $T$ is $\calO_F^{\times}$-invariant.
			\item[(iii)] $\textup{supp}(T) \subset \bbW^{\geq-k}$.
			\item[(iv)] $\textup{supp}(\hat{T}) \subset \bbW^{\geq-1}$ (resp. $\textup{supp}(\hat{T}) \subset \bbW^{\geq0}$).
		\end{itemize}
	\end{definition}
	Following \cite{LiZhang-orthogonalKR}, we use the following notations: 
	\begin{itemize}
		\item $B\subset\textup{SL}_2$ the Borel subgroup of triangular matrices.
		\item $A\subset\textup{SL}_2$ the torus of diagonal matrices.
		\item $N\subset\textup{SL}_2$ (resp. $N_{-}\subset\textup{SL}_2$) the subgroup of upper (resp. lower) triangular unipotent matrices.
		\item $K_0(\varpi^{k},\varpi)$ (resp. $K_0(\varpi^{k})$) the following subgroup of $\textup{SL}_2(\calO_F)$:
		\begin{equation*}
			\{\left(\begin{smallmatrix}
				a & b\\
				c & d
			\end{smallmatrix}\right):b\in\varpi\calO_F,c\in\varpi^{k}\calO_F\}\,\,\left(\textup{resp.}\,\,\{\left(\begin{smallmatrix}
				a & b\\
				c & d
			\end{smallmatrix}\right):c\in\varpi^{k}\calO_F\}\right)
		\end{equation*}
	\end{itemize}
	\begin{lemma}\label{invariant-subgroup}
		For $k\geq0$, we have the following equalities,
		\begin{equation*}
			K_0(\varpi^{k},\varpi)=N_{-}(\varpi^{k}\calO_F)A(\calO_F)N(\varpi\calO_F),\,\,\,\,\left(\begin{smallmatrix}
				1 & 0\\
				0 &\varpi
			\end{smallmatrix}\right)K_0(\varpi^{k},\varpi)\left(\begin{smallmatrix}
				1 & 0\\
				0 &\varpi
			\end{smallmatrix}\right)^{-1}=K_0(\varpi^{k+1}).
		\end{equation*}
	\end{lemma}
	\begin{proof}
		The first equality can be proved by similar methods in \cite[Lemma 9.1.2]{LiZhang-orthogonalKR}. The second equality can be proved by direct computations.
	\end{proof}
	\begin{proposition}\label{explicit-functions}
		Assume that $\bbW$ is isotropic (equivalently, $\chi(\bbW) = +1$).
		\begin{itemize}
			\item [(i)] $\mathscr{D}(\bbW)_k^{1}$ has dimension $2k+2$ for $k\geq0$.
			\item[(ii)] Define functions
			\begin{align*}
				\phi_0(x)&\coloneqq\sum\limits_{i\geq0}\boldsymbol{1}_{\bbW^{\geq i}}(x)=\begin{cases}
					\textup{val}(x)+1, &\textup{$x\in\bbW^{\geq0}$,}\\
					0, &\textup{otherwise,}
				\end{cases}\\
				\phi_1(x)&\coloneqq\boldsymbol{1}_{\bbW^{\geq-1}}(x)=\begin{cases}
					1, &\textup{$x\in\bbW^{\geq-1}$,}\\
					0, &\textup{otherwise,}
				\end{cases}\\
				\phi_{2i}(x)&\coloneqq\begin{cases}
					1, &\textup{$x\in\bbW^{=-i}$ and $\varpi^{i}q_{\bbW}(x)\in\left(\calO_F^{\times}\right)^{2}$,}\\
					0, &\textup{otherwise,}
				\end{cases} \,\,\,\,i\geq1,\\
				\phi_{2i+1}(x)&\coloneqq\begin{cases}
					1, &\textup{$x\in\bbW^{=-i}$ and $\varpi^{i}q_{\bbW}(x)\notin\left(\calO_F^{\times}\right)^{2}$,}\\
					0, &\textup{otherwise,} 
				\end{cases} \,\,\,\,i\geq1.
			\end{align*}
		\end{itemize}
		Then $\mathscr{D}(\bbW)_k^{1}$ has a basis given by the distributions represented by $\phi_0, \phi_1,\cdots, \phi_{2k+1} \in \mathrm{L}^{1}_{\textup{loc}}(\bbW^{\textup{an}})$ for $k \geq 1$ (resp. $\phi_0$ and $\boldsymbol{1}_{\bbW^{\geq0}}$ for $k=0$).
	\end{proposition}
	\begin{proof}
		Denote by $\omega$ the Weil representation of $\textup{SL}_2(F)$ on $\mathscr{S}(\bbW)$ associated to the fixed character $\psi:F\rightarrow\bbC^{\times}$. The detailed definition can be found in the proof of \cite[Proposition 9.1.3]{LiZhang-orthogonalKR}. We still use $\omega$ to denote the induced action of $\omega$ on the dual space $\mathscr{D}(\bbW)$ of $\mathscr{S}(\bbW)$. Let $T\in\mathscr{D}(\bbW)$, we have
		\begin{itemize}
			\item $T$ is $\calO_F^{\times}$-invariant if and only if $T$ is invariant under $A(\calO_F)\subset\textup{SL}_2(F)$,\item $\textup{supp}(T)\subset\bbW^{\geq-k}$ if and only if $T$ is invariant under $N(\varpi^{k}\calO_F)$,
			\item $\textup{supp}(\hat{T})\subset\bbW^{\geq-1}$ if and only if $T$ is invariant under $N_{-}(\varpi\calO_F)$.
		\end{itemize}
		By Lemma \ref{invariant-subgroup} we obtain
		\begin{equation}\label{k-1-invariant}
			\mathscr{D}_{k}^{1}(\bbW)=\mathscr{D}(\bbW)^{\textup{O}(\bbW)(F)\times K_0(\varpi^{k},\varpi)^{t}},
		\end{equation}
		the space of $\textup{O}(\bbW)(F)\times K_0(\varpi^{k},\varpi)^{t}$-invariants of $\mathscr{D}(\bbW)$, where $(-)^{t}$ denotes the transpose.
		\par
		On the other hand, consider the degenerate principal series $I(\boldsymbol{1})\coloneqq \textup{Ind}^{\textup{SL}_2(F)}_{B(F)}(\boldsymbol{1})$, which consists of locally constant functions $f : \textup{SL}_2(F) \rightarrow \bbC$ such that
		\begin{equation*}
			f\left(\left(\begin{smallmatrix}
				a & b\\
				0 & a^{-1}
			\end{smallmatrix}\right)g\right)=\vert a\vert f(g),\,\,\left(\begin{smallmatrix}
				a & b\\
				0 & a^{-1}
			\end{smallmatrix}\right)\in B(F), g\in\textup{SL}_2(F),
		\end{equation*}
		and on which $\textup{SL}_2(F)$ acts via right translation. We have an $\textup{SL}_2(F)$-equivariant map (the Siegel--Weil section)
		\begin{equation*}
			\mathscr{S}(\bbW)\rightarrow I(\boldsymbol{1}),\,\,\phi\mapsto[g\mapsto(\omega(g)\phi)(0)].
		\end{equation*}
		It is shown in the proof of \cite[Proposition 9.1.3]{LiZhang-orthogonalKR} that the contragredient of this map induces an isomorphism of $\textup{SL}_2(F)$-representations:
		\begin{equation*}
			\mathscr{D}(\bbW)^{\textup{O}(\bbW)(F)}\simeq I(\boldsymbol{1}).
		\end{equation*}
		Combining (\ref{k-1-invariant}), we obtain
		\begin{equation}\label{invariant-I(1)-1}
			\mathscr{D}_{k}^{1}(\bbW)\simeq I(\boldsymbol{1})^{K_0(\varpi^{k},\varpi)^{t}}.
		\end{equation}
        
		Define the following automorphism of the space $I(\boldsymbol{1})$:
		\begin{equation*}
			\kappa: I(\boldsymbol{1})\rightarrow I(\boldsymbol{1}),\,\,f\mapsto \kappa(f):g\mapsto f\left(\left(\begin{smallmatrix}
				\varpi^{-1} & 0\\
				0 & 1
			\end{smallmatrix}\right)g\left(\begin{smallmatrix}
				\varpi & 0\\
				0 & 1
			\end{smallmatrix}\right)\right).
		\end{equation*}
		It's easy to check that the automorphism $\kappa$ maps the space $I(\boldsymbol{1})^{K_0(\varpi^{k},\varpi)^{t}}$ isomorphically to the space $I(\boldsymbol{1})^{K_0(\varpi^{k+1})^{t}}$. The space $I(\boldsymbol{1})^{K_0(\varpi^{k+1})^{t}}$ has dimension $2k+2$ by \cite[Proposition 9.1.3]{LiZhang-orthogonalKR}. Therefore the space $\mathscr{D}(\bbW)_k^{1}$ has dimension $2k+2$.
		\par
		Now we prove $(ii)$. It's easy to see that those vectors listed in the statement of $(ii)$ are linearly independent. For $k\geq1$, the same proof as \cite[Proposition 9.1.3]{LiZhang-orthogonalKR} can be applied to show that $\textup{supp}(\hat{\phi}_i)\subset\bbW^{\geq-1}$. Therefore $\mathscr{D}(\bbW)_k^{1}$ is spanned by the distributions represented by $\phi_0, \phi_1,\cdots, \phi_{2k+1} \in L^{1}_{\textup{loc}}(\bbW^{\textup{an}})$. For $k=0$, we deduce that $\textup{supp}(\hat{\boldsymbol{1}}_{\bbW^{\geq0}})\subset\bbW^{\geq-1}$ by the equality $\boldsymbol{1}_{\bbW^{\geq0}}=\phi_1-\phi_2-\phi_3$. Therefore $\mathscr{D}(\bbW)_0^{1}$ is spanned by the distributions represented by $\phi_0, \boldsymbol{1}_{\bbW^{\geq0}} \in \mathrm{L}^{1}_{\textup{loc}}(\bbW^{\textup{an}})$.
	\end{proof}
	\begin{remark}
		In the notation of Proposition \ref{explicit-functions}, we have $\textup{supp}(\hat{\phi}_i)\subset\bbW^{\geq0}$ if $i\neq2,3$, this fact is the main result of \cite[Proposition 9.1.3]{LiZhang-orthogonalKR}.
	\end{remark}
    \begin{corollary}\label{cor: ext both cases}
        Let $k\geq0$ and $T\in\scrD_k^1(\bbW)$. Then $T$ is represented by a function $\phi\in\mathrm{L}_{\mathrm{loc}}^1(\bbW)$ such that $\phi(x)-\phi(\varpi^{-1}x)$ is a constant for all $x\in\bbW^{\geq2}\cap\bbW^{\mathrm{an}}$.
    \end{corollary}

    \subsection{The partial Fourier transform of the geometric side}
    Let $L^\flat\subset\bbV$ (resp. $\bbV^0$) be an $\calO_F$-lattice of rank $2$ (resp. $1$), denote by $\bbW=(L_F^\flat)^\perp$ the $2$-dimensional quadratic space.
    \begin{definition}
        For $x\in\bbW^{\mathrm{an}}$, define the partial Fourier transform of $\Int_{L^\flat,\scrV}$ by
        \begin{equation*}
            \Int_{L^\flat,\scrV}^{\calZ,\perp}(x)\coloneqq\int_{L_F^\flat}\Int_{L^\flat,\scrV}^\calZ(y+x)\mathrm{d}y.
        \end{equation*}
        By Corollary \ref{cor: extension}, we have $\Int_{L^\flat,\scrV}^{\calZ,\perp}\in\mathrm{L}_{\mathrm{loc}}^{1}(\bbW^{\mathrm{an}})$ (and $\in\scrS(\bbW)$ if $L^\flat$ is co-anisotropic).
    \end{definition}
    \begin{lemma}\label{lem: int dwk1}
        The function $\Int_{L^\flat,\scrV}^{\calZ,\perp}\in\scrD(\bbW)_k^{1}$ for some $k\geq0$.
    \end{lemma}
    \begin{proof}
        Items (i)--(iii) of Definition \ref{def: distribution} are easily verified following the arguments of \cite[Lemma 9.2.2]{LiZhang-orthogonalKR}. For (iv), for $x\in\bbW^{\an}$, the Fourier transform $\widehat{\Int_{L^\flat,\scrV}^{\calZ,\perp}}$ is
        \begin{equation*}
            \widehat{\Int_{L^\flat,\scrV}^{\calZ,\perp}}(x)=\widehat{\Int_{L^\flat,\scrV}^\calZ}(x),
        \end{equation*}
        where $\widehat{\Int_{L^\flat,\scrV}^\calZ}$ denotes the Fourier transform on $\bbV$ of $\Int_{L^\flat,\scrV}^\calZ$. By Lemma \ref{lem: decom-local-function} and Corollary \ref{cor: extension}, the distribution $\widehat{\Int_{L^\flat,\scrV}^\calZ}$ is locally a finite linear combination of functions $\boldsymbol{1}_{\Lambda^\vee}$ where $\Lambda\in\mathrm{Vert}(\bbV)$. Therefore $\mathrm{supp}(\widehat{\Int_{L^\flat,\scrV}^{\calZ}})\subset\bbV^{\geq-1}$. Hence $\mathrm{supp}(\widehat{\Int_{L^\flat,\scrV}^{\calZ,\perp}})\subset\bbW^{\geq-1}$.
    \end{proof}
	\begin{proposition}\label{prop: partial FT of Int}\hfill 
		\begin{enumerate}
			\item [(i).] If $L^\flat$ is co-anisotropic, then $\Int_{L^\flat,\scrV}^{\calZ,\perp}$ is a constant for $x \in \mathbb{W}^{\ge 0} \cap \mathbb{W}^{\mathrm{an}}$.
			\item [(ii).] If $L^\flat$ is co-isotropic, then
			$$
			\Int_{L^\flat, \mathscr{V}}^{\calZ,\perp}(x)-\Int_{L^\flat, \mathscr{V}}^{\calZ,\perp}(\varpi^{-1} x)
			$$
			is a constant for all $x \in \mathbb{W}^{\ge 2} \cap \mathbb{W}^{\mathrm{an}}$.
		\end{enumerate}
	\end{proposition}
    \begin{proof}
        For (i), by the proof of Lemma \ref{lem: int dwk1}, $\mathrm{supp}(\widehat{\Int_{L^\flat,\scrV}^{\calZ,\perp}})\subseteq\bbW^{\geq-1}$. Since $\bbW$ is anisotropic, the subset $\bbW^{\geq-1}\subseteq\bbW$ is an $\calO_F$-lattice. Notice that the dual lattice $(\bbW^{\geq-1})^{\vee}$ is exactly the lattice $\bbW^{\geq0}$. Hence $\Int_{L^\flat,\scrV}^{\calZ,\perp}$ is invariant under translation by the lattice $\bbW^{\geq0}$, then $\Int_{L^\flat,\scrV}^{\calZ,\perp}$ is a constant for all $x \in \mathbb{W}^{\ge 0} \cap \mathbb{W}^{\mathrm{an}}$.

        For (ii), it follows immediately from Lemma \ref{lem: int dwk1} and Corollary \ref{cor: ext both cases}.
    \end{proof}

	\subsection{Proof of the main theorem}
    \begin{theorem}\label{thm: main thm last sec}
        Let $L^\flat\subseteq\bbV$ (resp. $\bbV^0$) be an $\calO_F$-lattice of rank $2$ (resp. rank $1$). Then as functions on $\Omega(L^\flat)$,
        \begin{equation}\label{equ: int-pden}
            \Int_{L^\flat}^\calZ=\pDen_{L^\flat}.
        \end{equation}
    \end{theorem}
    \begin{proof}
        If $L^\flat$ is not integral, both sides are $0$, therefore we assume $L^\flat$ is integral. We first consider the case that the rank of $L^\flat$ is $1$. Let $a_1=\val(L^\flat)$. 

        If $a_1=0$ or $1$, the lattice $L^\flat$ is horizontal, the identity then (\ref{equ: int-pden}) holds by Theorem \ref{lem: int curve base case}. Now it remains to show the case that $a_1\geq2$, so we assume that $a_1\geq2$ and (\ref{equ: int-pden}) is true for all $L^\flat$ with $\val(L^\flat)<a_1$. 
        \begin{itemize}
            \item [(i).]Assume that $L^\flat$ is co-anisotropic. By \cite[Lemma 9.3.1(i)]{LiZhang-orthogonalKR}, when $x\notin L^\flat\obot\bbW^{\geq a_1}$, there exists $L^{\prime\flat}\subset\bbV^0$ of rank $1$ and $x^\prime\in\bbV^0$ such that $\val(L^{\prime\flat})<\val(L^\flat)$ and
        \begin{equation*}
            \Int_{L^\flat}^{\calZ}(x)=\Int_{L^{\prime\flat}}^{\calZ}(x^\prime),\,\,\,\,\pDen_{L^\flat}(x)=\pDen_{L^{\prime\flat}}(x^\prime).
        \end{equation*}
        Therefore by the induction hypothesis, the equality $\Int_{L^\flat}^\calZ(x)=\pDen_{L^\flat}(x)$ holds when $x\notin L^\flat\obot\bbW^{\geq a_1}$. Hence the difference function has support
        \begin{equation*}
            \mathrm{supp}(\Int_{L^\flat}^\calZ-\pDen_{L^\flat})\subseteq L^\flat\obot\bbW^{\geq a_1},
        \end{equation*}
        Since both $\Int^\calZ_{L^\flat}$ and $\pDen_{L^\flat}$ are invariant under translation by $L^\flat$, we know that
        \begin{equation}\label{equ: diff decomposition}
            \Int^\calZ_{L^\flat}-\pDen_{L^\flat}=\boldsymbol{1}_{L^\flat}\otimes\phi
        \end{equation}
        for some function $\phi$ on $\bbW^{\mathrm{an}}$ with $\mathrm{supp}(\phi)\subset\bbW^{\geq a_1}$. Performing the partial Fourier transform, we have
        \begin{equation*}
            \mathrm{supp}(\Int^{\calZ,\perp}_{L^\flat,\scrV}-\pDen_{L^\flat,\scrV}^{\perp})=\mathrm{supp}(\phi)\subseteq\bbW^{\geq a_1}.
        \end{equation*}
        Since $a_1\geq2$, the function $\Int^{\calZ,\perp}_{L^\flat,\scrV}-\pDen_{L^\flat,\scrV}^{\perp}$ vanishes on $\bbW^{=0}\cup\bbW^{=1}$. Therefore the function $\Int^{\calZ,\perp}_{L^\flat,\scrV}-\pDen_{L^\flat,\scrV}^{\perp}$ vanishes identically by Proposition \ref{prop: partial FT of Den} and \ref{prop: partial FT of Int}.
        \item[(ii).] Assume that $L^\flat$ is co-isotropic. By \cite[Lemma 9.3.1(i), (ii)]{LiZhang-orthogonalKR} and the already proved co-anisotropic case, we know that
        \begin{equation*}
            \mathrm{supp}(\Int^\calZ_{L^\flat}-\pDen_{L^\flat})\subseteq L^\flat\obot\bbW^{\geq a_1+1}.
        \end{equation*}
        Again by the translation invariance under $L^\flat$, we get a function $\phi$ on $\bbW^{\mathrm{an}}$ as the formula (\ref{equ: diff decomposition}) such that $\mathrm{supp}(\phi)\subset\bbW^{\geq a_1+1}$. Since $a_1\geq2$, the function $\phi$ vanishes on $\bbW^{=0}\cup\bbW^{=1}\cup\bbW^{=2}$. Therefore the function $\Int^{\calZ,\perp}_{L^\flat,\scrV}-\pDen_{L^\flat,\scrV}^{\perp}$ vanishes identically by Proposition \ref{prop: partial FT of Den} and \ref{prop: partial FT of Int}.
        \end{itemize}

        Now suppose that $L^\flat\subseteq\bbV$ has rank $2$,
with fundamental invariants $(a_1,a_2)$, where $a_1\leq a_2$.
We argue by induction on $\val(L^\flat)=a_1+a_2$.
If $a_2\leq1$, then \eqref{equ: int-pden} follows from
Theorem~\ref{thm: hor-rank2}.
We may therefore assume that $a_2\geq2$ and that
\eqref{equ: int-pden} holds for every rank-two lattice
$L^{\prime\flat}\subseteq\bbV$ with
$\val(L^{\prime\flat})<\val(L^\flat)$.

The arguments in~(i) and~(ii) now apply verbatim,
with $\bbV^0$ replaced by $\bbV$,
rank-one lattices replaced by rank-two lattices,
and $a_1$ replaced by $a_2$ in the support bounds.
As before, at each valuation we first establish
the co-anisotropic case and then use it to prove
the co-isotropic case.
This completes the induction and the proof.
    \end{proof}

	\bibliography{reference}
	\bibliographystyle{alpha}
\end{document}